\documentclass[10pt,reqno]{amsart}
\usepackage[T1]{fontenc}
\usepackage{mathpazo}

\usepackage{amsmath,amssymb,mathtools}
\usepackage[mathscr]{eucal}
\usepackage{graphicx,tikz}
\usetikzlibrary{decorations.markings}
\usepackage{microtype}
\usepackage{float}
\usepackage[linktocpage=true,colorlinks,
citecolor=magenta,linkcolor=blue,urlcolor=magenta]{hyperref}
\definecolor{equator}{HTML}{08746C}
\definecolor{nodal}{HTML}{694B87}
\definecolor{rim}{HTML}{8997A4}
\definecolor{positive}{HTML}{F9DCB9}
\definecolor{negative}{HTML}{DBEAF6}

\newtheorem{theorem}{Theorem}[section]
\newtheorem{proposition}[theorem]{Proposition}
\newtheorem{lemma}[theorem]{Lemma}
\newtheorem{corollary}[theorem]{Corollary}
\newtheorem*{conjecture}{Conjecture}
\theoremstyle{remark}
\newtheorem{remark}[theorem]{Remark}
\numberwithin{equation}{section}

\allowdisplaybreaks[1]
\newcommand{\R}{\mathbb R}
\newcommand{\Disk}{\mathbb D}
\newcommand{\Om}{\Omega}
\newcommand{\Svec}{\mathbf S}
\newcommand{\T}{\mathbb T}

\DeclareMathOperator{\Div}{div}

\title[Multiplicity and second nodal lines]
{Multiplicity of the second Dirichlet eigenvalue\\ and the
	nodal line conjecture\\
	on simply connected plane domains}

\author{Zhijie Chen}
\address{Department of Mathematical Sciences,
	Yau Mathematical Sciences Center, Tsinghua University,
	Beijing, 100084, China}
\email{zjchen2016@tsinghua.edu.cn}

\author{Chen-Gang Long}
\address{Yau Mathematical Sciences Center, Tsinghua University,
	Beijing, 100084, China}
\email{lcg21@tsinghua.org.cn}

\author{Shihong Zhang}
\address{Yau Mathematical Sciences Center, Tsinghua University,
	Beijing, 100084, China}
\email{shihong-zhang@tsinghua.edu.cn}

\date{}
\subjclass[2020]{35P15, 35B05, 35J05}
\keywords{Dirichlet eigenvalue, multiplicity, nodal line,
	stream function, Green function, conformal mapping}
\hypersetup{
	pdftitle={Multiplicity and nodal lines for the second Dirichlet eigenvalue in simply connected plane domains},
	pdfsubject={Second Dirichlet eigenvalues and nodal lines on bounded simply connected plane domains},
	pdfkeywords={Dirichlet eigenvalue, multiplicity, nodal line, prime end, Green function}
}

\begin{document}
	
	\begin{abstract} For any bounded simply
		connected plane domain, 
		we prove that the second Dirichlet eigenvalue has multiplicity at most two, thereby confirming
		a conjecture of B\'erard and Helffer (Mem. Eur. Math. Soc., to appear).
		We also prove that the interior nodal set of every real second
		Dirichlet eigenfunction is a simple arc joining two distinct prime ends,
		thereby resolving Payne's long-standing nodal line conjecture (SIAM Review, 1967)
		in the simply connected case. These results extend the classical
		results from bounded convex
		domains to arbitrary bounded simply connected plane domains. The condition of simple connectivity is sharp, because it is known that such results cannot always hold for bounded multiply connected plane domains.

	\end{abstract}
	
	\maketitle
	\tableofcontents
	
	\section{Introduction and main results}\label{sec:intro}
	
	Let $\Om\subset\R^2$ be a bounded connected open subset.
	Let $H_\Om=-\Delta$ be the Dirichlet Laplacian associated with the form
	$\int_\Om|\nabla u|^2\,dx$ on $H^1_0(\Om)$, and let
	\[
	0<\lambda_1(\Om)<\lambda_2(\Om)
	\le\lambda_3(\Om)\le\cdots
	\]
	be its eigenvalues, counted with multiplicity.
	Denote by $m_2(\Om)=\dim\ker(H_\Om-\lambda_2(\Om))$ the multiplicity
	of the second Dirichlet eigenvalue $\lambda_2(\Om)$.
	
	The question of what values $m_2(\Om)$ might take has long attracted interest.
	Lin \cite{Lin} proved in 1987 that $m_2(\Om)\leq2$ for convex bounded
	plane domains. The bound also holds for smooth bounded domains that are
	convex in one direction \cite[\S6.1.3]{BH}. For bounded plane domains with
	$C^{1,\alpha}$ boundary, nodal arguments give the general bound
	$m_2(\Om)\leq3$ \cite[Proposition~4.2]{HHOJL}. M.~Hoffmann-Ostenhof,
	T.~Hoffmann-Ostenhof and Nadirashvili \cite{HHOsphere} proposed multiply connected
	examples attaining three. Revisiting their construction, Helffer,
	T.~Hoffmann-Ostenhof, Jauberteau and L\'ena \cite[Theorem~2.1]{HHOJL}
	obtained a triple second Dirichlet eigenvalue on a disk with three circular
	slits. Recently, we \cite{CLZ1} removed the assumption of boundary
	regularity from the upper bound in \cite{HHOJL} and proved that
	\[
	\max_{\Om\;\text{bounded connected}}m_2(\Om)=3.
	\]
	See also Corollary \ref{cor:dimension-three} of this paper for a simple proof.
	
	Note that in the examples of \cite{HHOJL,HHOsphere}, the domains satisfying
	$m_2(\Om)=3$ are all multiply connected.
	B\'erard and Helffer \cite[Conjecture~6.5]{BH} conjectured that simple
	connectivity suffices for the bound two, namely $m_2(\Om)\leq2$
	provided $\Om$ is bounded and simply connected.
	In this paper, we prove this conjecture without any boundary regularity
	assumption.
	
	\begin{theorem}\label{thm:multiplicity}
		Let $\Om\subset\R^2$ be a bounded simply connected domain. Then
		\[
		m_2(\Om)\leq2.
		\]
	\end{theorem}
	
	The disk attains equality $m_2=2$. Theorem~\ref{thm:multiplicity} indicates
	that if a bounded connected domain $\Om$ satisfies $m_2(\Om)=3$,
	then $\Om$ must be multiply connected. Note that this cannot hold for
	Schr\"odinger operators $-\Delta+V(x)$ on simply connected domains.
	For a Schr\"odinger operator on a disk,
	Lin and Ni \cite[Theorem~3.8]{LinNi} obtained multiplicity three
	by choosing a smooth radial potential.
However, no analogous universal upper bound on $m_2(\Om)$ holds for bounded simply connected domains in $\R^N$ with $N\geq3$. In fact, the authors proved in \cite[Theorem~1.1]{CLZ} that the multiplicity of the second Dirichlet eigenvalue can be arbitrarily large even for smooth, strictly star-shaped domains; namely,
\[
\sup_{\substack{\Om\subset\R^N\;\text{smooth, bounded}\\
		\text{strictly star-shaped}}}
m_2(\Om)=+\infty,\qquad \forall N\geq3.
\]

Another fundamental question closely related to the multiplicity of the second Dirichlet eigenvalue is the topology of the nodal sets of the corresponding eigenfunctions. For a nonzero second eigenfunction $u$, set
	\[
	Z_\Om(u)=\{x\in\Om:u(x)=0\}.
	\]
	Here we consider only the interior zero set before passing to its
	closure, since $u=0$ on $\partial\Om$.
	In his 1967 survey \cite[Conjecture~5, p.~467]{Payne}, Payne conjectured
	that the second Dirichlet eigenfunction ``cannot have a closed nodal line
	for any domain''. In its usual boundary-contact
	formulation, the conjecture reads as follows.
	
	\begin{conjecture}[Payne, 1967]
		Let $\Om\subset\R^2$ be a bounded connected domain and let $u$ be
		any nonzero real second Dirichlet eigenfunction. Then
		\[
		\overline{Z_\Om(u)}\cap\partial\Om\ne\varnothing.
		\]
	\end{conjecture}
	
	Payne's conjecture has received great interest and has been widely studied for a long time.
	On the positive side, Payne \cite{Payne73} proved his conjecture in
	1973 for planar domains symmetric about a line and convex in the
	direction perpendicular to it. The conjecture for convex planar
	domains, also raised by Yau \cite[Problem~78]{Yau82}, was established
	by Melas \cite{Melas} in 1992 under a $C^\infty$ boundary assumption,
	which was subsequently removed by Alessandrini \cite{Alessandrini}
	in 1994. For earlier partial results, quantitative estimates on
	the nodal line, and extensions to other classes of planar domains,
	we refer to \cite{FK08,GJ96,Jerison91,Jerison95,Kiwan,Lin,MS25,Putter}.
	The higher-dimensional analogue of Payne's conjecture was raised
	by Yau \cite[Problem~45]{Yau93}; see \cite{Damascelli,Jerison95b}
	for partial results.
	In his recent survey, Krej\v{c}i\v{r}\'ik
	\cite[\S6.3, Open Problem~5]{Krej26} singled out two outstanding
	cases of the conjecture: bounded simply connected planar domains
	and bounded convex domains in dimensions $N\geq3$.
	Recently, Sun \cite[Theorem~1.1]{Sun26} announced a proof
	of the latter case, without any boundary regularity or simplicity
	assumption on the second eigenvalue, using the quantitative
	log-concavity of the first eigenfunction due to Andrews and
	Clutterbuck \cite{AC11}.
	
	On the negative side, in 1997, M.~Hoffmann-Ostenhof,
	T.~Hoffmann-Ostenhof and Nadirashvili \cite{HHN} constructed
	the first counterexample to Payne's conjecture on a multiply
	connected planar domain. In the same paper, they raised the
	question of the minimum number of holes needed for a counterexample
	and expressed the belief that simple connectivity should suffice
	for the validity of Payne's conjecture in the plane
	\cite[Remark~3]{HHN}.
	In 2021, Dahne, G\'omez-Serrano and Hou \cite{DGH21} reduced the
	number of holes to six by a computer-assisted proof. In 2025,
	Freitas and Leylekian
	\cite[Theorem~1.1 and Corollary~1.2]{FLD} constructed a counterexample
	with only one hole by purely analytic means. Thus, among bounded planar
	domains of prescribed connectivity, \emph{the only class for which the
		conjecture could still hold in full generality is that of simply
		connected domains}.
	For counterexamples in higher dimensions, on Riemannian surfaces,
	and on unbounded domains, we refer to
	\cite{FK07,Fournais,Freitas02,Kennedy13}.

	In this paper, we establish the simply connected planar case
	of Payne's conjecture without any boundary regularity assumption.
	Moreover, we prove that the interior nodal line is a simple arc
	joining two distinct prime ends of the domain. Let $\Disk:=\{z\in\mathbb C : |z|<1\}$ denote the unit disk. For a bounded simply connected domain
	$\Om$, a Riemann map $F:\Disk\to\Om$ identifies $\overline\Disk$ with
	the prime-end compactification of $\Om$. In the following theorem we
	state the conclusion in the conformal disk in order to distinguish
	prime ends even when the Euclidean boundary is not locally connected.
	
	\begin{theorem}\label{thm:nodal-line}
		Let $\Om\subset\R^2$ be a bounded simply connected domain,
		let $u$ be a nonzero second Dirichlet eigenfunction, and let
		$F:\Disk\to\Om$ be a Riemann map. Then there is a continuous injective
		map $\gamma:[0,1]\to\overline\Disk$ such that
		\[
		\gamma((0,1))=F^{-1}(Z_\Om(u)),\qquad
		\gamma(0),\gamma(1)\in\partial\Disk,\qquad
		\gamma(0)\ne\gamma(1).
		\]
		If $\partial\Om$ is a Jordan curve, the closure of $Z_\Om(u)$ in
		$\overline\Om$ is a simple arc with two distinct endpoints on
		$\partial\Om$.
	\end{theorem}
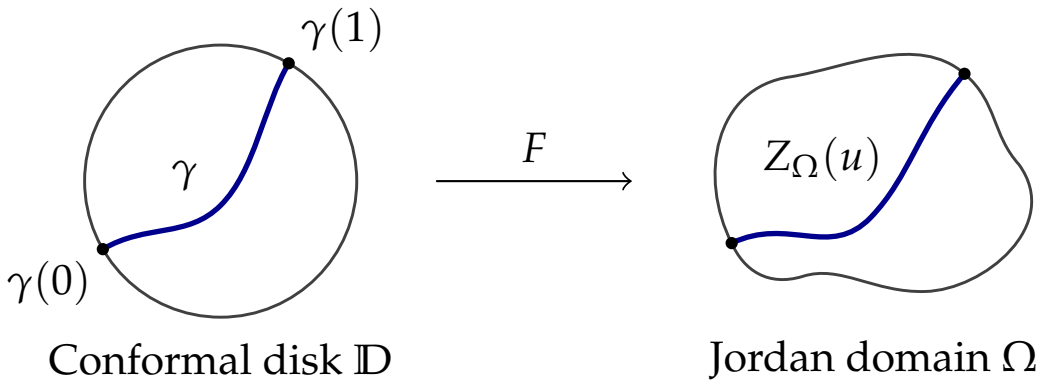
	\begin{center}
		\begin{tikzpicture}[font=\footnotesize, line cap=round, line join=round,
			boundary/.style={draw=black!75, line width=.55pt},
			nodal/.style={draw=blue!55!black, line width=1pt}]
			\draw[boundary] (0,0) circle (.9);
			\coordinate (a) at (210:.9);
			\coordinate (b) at (60:.9);
			\draw[nodal] (a) .. controls (-.49,-.28) and (-.22,-.38) .. (0,-.16)
			.. controls (.23,.07) and (.28,.49) .. (b);
			\fill (a) circle (1.15pt) node[below left,inner sep=2pt] {$\gamma(0)$};
			\fill (b) circle (1.15pt) node[above right,inner sep=2pt] {$\gamma(1)$};
			\node at (-.24,.04) {$\gamma$};
			\node at (0,-1.18) {Conformal disk $\Disk$};
			
			\draw[->] (1.43,0) -- (2.72,0) node[midway,above] {$F$};
			
			\begin{scope}[xshift=4.32cm]
				\coordinate (p) at (-.94,-.41);
				\coordinate (q) at (.60,.71);
				\draw[boundary] (p)
				.. controls (-1.16,.02) and (-1.06,.62) .. (-.55,.69)
				.. controls (-.18,.75) and (.29,.98) .. (q)
				.. controls (.82,.52) and (.78,.31) .. (.96,.11)
				.. controls (1.25,-.29) and (.73,-.72) .. (.34,-.73)
				.. controls (0,-.74) and (-.22,-.55) .. (-.47,-.63)
				.. controls (-.70,-.70) and (-.86,-.59) .. (p) -- cycle;
				\draw[nodal] (p) .. controls (-.56,-.23) and (-.29,-.52) .. (-.02,-.24)
				.. controls (.24,.03) and (.30,.36) .. (q);
				\fill (p) circle (1.15pt);
				\fill (q) circle (1.15pt);
				\node at (-.34,.15) {$Z_\Om(u)$};
				\node at (0,-1.18) {Jordan domain $\Om$};
			\end{scope}
		\end{tikzpicture}
	\end{center}
	
	In particular, the latter conclusion holds for bounded simply connected
	Lipschitz domains. The disk, for which $m_2=2$ and the nodal line of every
	nonzero second eigenfunction is a diameter, illustrates both theorems.

	\medskip
	\noindent\textbf{Outline of the proof.}
	The close connection between the multiplicity of the second
	Dirichlet eigenvalue and the topology of its nodal lines can be
	traced back to Lin \cite{Lin}, who established the multiplicity
	bound for convex planar domains by studying the nodal structure
	of second eigenfunctions.
	As pointed out by Helffer, T.~Hoffmann-Ostenhof, Jauberteau
	and L\'ena \cite[Remark~4.3]{HHOJL}, the validity of the nodal
	line conjecture on regular simply connected domains implies
	the multiplicity bound $m_2(\Om)\leq2$.
	
	In contrast, our argument proceeds in the opposite direction:
	we first prove Theorem~\ref{thm:multiplicity} independently
	of the nodal line conjecture, and then use the multiplicity
	bound to establish Theorem~\ref{thm:nodal-line}.
	The absence of a boundary regularity assumption in the first
	theorem is essential to our argument, since we apply it to
	auxiliary domains with Dirichlet slits as well as to the
	original domain.

	The proofs of both theorems rely on a common analysis of the
	nodal structure of second eigenfunctions.
	In Section~\ref{sec:interior}, we first prove that every nonzero
	second eigenfunction has exactly two nodal domains and no interior
	critical zero, without any boundary regularity assumption.
	
	The main difficulty is to determine the boundary vanishing orders
	without any regularity assumption on $\partial\Om$.
	To overcome this difficulty, in Section~\ref{sec:boundary},
	we work on the unit disk via a Riemann map $F:\Disk\to\Om$.
	Writing $\lambda=\lambda_2(\Om)$ and $E=\ker(H_\Om-\lambda)$,
	we have
	\[
	-\Delta(u\circ F)=\lambda|F'|^2(u\circ F),
	\qquad u\in E.
	\]
	Although the coefficient $|F'|^2$ may be unbounded near
	$\partial\Disk$, its integrability and subharmonicity allow us
	to obtain successive boundary expansions by Green kernel estimates.
	Combining quasiconformal factorization with Euler's formula
	for the nodal graph on the doubled disk, we show that the
	boundary vanishing order of every nonzero $u\in E$ is at most
	three. More precisely, for each $p\in\partial\Disk$, there
	exist $k\in\{1,2,3\}$ and $c\ne0$ such that
	\[
	u(\Phi_p(z))
	=c\operatorname{Im}(z^k)+o(t|z|^{k-1}),
	\qquad z=s+\mathbf{i}t\to0,\quad t>0,
	\]
	where $\Phi_p(z)=F(pe^{\mathbf{i}z})$.
	We also show that the first-order boundary coefficient
	$L_1(p)u$ vanishes precisely at the boundary contacts of the
	nodal set. The topological argument leaves only three possible
	configurations for the interior nodal set: a closed curve,
	an arc whose ends approach the same prime end, or an arc
	joining two distinct prime ends.

	In Section~\ref{sec:stream}, we prove
	Theorem~\ref{thm:multiplicity} by contradiction.
	Suppose that $u_1,u_2,u_3$ are linearly independent eigenfunctions
	for $\lambda$, and set $U=(u_1,u_2,u_3)^T$. By Section~\ref{sec:interior}, every nonzero linear combination of the $u_i$ has no interior critical zero, and hence $D=\det(U,U_x,U_y)$ never vanishes. Choosing a suitable ordering of the $u_i$ so that $D>0$, we use $\Delta U=-\lambda U$ to obtain
	\[
	-\Delta\log D\geq\lambda.
	\]
	Using the  boundary expansions  at each point of the circle in Section \ref{sec:boundary}, we obtain
	\begin{align}\label{Sec 1 f-1}
	|F'(z)|^2D(F(z))\simeq(1-|z|)^4.
	\end{align}
	The key tool in the proof of Theorem~\ref{thm:multiplicity} is the use of \emph{stream functions},
	inspired by our recent work \cite{CLZ1}.
	For each pair of eigenfunctions $u,v$ associated with $\lambda$,
	the identity $u\Delta v-v\Delta u=0$ implies that the one-form
	$*(u\,dv-v\,du)$ is closed. Simple connectivity gives a primitive,
	and the boundary estimates allow us to normalize it by
	\[
	dS(u,v)=*(u\,dv-v\,du),\qquad
	S(u,v)|_{\partial\Om}=0.
	\]
	 The difficulty is that we need to consider the three eigenfunctions $u_i$ ($1\leq i\leq 3$) globally and simultaneously. The crucial idea here is to combine three such stream functions into a single scalar function
	\[
	Q=u_1S(u_2,u_3)+u_2S(u_3,u_1)+u_3S(u_1,u_2),
	\]
	which satisfies the identity
	\[
	(\Delta+\lambda)Q=2D.
	\]
	The preceding boundary estimate yields $|\nabla(Q\circ F)(z)|=O((1-|z|)^5)$. Using the weighted Bochner formula and \eqref{Sec 1 f-1}, we obtain
\[
0<\frac{\lambda^2}{2}\int_\Om\frac{Q^2}{D}\,dA
\leq2\lim_{r\uparrow1}
\int_{|z|=r}\partial_r(Q\circ F)\,d\sigma=0,
\]
which contradicts the existence of three linearly independent second eigenfunctions. This completes the proof of Theorem~\ref{thm:multiplicity}.
	
	The proof of Theorem~\ref{thm:nodal-line} is based on
	Theorem~\ref{thm:multiplicity} and proceeds through
	Sections~\ref{sec:three-point}--\ref{sec:nodal-proof}.
	In Section~\ref{sec:three-point}, we use the multiplicity bound $m_2\leq 2$
	to establish a three-point inequality for the
	boundary Green function. For a smooth Jordan domain $V$ and $\mu\in\R\setminus\operatorname{spec}(H_V)$, let $G_{V,\mu}$ be the Green function for $H_V-\mu$ and set
\[
\mathcal K_{V,\mu}(x,y)
=\partial_{\nu_x}\partial_{\nu_y}G_{V,\mu}(x,y),
\qquad x,y\in\partial V,\quad x\ne y,
\]
where $\nu$ denotes the unit outward normal to $\partial V$. In fact, $-\mathcal K_{V,\mu}$ is the off-diagonal kernel of the Dirichlet-to-Neumann map (see Section~\ref{sec:three-point}). We prove that for $\lambda_1(V)<\beta<\lambda_2(V)$
	and every fixed $x_1\in\partial V$, there are $x_2,x_3\in\partial V$
	such that the three points are pairwise distinct and
	\begin{align}\label{Sec 1 f-2}
	\mathcal K_{V,\beta}(x_i,x_j)\leq0,
	\qquad 1\leq i<j\leq3.
	\end{align}
	If \eqref{Sec 1 f-2} fails, the first spectral pole and the diagonal singularity of $\mathcal K_{V,\mu}$ yield a map of nonzero Brouwer degree. By attaching three suitable exterior domains to $V$ through small openings, we reduce the spectral problem to a symmetric $3\times3$ matrix. This degree argument allows us to make the matrix vanish, thereby constructing a bounded, simply connected domain $\Omega_\varepsilon$ satisfying
	\[
	\lambda_1(\Omega_\varepsilon)
	<\lambda_2(\Omega_\varepsilon)
	=\lambda_3(\Omega_\varepsilon)
	=\lambda_4(\Omega_\varepsilon)
	<\lambda_5(\Omega_\varepsilon),
	\]
	which contradicts Theorem~\ref{thm:multiplicity}.
	
	In Section~\ref{sec:exhaustion}, we study the boundary Green
	function along the conformal exhaustion $\Om_r=F(r\Disk)$
	of a general bounded simply connected domain.
	By comparing the Green functions on $\Om_r$ and on an annulus
	near its boundary and using the convergence
	of the spectral projection onto the second eigenvalue cluster,
	we obtain the uniform lower bound
	\begin{align}\label{Sec 1 1-f-2}
	\widetilde K_{\Om_r,\lambda-\eta}(\theta,\theta')
	\geq \underbrace{\frac{1}{4\pi\sin^2((\theta-\theta')/2)}}_{\text{diagonal singularity}}
	+\underbrace{\frac{\mathbf a(\theta)\cdot\mathbf a(\theta')}{\eta}}_{\text{spectral pole term}}-C,
		\end{align}
	where $\widetilde K$ denotes the angular kernel density and
	\[
	\mathbf a(\theta)
	=\bigl(L_1(e^{\mathbf{i}\theta})u_j\bigr)_{j=1}^m
	\]
	for an orthonormal basis $u_1,\ldots,u_m$ of $E$, with
	$m=\dim E$. The estimate holds for all $\theta\ne\theta'$,
	provided that $\eta>0$ is sufficiently small and $r$ is
	sufficiently close to one depending on $\eta$.
	It remains valid even if a double second eigenvalue splits on
	the approximating domains.
	
	Finally, in Section~\ref{sec:nodal-proof}, we combine the three-point inequality \eqref{Sec 1 f-2} with the lower bound \eqref{Sec 1 1-f-2} to establish Theorem~\ref{thm:nodal-line}. Since $m\leq2$ by Theorem~\ref{thm:multiplicity}, the lower bound \eqref{Sec 1 1-f-2} implies that the nodal set must contact the boundary.
Suppose that \(\theta_0\) is the unique boundary contact point. For a suitable choice of \(\theta_1\), the spectral pole term forces both \(\theta_2\) and \(\theta_3\) to lie close to \(\theta_0\) whenever \(\widetilde K(\theta_1,\theta_2)\leq0\) and \(\widetilde K(\theta_1,\theta_3)\leq0\). Consequently, \(\theta_2\) and \(\theta_3\) must also be close to each other. The common vanishing property at \(\theta_0\), together with the precise control of the vanishing order, then ensures that the positive diagonal singularity dominates the spectral pole term, yielding \(\widetilde K(\theta_2,\theta_3)>0\), a contradiction with \eqref{Sec 1 f-2}. The topological classification in Section~\ref{sec:boundary} then implies that the nodal set is a simple arc joining two distinct prime ends, completing the proof of Theorem~\ref{thm:nodal-line}.
	
	\medskip
	\noindent\textbf{Notation.}
	Let $\Disk$ be the unit disk, $\mathbf{i}$ the imaginary unit, and let $\T=\R/(2\pi\mathbb Z)$.
	We write $B(x,r)$ for the open disk centered at $x$ of radius $r$,
	and $B_r=B(0,r)$. For $\theta,\theta'\in\T$, let
	$d_{\theta,\theta'}$ denote their shorter angular distance.
	We denote by $dA$ and $d\sigma$ the Euclidean area and arclength
	measures, respectively, and by $\nu$ the outward unit normal.
	Throughout, $\lambda=\lambda_2(\Om)$, $E=\ker(H_\Om-\lambda)$,
	and $\rho=|F'|^2$, where $F:\Disk\to\Om$ is a Riemann map.
	The letters $c,C$ denote positive constants which may vary from
	line to line. For positive $A,B$, we write $A\simeq B$ if $cA\leq B\leq CA$.
	
	\section{Preliminaries}
	\label{sec:interior}
	
	\subsection{Interior nodal structure}
	Let $\Om\subset\R^2$ be a bounded connected domain, and write
	\[
	\lambda=\lambda_2(\Om),\qquad E=\ker(H_\Om-\lambda).
	\]
	The following lemma holds without any assumption on $m_2(\Om)$.
	For smooth plane domains, the following lemma is established in \cite{BH,Cheng,HHOJL}. We provide a  proof
	since no boundary regularity is assumed here.
	\begin{lemma}\label{lem:nodal}
		Every nonzero real second eigenfunction has exactly two nodal domains
		and no interior critical zeros.
	\end{lemma}
	
	\begin{proof}
		Let $0\ne u\in E$, and let $\phi_1$ be the positive first Dirichlet
		eigenfunction of $\Om$. Since $u$ is orthogonal to $\phi_1$, it
		changes sign and therefore has at least two nodal domains. To prove
		that it has at most two, we use Courant's nodal domain argument
		\cite[Chap.~VI, \S6, p.~452]{CH}.
		
		For each nodal domain $D$ of $u$, set $u_D=u\mathbf 1_D$. We claim
		that \begin{equation}\label{eq:sec2-ud}u_D\in H_0^1(\Om),\qquad\nabla u_D=\mathbf 1_D\nabla u,\;\text{ for a.e.}\; x\in\Omega.\end{equation}Indeed, after
		replacing $u$ by $-u$ if necessary, assume that $u>0$ on $D$.
		For $\delta>0$, the function
		\[
		v_\delta:=(u-\delta)_+\mathbf 1_D
		\]
		vanishes in a neighborhood of each point of $\partial D\cap\Om$,
		since $u$ is continuous in $\Om$ and vanishes on $\partial D\cap\Om$.
		Thus $v_\delta\in H^1(\Om)$ with weak gradient $
		\nabla v_\delta
		=\mathbf 1_{D\cap\{u>\delta\}}\nabla u$ for a.e. $x\in\Omega$. Since
		$0\le v_\delta\le |u|$ and $u\in H_0^1(\Om)$, the ideal property of $H_0^1(\Om)$ gives
		$v_\delta\in H_0^1(\Om)$. Letting $\delta\downarrow0$ and applying the
		dominated convergence theorem, we finish the proof of
		\eqref{eq:sec2-ud}.
		
		Suppose that $u$ has three distinct nodal domains $D_1, D_2, D_3$. Multiplying the eigenfunction equation for $u$ by $u_{D_i}$ and integrating by parts, we obtain
		\begin{align}\label{Sec f-1}
		\int_\Om |\nabla u_{D_i}|^2\,dA
		=\lambda\int_\Om u_{D_i}^2\,dA,
		\qquad i=1,2,3. 
		\end{align}
		For $i=1,2$, set $c_i=\int_{D_i}u\phi_1\,dA$.
		Since $\phi_1>0$ in $\Om$ and $u$ has a fixed sign on
		each $D_i$, both $c_1$ and $c_2$ are nonzero. Thus
		\[
		w=c_2u_{D_1}-c_1u_{D_2}\ne0,
		\qquad
		\int_\Om w\phi_1\,dA=c_2c_1-c_1c_2=0.
		\]
		Since $D_1\cap D_2=\varnothing$, we have
		$u_{D_1}u_{D_2}=0$ and
		$\nabla u_{D_1}\cdot\nabla u_{D_2}=0$ almost everywhere in $\Om$. From \eqref{Sec f-1}, we have 
		\[
		\begin{aligned}
			\int_\Om |\nabla w|^2\,dA
			&=c_2^2\int_{D_1}|\nabla u|^2\,dA
			+c_1^2\int_{D_2}|\nabla u|^2\,dA \\
			&=\lambda
			\left(c_2^2\int_{D_1}u^2\,dA
			+c_1^2\int_{D_2}u^2\,dA\right)
			=\lambda\int_\Om w^2\,dA.
		\end{aligned}
		\]
		Since $w\perp\phi_1$ and its Rayleigh quotient equals $\lambda$,
		the min--max principle gives $w\in E$. However, $w\equiv0$ in $D_3$.
		Since $D_3$ is a nonempty open subset of the connected domain $\Om$,
		unique continuation gives $w\equiv0$ in $\Om$, contradicting $w\ne0$.
		Thus $u$ has at most two nodal domains. Since $u$ changes sign,
		it has exactly two.
		
		Suppose that $u(p)=0$ and $\nabla u(p)=0$ at some $p\in\Om$.
		Let $N\geq2$ be the vanishing order of $u$ at $p$. After a rotation
		of the polar coordinates centered at $p$, we have
		\[
		u\bigl(p+re^{\mathbf{i}\,\theta}\bigr)
		= c r^N\cos(N\theta)+O(r^{N+1}),
		\qquad c>0.
		\]
		By the local structure of the nodal set
		\cite[Theorem~2.1]{HHT}, exactly $2N$ nodal arcs issue from $p$,
		with tangent directions
		\[
		\theta=\frac{(2j+1)\pi}{2N},
		\qquad j=0,\ldots,2N-1.
		\]
		These arcs divide a sufficiently small disk about $p$ into $2N$
		sectors on which the sign of $u$ alternates. In particular, along
		the ray $\theta=j\pi/N$, the sign of $u$ near $p$ is $(-1)^j$.
		
		
		Choose short radial segments $[p,S]$ and $[p,T]$ along the rays
		$\theta=0$ and $\theta=2\pi/N$, respectively, so that $u>0$ on
		both segments away from $p$. Since $\{u>0\}$ is open and connected,
		it contains a simple arc from $S$ to $T$. Traverse this arc from
		$S$ to $T$. Let $B$ be its first point on $[p,T]$, and let $A$ be
		its last point on $[p,S]$ before it reaches $B$. The subarc
		$\gamma$ from $A$ to $B$ then satisfies
		\[
		\gamma\cap[p,S]=\{A\},\qquad
		\gamma\cap[p,T]=\{B\}.
		\]
		Since $[p,A]\cap[p,B]=\{p\}$, the union
		\[
		J=[p,A]\cup\gamma\cup[B,p]
		\]
		is a Jordan curve with $J\setminus\{p\}\subset\{u>0\}$.
		
		\begin{center}
			\resizebox{.98\linewidth}{!}{%
				\begin{tikzpicture}[
					font=\footnotesize,
					line cap=round,
					line join=round,
					kept/.style={
						draw=blue!65!black,
						line width=1pt
					},
					discarded/.style={
						draw=black!55,
						densely dashed,
						line width=.7pt
					},
					directed/.style={
						postaction={decorate},
						decoration={
							markings,
							mark=at position .5 with {\arrow{>}}
						}
					}
					]
					\foreach \panel/\offset in {1/0,2/7.0}{
						\begin{scope}[xshift=\offset cm]
							\coordinate (p) at (0,0);
							\coordinate (A) at (1.8,0);
							\coordinate (B) at (-1.8,0);
							
							\fill[green!13] (p) circle (.78);
							\foreach \a in {45,225}{
								\fill[red!13] (p) -- (\a:.78)
								arc[start angle=\a,delta angle=90,radius=.78] -- cycle;
							}
							\draw[gray,densely dotted] (p) circle (.78);
							\foreach \a in {45,135,225,315}
							\draw[black!65] (p) -- (\a:.78);
							\foreach \x in {-.52,.52}
							\node at (\x,.16) {$+$};
							\foreach \y in {-.51,.51}
							\node at (0,\y) {$-$};
							
							\ifnum\panel=1
							\draw[black!75] (-3.3,0) -- (3.3,0);
							
							\foreach \xa/\xb/\bend in {
								3.3/2.55/.75, 2.55/1.8/-.85,
								-1.8/.95/-1.65, .95/1.40/.58, 1.40/-3.3/-2.75}{
								\draw[discarded,directed] (\xa,0)
								.. controls +(0,\bend) and +(0,\bend) .. (\xb,0);
							}
							\foreach \x in {-3.3,.95,1.40,2.55,3.3}
							\fill (\x,0) circle (1.05pt);
							
							\node[below right] at (3.3,0)  {$S$};
							\node[above left]  at (-3.3,0) {$T$};
							\node at (0,-2.50) {(a) The arc from $S$ to $T$};
							\else
							\draw[kept] (B) -- (p) -- (A);
							\node at (0,-2.50) {(b) The Jordan curve $J$};
							\fi
							
							\draw[kept,directed] (A)
							arc[start angle=0,end angle=180,radius=1.8];
							\node[above] at (0,1.8) {$\gamma$};
							
							\foreach \P in {p,A,B}
							\fill (\P) circle (1.25pt);
							\node[inner sep=0pt] at (.06,-.25) {$p$};
							\node[above right] at (A) {$A$};
							\node[above left]  at (B) {$B$};
						\end{scope}
					}
				\end{tikzpicture}%
			}
			
			{\footnotesize
				The case $N=2$. In (a), the arc is traversed from $S$ to $T$.
				After its first contact with $[p,T]$ at $B$, it meets $[p,S]$
				twice more. Discarding the dashed portions leaves the subarc
				$\gamma$. In (b), the two negative sectors lie on opposite sides
				of $J$.\par}
		\end{center}
		
		Since $\gamma$ is compact and $p\notin\gamma$, i.e., $\operatorname{dist}(p,\gamma)>0$, the curve $J$
		consists of the two radial segments in a sufficiently small disk
		about $p$. The rays $\theta=\pi/N$ and $\theta=-\pi/N$ lie on
		opposite local sides of $J$, and $u<0$ on both rays sufficiently
		close to $p$. By the Jordan curve theorem, $\{u<0\}$ therefore
		meets both components of $\R^2\setminus J$. Since
		$\{u<0\}\cap J=\varnothing$, this contradicts the connectedness
		of $\{u<0\}$. This proves that $u$ has no interior critical zeros.
	\end{proof}
	
	\begin{corollary}\label{cor:dimension-three}
		The full second eigenspace satisfies $\dim E\leq3$.
	\end{corollary}
	
	\begin{proof}
		Fix $p\in\Om$. Then Lemma \ref{lem:nodal} implies that the linear map $E\ni u\mapsto (u(p),\nabla u(p))\in\mathbb R^3$ is injective, so $\dim E\leq 3$.
	\end{proof}
	
	\subsection{Basic properties of Riemann maps}\label{app:riemann}
	
	We identify $\R^2$ with $\mathbb C$ and let
	$\Disk=\{z\in\mathbb C:|z|<1\}$. From now on, let $\Om$ be a bounded simply
	connected plane domain. The Riemann mapping theorem
	\cite[\S1.2]{Pommerenke} gives a holomorphic bijection
	$F:\Disk\to\Om$ with holomorphic inverse and $F'(z)\neq 0$ for any $z\in\Disk$. Such $F$ is called a Riemann map. Set $\rho=|F'|^2$. Here we introduce some basic properties of the Riemann map for later usage.
	Throughout, $\partial\Om$ may be irregular.
	
	{\bf Boundary points and prime ends.}
	If $p\in\Om$ approaches $\partial\Om$, it eventually leaves each
	compact set $F(\overline{r\Disk})$, so $|F^{-1}(p)|\to1$.
	Even when $p$ tends to a fixed boundary point, different paths may
	lead to different points of the circle. For example, in
	$\Om=\Disk\setminus[0,1)$, the paths
	$p_\pm(x)=(x,\pm\sqrt{\tfrac14-x^2})$,
	$-\tfrac12\leq x<\tfrac12$, approach $(\tfrac12,0)$
	from opposite sides of $[0,1)$. 
	This is the reason why prime ends are used to distinguish these
	ways of approaching the boundary.
	
	Carath\'eodory's boundary correspondence
	\cite[\S2.2--2.4]{Pommerenke} extends $F$ to a homeomorphism
	from $\overline\Disk$ onto the prime-end compactification
	$\overline\Om^{\,P}$ of $\Om$. Each $\zeta\in\partial\Disk$ represents
	one prime end $P_\zeta$. For a sequence $(p_n)$ in $\Om$ this means
	\[
	p_n\rightarrow P_\zeta\quad\text{in }\overline\Om^{\,P}
	\quad\Longleftrightarrow\quad F^{-1}(p_n)\rightarrow\zeta.
	\]

	For the Euclidean closure, $F$ admits a continuous extension
	$\overline\Disk\to\overline\Om$ if and only if $\partial\Om$ is locally connected.
	The extension is a homeomorphism if $\partial\Om$ is a Jordan curve.
	
	{\bf Area.}
	Write $z=x+\mathbf{i}y$ and $F=P+\mathbf{i}Q$, where $P$ and $Q$
	are real valued. Then
	$F'(z)=P_x+\mathbf{i}Q_x$. Write $a=P_x$ and $b=Q_x$. We use $DF(z)$ to denote the real derivative, which is a $2\times2$ matrix. Then the Cauchy--Riemann
	equations $P_x=Q_y$ and $P_y=-Q_x$ give
	\[
	DF(z)=
	\begin{pmatrix}P_x&P_y\\ Q_x&Q_y\end{pmatrix}
	=\begin{pmatrix}a&-b\\ b&a\end{pmatrix}
	=|F'(z)|\begin{pmatrix}
		\cos\alpha&-\sin\alpha\\ \sin\alpha&\cos\alpha
	\end{pmatrix},
	\]
	where $\alpha$ is an argument of $F'(z)$, so that
	$a=|F'(z)|\cos\alpha$ and $b=|F'(z)|\sin\alpha$. 
	Consequently,
	\begin{equation}\label{eq:rm-differential}
		DF\,DF^{\mathsf T}=DF^{\mathsf T}DF=|F'|^2I=\rho I,
		\qquad \det DF=a^2+b^2=\rho>0.
	\end{equation}
	The determinant measures the change of area, which implies
	\begin{equation}\label{eq:rm-area}
		\int_\Om g(y)\,dA(y)
		=\int_\Disk g(F(z))\rho(z)\,dA(z),\quad\forall g\in L^1(\Om).
	\end{equation}
	Taking $g\equiv1$
	yields
	\begin{equation}\label{eq:app-intD}
		\int_\Disk\rho\,dA=\int_\Om 1\,dA=|\Om|<\infty.  
	\end{equation}

	{\bf Harmonicity and subharmonicity.}
	Since $F'$ has no zeros and $\Disk$ is simply connected, there is a
	holomorphic function $L$ with $F'=e^L$
	(see e.g. \cite[Corollary~1.1.3]{Ransford}). Hence $\log\rho=2\operatorname{Re}L$
	is harmonic. To compute $\Delta\rho$, recall $F'=a+\mathbf{i}b$ with $a,b$ being harmonic.
	Then $\Delta(a^2)=2a\Delta a+2|\nabla a|^2=2|\nabla a|^2$
	and similarly for $b$. The Cauchy--Riemann equations for $F'$ give
	$|\nabla a|^2=|\nabla b|^2=|F''|^2$. Consequently,
	\[
	\Delta\log\rho=0,\qquad
	\Delta\rho=\Delta(a^2+b^2)
	=2|\nabla a|^2+2|\nabla b|^2=4|F''|^2\geq0.
	\]
	Thus
	$\rho$ is subharmonic, so its value at the center of a disk $B\Subset\Disk$
	is at most its average over $B$.

	{\bf Dirichlet energy and the zero boundary condition.}
	For $u\in H_0^1(\Om)$, let $v=u\circ F$ be its pullback to the
	disk. We next show that $u\in H^1_0(\Om)$ implies $v\in H^1_0(\Disk)$, even when $F$ cannot  extend continuously to the closed disk.
	
	For $u\in C^1(\Omega)\cap H^1_0(\Om)$ and $v=u\circ F$, 
	by the chain rule and \eqref{eq:rm-differential},
	\begin{equation}\label{eq:app-navz}
		\nabla v(z)=DF(z)^{\mathsf T}\nabla u(F(z)),\qquad
		|\nabla v(z)|^2=\rho(z)|\nabla u(F(z))|^2.
	\end{equation}
	Applying \eqref{eq:rm-area} to $|\nabla u|^2$
	and $u^2$ gives
	\begin{equation}\label{eq:rm-energy}
		\int_\Disk|\nabla v|^2\,dA=\int_\Om|\nabla u|^2\,dA,
		\qquad
		\int_\Disk\rho v^2\,dA=\int_\Om u^2\,dA.
	\end{equation}
	Choose
	$u_n\in C_c^\infty(\Om)$ with $u_n\to u$ in $H^1(\Om)$. Then
	$v_n=u_n\circ F$ belongs to $C_c^\infty(\Disk)$ because
	$F^{-1}(\operatorname{supp}u_n)$ is a compact subset of $\Disk$.
	Applying \eqref{eq:rm-energy} to $u_n-u_m$ gives
	\[
	\|\nabla(v_n-v_m)\|_{L^2(\Disk)}
	=\|\nabla(u_n-u_m)\|_{L^2(\Om)}\rightarrow0.
	\]
	The Poincar\'e
	inequality gives $\|v_n-v_m\|_2\leq C\|\nabla(v_n-v_m)\|_2$, so $v_n\to \tilde v$ in $H^1_0(\Disk)$. On any compact set
	$K\subset\Disk$, set $c_K=\min_K\rho>0$, then \eqref{eq:rm-area} gives
	\[
	c_K\int_K|v_n-v|^2\,dA
	\leq\int_\Disk\rho\,|v_n-v|^2\,dA
	=\int_\Om|u_n-u|^2\,dA\rightarrow0.
	\]
	Thus $\tilde v=v=u\circ F$ on every such $K$, hence almost
	everywhere in $\Disk$. This proves $u\circ F=\tilde v\in H_0^1(\Disk)$. Moreover, by taking the limit, we can get 
	\eqref{eq:rm-energy} for $u\in H^1_0(\Om)$. Applying the same
	argument to $F^{-1}$ shows that the pullback is an isometry from $H^1_0(\Om)$ onto
	$H^1_0(\Disk)$.
	
	{\bf The Laplacian and the eigenvalue equation.}
	For $u\in C^2(\Om)$, the chain rule and $F=P+\mathbf{i}Q$ give
	\[
	\Delta v=u_{11}|\nabla P|^2+2u_{12}\nabla P\cdot\nabla Q
	+u_{22}|\nabla Q|^2+u_1\Delta P+u_2\Delta Q.
	\]
	Since $P,Q$ are harmonic, $\Delta P=\Delta Q=0$. By
	\eqref{eq:rm-differential}, $\nabla P\cdot\nabla Q=0$ and
	$|\nabla P|^2=|\nabla Q|^2=\rho$, so
	\begin{equation}\label{eq:rm-laplacian}
		\Delta(u\circ F)=\rho\,(\Delta u)\circ F.
	\end{equation}
	In particular, harmonic functions remain harmonic after composition
	with $F$. 
	
	Now suppose $u\in H^1_0(\Om)$ solves $-\Delta u=\lambda u$ weakly.
	For $\varphi\in C_c^\infty(\Disk)$, set $\psi=\varphi\circ F^{-1}$.
	Then $\psi\in C_c^\infty(\Om)$ and $\psi\circ F=\varphi$.
	Then \eqref{eq:app-navz} and \eqref{eq:rm-area} give
	\[
	\begin{aligned}
		\int_\Disk\nabla v\cdot\nabla\varphi\,dA
		=\int_\Om\nabla u\cdot\nabla\psi\,dA
		=\lambda\int_\Om u\psi\,dA
		=\lambda\int_\Disk\rho v\varphi\,dA.
	\end{aligned}
	\]
	Thus $v\in H^1_0(\Disk)$ solves $-\Delta v=\lambda\rho v$.
Since $v(z)=0$ if and only if $u(F(z))=0$, the homeomorphism $F$ maps each nodal domain of $v$ onto a nodal domain of $u$. Moreover, since $DF$ is invertible, the gradient formula \eqref{eq:app-navz} shows that interior critical zeros correspond as well.
	
	{\bf Green functions.}
	Let $G_{O}$ denote the Dirichlet Green function of $-\Delta$ on a bounded domain $O\subset\mathbb R^2$. By the subordination principle \cite[Theorem~4.4.4]{Ransford}, $G_\Disk(z,w)\leq G_{\Om}(F(z),F(w))$, and applying it to $F^{-1}$ gives the reverse inequality. Hence, for distinct $z,w\in\Disk$,
\begin{align}\label{eq:rm-green}
	G_{\Om}(F(z),F(w))=G_\Disk(z,w)
	&=\frac1{2\pi}\log\left|\frac{1-\overline w z}{z-w}\right|\nonumber\\
	&=\frac1{4\pi}
	\log\!\left(1+
	\frac{(1-|z|^2)(1-|w|^2)}{|z-w|^2}\right).
\end{align}

	{\bf Approximation from within.}
For $0<r<1$, $F$ is holomorphic and injective on a neighborhood of $\overline{r\Disk}$. Since $F$ is a homeomorphism, $\Om_r:=F(r\Disk)$ satisfies
\[
\overline{\Om_r}=F(\overline{r\Disk})\Subset\Om,
\qquad \partial\Om_r=F(r\partial\Disk).
\]
The curve $\gamma_r(\theta)=F(re^{\mathbf{i}\theta})$ is real analytic and one-to-one modulo $2\pi$.  Moreover,
	\[
	\gamma_r'(\theta)=\mathbf{i}r e^{\mathbf{i}\theta}F'(re^{\mathbf{i}\theta}),
	\qquad d\sigma=|\gamma_r'(\theta)|\,d\theta
	=r|F'(re^{\mathbf{i}\theta})|\,d\theta.
	\]
	Its speed is positive, so each $\Om_r$ is an analytic Jordan domain.
	This explains why Section~\ref{sec:exhaustion} can use smooth
	boundary estimates on $\Om_r$ even when $\partial\Om$ is irregular.

	\section{Boundary estimates in the conformal disk}\label{sec:boundary}

	Fix a Riemann map $F:\Disk\to\Om$ and set $\rho=|F'|^2$. In this section,
	for each $u\in E\setminus\{0\}$, we want to determine how $v=u\circ F$ vanishes at
	points of the unit circle and which of these points are approached by
	its interior nodal line. In particular, we will prove in Proposition~\ref{prop:nodal-types} that
	the closure of the interior nodal line in $\overline{\Disk}$ is a
	simple closed curve contained in $\Disk$, or a simple closed curve meeting
	the circle at exactly one point, or a simple arc meeting the circle
	only at its two distinct endpoints.

	Since \eqref{eq:rm-area} gives $\int_\Disk\rho\,dA=|\Om|<\infty$, we have
	\begin{equation}\label{eq:collar-mass}
		M(\delta):=\lambda\int_{\{z\in\Disk:1-|z|<\delta\}}\rho\,dA\rightarrow0,\quad
		\delta\downarrow0.
	\end{equation}

	Although the Riemann map $F:\Disk\to \Omega$ might not admit a continuous extension to $\overline{\Disk}$, the following lemma shows that $v=u\circ F$ can always be extended continuously by zero to $\partial{\Disk}$.
	
	\begin{lemma}\label{lem:first-bound}
		For every second eigenfunction $u$, its pullback $v=u\circ F$ satisfies
		\[
		v\in H^1_0(\Disk),\qquad -\Delta v=\lambda\rho v,\qquad
		|v(z)|\leq C\|u\|_2\,(1-|z|).
		\]
	\end{lemma}
	\begin{proof}
		Note from Section \ref{app:riemann} that
		$v=u\circ F\in H^1_0(\Disk)$ satisfies $-\Delta v=\lambda\rho v$ in $\Disk$. Thus, it remains to prove the pointwise estimate $|v(z)|\leq C\|u\|_2\,(1-|z|)$.
		
		Although $\rho(z)$ might be unbounded near $\partial\Disk$, we still have
		\[
		\int_{\mathbb D}|\lambda\rho v|\,dA
		=\lambda\int_\Omega |u|\,dA
		\leq \lambda|\Omega|^{1/2}\|u\|_{L^2(\Omega)}<\infty,
		\]
		namely $\lambda\rho v\in L^1(\Disk)$. Then  the Green representation formula gives
		\[
		v(z)=\lambda\int_\Disk G_\Disk(z,w)v(w)\rho(w)\,dA,
		\qquad \forall z\in\Disk.
		\]
		Here this formula holds for any $z\in\Disk$ because both sides are continuous functions.
		
		Since $F(\Disk)=\Om\Subset B=B_{R_B}(0)$, the subordination principle for Green
		functions \cite[Theorem~4.4.4]{Ransford} gives
		\begin{equation}\label{eq:sec3-GDGB}
			G_\Disk(z,w)\leq G_B(F(z),F(w)),
			\qquad z,w\in\Disk,\ z\ne w.
		\end{equation}
		The disk Green formula gives
		\begin{align}\label{Sec 3 Lem 1 f-1}
			0\leq G_B(x,y)\leq\frac1{2\pi}\log\frac{2R_B}{|x-y|},\quad \int_{B}G_B(x,y)^2\,dA\leq C_B^2.
		\end{align}
		Since $\int_0^{2R_B}s\log^2(2R_B/s)\,ds<\infty$, it follows that
		\begin{align}\label{Sec 3 f-1}
			\int_\Disk G_\Disk(z,w)^2\rho(w)\,dA
			\leq\int_\Om G_B(F(z),y)^2\,dA
			\leq C_B^2,
			\qquad z\in\Disk.
		\end{align}
		Then by the Cauchy--Schwarz inequality, \eqref{Sec 3 f-1} and \eqref{eq:rm-energy}, 
		we have, for every $z\in\Disk$,
		\begin{align}\label{Sec 3 f-0}
			|v(z)|&\leq \lambda\left(\int_\Disk G_\Disk(z,w)^2\rho(w)\,dA\right)^{1/2}
			\left(\int_\Disk |v(w)|^2\rho(w)\,dA\right)^{1/2}\nonumber\\
			&\leq C_B\lambda\|u\|_{L^2(\Om)}.
		\end{align}
		Taking the supremum over $z\in\Disk$ gives
		$\|v\|_\infty\leq C_B\lambda\|u\|_2$.

		For $\delta>0$, we define
		\[
		Tf(z):=\lambda\int_{\{1-|w|<\delta\}}
		G_\Disk(z,w)\rho(w)f(w)\,dA.
		\]
		We claim that, for every $z\in\Disk$,
		\begin{equation}\label{eq:two-norms}
			T1(z)\leq C_B\sqrt{\lambda M(\delta)},\qquad
			T(1-|\cdot|)(z)\leq C M(4\delta)(1-|z|),
		\end{equation}
		where $M(\delta)$ is defined in \eqref{eq:collar-mass}.
		
		Indeed, Cauchy--Schwarz gives
		\begin{align*}
			T1(z)
			&\leq \lambda
			\left(\int_\Disk G_\Disk(z,w)^2\rho(w)\,dA\right)^{1/2}
			\left(\int_{\{1-|w|<\delta\}}\rho(w)\,dA\right)^{1/2}\\
			&\leq C_B\sqrt{\lambda M(\delta)}.
		\end{align*}
		For the second estimate, fix $z\in\Disk$ and write
		$t=1-|z|$, $b=1-|w|$. By the disk Green formula,
		\begin{align}\label{Sec 3 G-f1}
			G_\Disk(z,w)=\frac1{4\pi}
			\log\!\left(1+
			\frac{(1-|z|^2)(1-|w|^2)}{|z-w|^2}\right).
		\end{align}
		We divide the integration on $\{1-|w|<\delta\}$ into two parts.
		
		{\bf Case 1.} If $|w-z|\geq t/2$, then $b\leq t+|w-z|\leq3|w-z|$. Hence
		\[
		G_\Disk(z,w)\frac bt
		\leq C\frac{tb}{|z-w|^2}\frac bt
		\leq C,
		\]
		and
		\[\lambda\int_{\{1-|w|<\delta\}\cap\{|w-z|\geq t/2\}}
		G_\Disk(z,w)\frac{b}{t}\rho(w)\,dA\leq CM(\delta)<CM(4\delta).\]

		{\bf Case 2.} If $|w-z|< t/2$, we have $t/2<b=1-|w|<3t/2$ for $w\in B(z,t/2)$. Then $B(z,t/2)$ meets
		$\{1-|w|<\delta\}$ only if $t<2\delta$, in which case
		\[
		B(z,3t/4)\subset\{w\in\Disk:1-|w|<4\delta\}.
		\]
		For each $w\in B(z,t/2)$, the inclusion
		$B(w,t/4)\subset B(z,3t/4)$ and the subharmonicity of
		$\rho=|F'|^2$ give
		\[
		\sup_{B(z,t/2)}\rho
		\leq Ct^{-2}\int_{B(z,3t/4)}\rho\,dA.
		\]
		For $0<s:=|z-w|<t/2$, we have $b\leq t+s<3t/2$. Since
		$1-|z|^2\leq 2t$ and $1-|w|^2\leq 2b<3t$, the disk Green formula \eqref{Sec 3 G-f1} gives
		\[
		G_\Disk(z,w)\frac{b}{t}
		\leq \frac{3}{8\pi}\log\!\left(1+\frac{6t^2}{s^2}\right)
		\leq \frac{3}{8\pi}\left(\log 7+2\log\frac{t}{s}\right)\leq C\left(1+\log\frac{t}{s}\right).
		\]
		Bounding $\rho(w)$ by $\sup_{B(z,t/2)}\rho$ and integrating in
		polar coordinates centered at $z$, we obtain
		{\allowdisplaybreaks
			\begin{align}\label{eq:local-log}
				\lambda\int_{B(z,t/2)}G_\Disk(z,w)\frac bt\,\rho(w)\,dA
				&\leq C\lambda\sup_{B(z,t/2)}\rho
				\int_0^{t/2}\bigl(1+\log(t/s)\bigr)s\,ds\nonumber\\
				&\leq C\lambda t^2\sup_{B(z,t/2)}\rho
				\leq C\lambda \int_{B(z,3t/4)}\rho\,dA\nonumber\\
				&\leq C\lambda \int_{\{1-|w|<4\delta\}}\rho\,dA =CM(4\delta).
			\end{align}
		}%
		Adding the contribution from
		$|w-z|\geq t/2$ proves \eqref{eq:two-norms}.

		Since $M(4\delta)\to0$ as $\delta\downarrow0$, fix small $\delta>0$ so that
		\begin{equation}\label{eq:two-norms2}
			T1\leq\tfrac12,\qquad
			T(1-|\cdot|)(z)\leq\tfrac12(1-|z|).
		\end{equation}
		Next, we need to estimate the remaining integral part,
		\[
		h(z):=v(z)-Tv(z)
		=\lambda\int_{\{1-|w|\geq\delta\}}
		G_\Disk(z,w)\rho(w)v(w)\,dA.
		\]
		If $1-|z|<\delta/2$, then $|z-w|\geq\delta/2$ on $\{1-|w|\geq\delta\}$. The Green formula \eqref{Sec 3 G-f1} gives
		$G_\Disk(z,w)\leq C_\delta(1-|z|)$, and hence
		\[
		|h(z)|\leq C_\delta(1-|z|)\int_\Om|u|\,dA
		\leq C_\delta(1-|z|)\|u\|_2 .
		\]
		If $1-|z|\geq\delta/2$, the Cauchy--Schwarz inequality and
		\eqref{Sec 3 f-1} give $|h(z)|\leq C_B\lambda\|u\|_2$.
		Then, 
		we conclude that
		\[
		|h(z)|\leq C_\delta(1-|z|)\|u\|_2
		\qquad z\in\Disk.
		\]
		
		Finally, iterating the identity $v=h+Tv$ $N$ times, we obtain
		\[
		v=\sum_{n=0}^{N-1}T^nh+T^Nv .
		\]
		By positivity of $T$ and \eqref{eq:two-norms2}, we have
		\[
		|T^nh(z)|\leq 2^{-n}C_\delta(1-|z|)\|u\|_2,
		\qquad
		|T^Nv(z)|\leq 2^{-N}\|v\|_\infty .
		\]
		Letting $N\to\infty$ and summing the geometric series yields
		\[
		|v(z)|\leq 2C_\delta(1-|z|)\|u\|_2
		\qquad z\in\Disk . 
		\]
		The proof is complete.
	\end{proof}

	\subsection{Successive harmonic terms in the half-plane}
	
	For $p\in\partial\Disk$, we use the coordinates
	\[
	z=s+\mathbf{i}\,t,\qquad \Phi_p(z)=F(pe^{\mathbf{i}\,z}),\qquad B_R^+=\{z : |z|<R,\ t>0\}.
	\]
	The following figure illustrates the map $\Phi_p$ in the case where $F$ extends smoothly to the boundary:
	
	
	
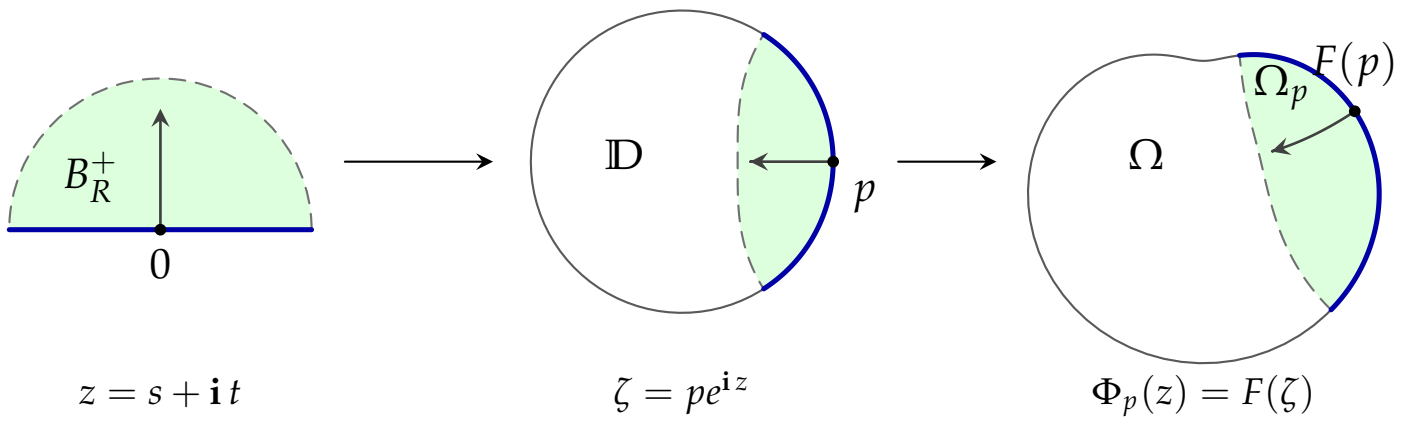
\begin{center}
		\begin{tikzpicture}[
			scale=1.00, font=\footnotesize, >=stealth,
			line cap=round, line join=round,
			patch/.style={fill=green!13,draw=black!56,thin,densely dashed},
			boundary/.style={draw=blue!65!black,line width=.95pt},
			radial/.style={->,draw=black!75,line width=.5pt},
			note/.style={font=\scriptsize,anchor=base},
			declare function={
				fx(\s,\t,\b)=exp(-\t)*cos(deg(\s))
				-\b*exp(-2*\t)*sin(deg(2*\s));
				fy(\s,\t,\b)=exp(-\t)*sin(deg(\s))
				+\b*exp(-2*\t)*cos(deg(2*\s));
			}]
			
			\path (-1.45,0) -- (8.35,0);
			
			\def\chartRadius{1}
			\def\imageplot#1#2#3{plot[domain=#1]
				({fx(#2,#3,\bend)},{fy(#2,#3,\bend)})}
			
			\begin{scope}[yshift=-.45cm]
				\draw[patch] (\chartRadius,0) arc (0:180:\chartRadius) -- cycle;
				\draw[boundary] (-\chartRadius,0) -- (\chartRadius,0);
				\draw[radial] (0,0) -- (0,.8*\chartRadius);
				\fill (0,0) circle (1.1pt) node[below] {$0$};
				\node at (-.46,.35) {$B_R^+$};
			\end{scope}
			
			\foreach \offset/\bend/\region/\marked/\placement/\lift in
			{3.45/0/{\Disk}/{p}/{below right}/0pt,
				6.90/{1/3}/{\Om}/{F(p)}/{above}/1pt}{
				\begin{scope}[shift={(\offset,0)},samples=90,variable=\a]
					\draw[black!65,thin]
					\imageplot{-pi:pi}{\a}{0} -- cycle;
					
					\draw[patch]
					\imageplot{-\chartRadius:\chartRadius}{\a}{0}
					-- plot[domain=0:180]
					({fx(\chartRadius*cos(\a),\chartRadius*sin(\a),\bend)},
					{fy(\chartRadius*cos(\a),\chartRadius*sin(\a),\bend)})
					-- cycle;
					
					\draw[boundary] \imageplot{-\chartRadius:\chartRadius}{\a}{0};
					\draw[radial] \imageplot{0:.8*\chartRadius}{0}{\a};
					
					\fill (1,{\bend}) circle (1.1pt)
					node[\placement,yshift=\lift] {$\marked$};
					\node at (-.38,.05) {$\region$};
				\end{scope}
			}
			
			\draw[->,thin] (1.22,0) -- (2.20,0);
			\draw[->,thin] (4.88,0) -- (5.53,0);
			\node at (7.42,.49) {$\Om_p$};
			
			\node[note] at (0,-1.60)    {$z=s+\mathbf{i}\,t$};
			\node[note] at (3.45,-1.60) {$\zeta=pe^{\mathbf{i}\,z}$};
			\node[note] at (6.90,-1.60) {$\Phi_p(z)=F(\zeta)$};
		\end{tikzpicture}
	\end{center}
	
	With $p$ fixed, write $v=u\circ\Phi_p$ and $\varrho=|\Phi_p'|^2$.
	For $0<h<1$, the injectivity of the chart and $|pe^{\mathbf{i}z}|=e^{-t}\geq e^{-h}>1-h$ give
	\begin{equation}\label{eq:local-mass}
		-\Delta v=\lambda\varrho v,\qquad
		\lambda\int_{B_h^+}\varrho\,dA\leq \lambda\int_{\{w\in\Disk: 1-|w|<h\}}\rho\,dA= M(h).
	\end{equation}

	For $1\leq k\leq4$, let $X_k$ denote the space of real-valued
	continuous functions on $B_R^+$ for which the weighted supremum norm
	\begin{equation}\label{eq:sec3-fxk}
		\|f\|_{X_k}
		:=\sup_{z\in B_R^+}\frac{|f(z)|}{t|z|^{k-1}},
		\qquad t=\operatorname{Im}z,
	\end{equation}
	is finite. Each $X_k$ is a Banach space, since the map
	\[
	f\longmapsto \frac{f(z)}{t|z|^{k-1}}
	\]
	is an isometric isomorphism from $X_k$ onto the space
	$C_b(B_R^+)$ of bounded continuous functions equipped with
	the supremum norm. Moreover, for $1\leq k\leq3$,
	\[
	X_{k+1}\subset X_k,\qquad
	\|f\|_{X_k}\leq R\|f\|_{X_{k+1}}.
	\]
	For convenience, set
	\[
	P_k(z)=\operatorname{Im}(z^k).
	\]
	For the half-plane Green kernel and its coefficients, write
	\begin{align}\label{Sec 3 Green half}
		G(z,w)=\frac1{2\pi}\log\left|\frac{z-\bar w}{z-w}\right|,\qquad
		b_j(w)=-\frac{\operatorname{Im}(w^{-j})}{\pi j}.
	\end{align}
	Define
	\begin{equation}\label{eq:sec3-kmzw}
		K_m(z,w):=G(z,w)-\sum_{j=1}^m P_j(z)b_j(w),\end{equation}
	\begin{equation}\label{eq:sec3-Tmfz0}T_m f(z):=\lambda\int_{B_R^+}K_m(z,w)\varrho(w)f(w)\,dA.
	\end{equation}
	
	\begin{lemma}\label{lem:green-kernel}
		
		For $0<R<1/4$, $1\leq k\leq4$ and $m\in\{k-1,k\}$,
		\begin{equation}\label{eq:kernel-norm}
			\|T_m f\|_{X_k}\leq C_k M(2R)\|f\|_{X_k}.
		\end{equation}
		If $m=k$, then $T_k f(z)=o(t|z|^{k-1})$ as $z\to0$, uniformly
		in $p\in\partial\Disk$ and $\|f\|_{X_k}\leq1$.
	\end{lemma}
	
	\begin{proof}
		Write $\eta=\operatorname{Im}w$ and recall that
		$t=\operatorname{Im}z$. By homogeneity, we may assume $\|f\|_{X_k}\leq1$.
		Then $|f(w)|\leq\eta|w|^{k-1}$, and hence
		\begin{equation}\label{eq:sec3-Tmfz}
			\frac{|T_mf(z)|}{t|z|^{k-1}}
			\leq\lambda\int_{B_R^+}
			\frac{|K_m(z,w)|\,\eta|w|^{k-1}}{t|z|^{k-1}}
			\varrho(w)\,dA.
		\end{equation}
		To estimate the integral on the right-hand side, we consider the following two cases:
		
		\textbf{Case 1:} For $|w|>2|z|$, the expansion of the logarithm gives
		\[
		\begin{aligned}
			G(z,w)
			&=\frac1{2\pi}\operatorname{Re}
			\bigl(\log(1-z/\bar w)-\log(1-z/w)\bigr)\\
			&=\frac1{2\pi}\operatorname{Re}
			\sum_{j=1}^\infty
			\frac{z^j}{j}\bigl(w^{-j}-\bar w^{-j}\bigr)
			=\sum_{j=1}^\infty P_j(z)b_j(w).
		\end{aligned}
		\]
		Using $z^j-\bar z^j
		=(z-\bar z)(z^{j-1}+z^{j-2}\bar z
		+\cdots+\bar z^{j-1})$ gives
		$|\operatorname{Im}(z^j)|\leq j|\operatorname{Im}z||z|^{j-1}$. Applying the same
		inequality to $1/w$, we obtain
		\begin{align}\label{Sec 3 f-4}
			|P_j(z)|\leq jt|z|^{j-1},\qquad
			|b_j(w)|\leq\frac{\eta}{\pi|w|^{j+1}}.
		\end{align}
		Since $|z|/|w|<1/2$, using \eqref{Sec 3 f-4}, the kernel $K_m$ satisfies
		\[
		|K_m(z,w)|
		\leq\frac{t\eta}{\pi}
		\sum_{j=m+1}^\infty j\frac{|z|^{j-1}}{|w|^{j+1}}
		\leq C_m\frac{t\eta|z|^m}{|w|^{m+2}}.
		\]
		Consequently,
		\begin{align}\label{Sec 3 Kernel-1}
			\frac{|K_m(z,w)|\,\eta|w|^{k-1}}{t|z|^{k-1}}
			\leq& C_m\left(\frac{\eta}{|w|}\right)^2
			\left(\frac{|z|}{|w|}\right)^{m+1-k}\nonumber\\
			\leq&
			\begin{cases}
				C_k, & m=k-1,\\
				C_k|z|/|w|, & m=k.
			\end{cases}
		\end{align}
		Together with \eqref{eq:sec3-Tmfz} and \eqref{eq:local-mass}, we obtain
		\[\lambda\int_{B_R^+\cap\{|w|>2|z|\}}
		\frac{|K_m(z,w)|\,\eta|w|^{k-1}}{t|z|^{k-1}}
		\varrho(w)\,dA
		\leq C_k\lambda\int_{B_R^+}
		\varrho(w)\,dA\leq C_kM(2R).\]
		
		\textbf{Case 2:} For $|w|\leq2|z|$ and $1\leq j\leq m\leq k$, \eqref{Sec 3 f-4} gives
		\[
		\frac{|P_j(z)b_j(w)|\,\eta|w|^{k-1}}{t|z|^{k-1}}
		\leq \frac{j}{\pi}\left(\frac{\eta}{|w|}\right)^2
		\left(\frac{|w|}{|z|}\right)^{k-j}
		\leq C_k.
		\]
		Together with $(|w|/|z|)^{k-1}\leq2^{k-1}$, 
		it follows from \eqref{eq:sec3-kmzw} that
		\begin{align*}
			&\lambda\int_{B_R^+\cap\{|w|\leq 2|z|\}}
			\frac{|K_m(z,w)|\,\eta|w|^{k-1}}{t|z|^{k-1}}
			\varrho(w)\,dA\\
			\leq &C_kM(2R)+2^{k-1}\lambda\int_{B_R^+\cap\{|w|\leq 2|z|\}}G(z,w)
			\frac{\eta}{t}
			\varrho(w)\,dA,
		\end{align*}
		so it remains to estimate
		$G(z,w)\eta/t$. The half-plane Green formula \eqref{Sec 3 Green half} gives
		\begin{align}\label{Sec 3 G-0}
			4\pi G(z,w)=\log\left(1+\frac{4t\eta}{|z-w|^2}\right).  
		\end{align}
		If $|z-w|\geq t/2$, then $\eta\leq t+|z-w|\leq3|z-w|$, so
		\[
		G(z,w)\frac{\eta}{t}
		\leq C\frac{\eta^2}{|z-w|^2}\leq C.
		\]
		If $|z-w|< t/2$, then on $B(z,t/2)$ we have $t/2<\eta<3t/2$. Hence \eqref{Sec 3 G-0} gives
		\begin{align}\label{Sec 3 G-1}
			G(z,w)\frac{\eta}{t}
			\leq& \frac{3}{8\pi}
			\log\!\left(1+\frac{6t^2}{|z-w|^2}\right)
			\leq \frac{3}{8\pi}
			\left(\log 7+2\log\frac{t}{|z-w|}\right)\nonumber\\
			\leq& C\left(1+\log\frac{t}{|z-w|}\right).
		\end{align} 
        Combining the analogous estimate in \eqref{eq:local-log} with \eqref{Sec 3 G-1}, we obtain
\[
\begin{aligned}
	\lambda\int_{B(z,t/2)}G(z,w)\frac{\eta}{t}\varrho(w)\,dA
	&\leq C\lambda\sup_{B(z,t/2)}\varrho
	\int_{B(z,t/2)}
	\left(1+\log\frac{t}{|z-w|}\right)\,dA\\
	&\leq C\lambda t^2\sup_{B(z,t/2)}\varrho
	\leq C\lambda\int_{B(z,3t/4)}\varrho\,dA
	\leq C M(2R).
\end{aligned}
\]
Here $B(z,3t/4)\subset B_{2R}^+$ since $t\leq|z|<R$. Together, these estimates prove \eqref{eq:kernel-norm}.
		
		Finally, suppose $m=k$ and $4|z|<h<R$. Applying the same estimates with $R$ replaced by $h$ bounds the normalized integral over $\{|w|<h\}$ by $C_k M(2h)$. On $|w|\geq h$, the estimate for $|w|>2|z|$ (see \eqref{Sec 3 Kernel-1})
		contains the factor $|z|/|w|\leq|z|/h$. Thus
		\[
		\sup_{\substack{p\in\partial\Disk\\ \|f\|_{X_k}\leq1}}
		\frac{|T_kf(z)|}{t|z|^{k-1}}
		\leq C_k\left(M(2h)+\frac{|z|}{h}M(2R)\right).
		\]
		Letting first $z\to0$ and then $h\downarrow0$ gives the desired
		uniform estimate $T_k f(z)=o(t|z|^{k-1})$, since $M(2h)\to0$. The proof is complete.
	\end{proof}
	
	We have the following lemma for the full eigenspace $E$.

	\begin{lemma}\label{lem:boundary-terms}
		
		Fix $0<R<1/4$ such that $\max_{1\leq j\leq4}C_jM(2R)<1/2$ in
		Lemma~\ref{lem:green-kernel}. There exist linear subspaces
		$E_k(p)$, $1\leq k\leq4$, and linear functionals
		$L_k(p):E_k(p)\to\R$, $1\leq k\leq3$, satisfying
		\[
		E_1(p)=E,\qquad E_{k+1}(p)=\ker L_k(p)\subset E_k(p)
		\qquad 1\leq k\leq3.
		\]
		For $u\in E_k(p)$, 
		\begin{align}\label{Sec 3 Lem eistimate}
			\|u\circ\Phi_p\|_{X_k}\leq C\|u\|_2\qquad
			\mathrm{for}\quad 1\leq k\leq4.
		\end{align}
		Moreover,
		\begin{equation}\label{eq:leading-term}
			u(\Phi_p(z))=(L_k(p)u)P_k(z)+o(t|z|^{k-1})\qquad 1\leq k\leq3 .
		\end{equation}
		The remainder is uniform in $p\in \partial\Disk$ and $u\in E_k(p)$ with $\|u\|_2\leq1$.
		The map $(p,u)\mapsto L_k(p)u$ is continuous on $p\in\partial\Disk$ and $u\in E_k(p)$.
	\end{lemma}
	
	\begin{proof}
		Write $v=u\circ\Phi_p$.
		Using Lemma~\ref{lem:first-bound} and $1-|pe^{\mathbf{i}\,z}|=1-e^{-t}\leq t$, we have
		\[
		|v(z)|\leq C\|u\|_2(1-e^{-t})\leq C\|u\|_2\,t .
		\]
		This gives the $X_1$ estimate on $E_1(p)=E$.
		
		Now we use an induction argument.
		Suppose that $1\leq k\leq3$ and that
		$\|v\|_{X_k}\leq C\|u\|_2$ for $u\in E_k(p)$, uniformly in $p$.
		Set $H=v-T_{k-1}v$. Since $-\Delta v=\lambda\varrho v$,
		$-\Delta_zG(z,w)=\delta_w$, and each $P_j$ is harmonic, it follows from \eqref{eq:sec3-kmzw}-\eqref{eq:sec3-Tmfz0} that
		$\Delta H=0$ in $B_R^+$. Moreover, \eqref{eq:kernel-norm} gives $$\|H\|_{X_k}\leq \|v\|_{X_k}+ \|T_{k-1}v\|_{X_k}\leq (1+C(R))\|v\|_{X_k}\leq C\|u\|_2,$$ so
		\begin{align}\label{Sec 3 Lem 3 f-1}
			|H(z)|\leq C\|u\|_2\,t|z|^{k-1}.
		\end{align}
		Thus $H$ extends continuously by zero to $\{z: t=\operatorname{Im} z=0\} \cap B_R$, and its odd
		reflection is harmonic in $B_R$. Its expansion at the origin has the form
		\[
		H(z)=h_0+\sum_{j=1}^{\infty}
		\bigl( l_j\operatorname{Re}(z^j)+h_j\operatorname{Im}(z^j)\bigr).
		\]
		By the oddness with respect to the real axis and the estimate $H(z)=O(|z|^k)$ in
		\eqref{Sec 3 Lem 3 f-1}, we obtain
		\[
		H(z)=h_kP_k(z)+\sum_{j=k+1}^{\infty}h_jP_j(z),
		\]
		where $h_k$ may vanish. We claim that 
		\begin{align}\label{Sec 3 Lem 3 f-2}
			|h_k|+\|H-h_kP_k\|_{X_{k+1}}\leq C_R\|u\|_2 .
		\end{align}
		
		For $0<r<R$, the Fourier coefficient formula and the bound
		$|H(z)|\leq C\|u\|_2|z|^k$ give
		\[
		|h_j|
		=\left|\frac{2}{\pi r^j}\int_0^\pi
		H(re^{\mathbf{i}\,\theta})\sin(j\theta)\,d\theta\right|
		\leq C\|u\|_2 r^{k-j}.
		\]
		Letting $r\uparrow R$, we obtain
		$|h_j|\leq C\|u\|_2 R^{k-j}$ for every $j\geq k$.
		In particular, $|h_k|\leq C\|u\|_2$. For $|z|\leq R/2$,
		the estimate $|P_j(z)|\leq jt|z|^{j-1}$ gives
		\[
		\begin{aligned}
			|H(z)-h_kP_k(z)|
			&\leq \sum_{j=k+1}^{\infty}|h_j|\,jt|z|^{j-1}\\
			&\leq \frac{C}{R}\|u\|_2\,t|z|^k
			\sum_{j=k+1}^{\infty}j
			\left(\frac{|z|}{R}\right)^{j-k-1}
			\leq C_R\|u\|_2\,t|z|^k .
		\end{aligned}
		\]
		For $R/2<|z|<R$, the bounds for $H$ and $h_k$ give directly
		\[
		|H(z)-h_kP_k(z)|
		\leq C\|u\|_2\,t|z|^{k-1}
		\leq \frac{2C}{R}\|u\|_2\,t|z|^k .
		\]
		Dividing by $t|z|^k$ and taking the supremum over $B_R^+$ yields \eqref{Sec 3 Lem 3 f-2}.

		By definition, $K_{k-1}(z,w)-K_k(z,w)=P_k(z)b_k(w)$. Define
		\begin{equation}\label{eq:kernel-expansion}
			\begin{aligned}
				L_k(p):E_k(p)\to \R,\qquad  L_k(p)u
				:=h_k+\lambda\int_{B_R^+}b_k(w)\varrho(w)v(w)\,dA.
			\end{aligned}
		\end{equation}
		Note that \eqref{Sec 3 f-4}, the definition \eqref{eq:sec3-fxk} of $\|\cdot\|_{X_k}$ and \eqref{eq:local-mass} give
		\[
		|b_k(w)v(w)|
		\leq C\|v\|_{X_k}
		\left(\frac{\operatorname{Im}w}{|w|}\right)^2
		\leq C\|v\|_{X_k},
		\qquad
		\lambda\int_{B_R^+}\varrho\,dA\leq M(R),
		\]
		so the integral in \eqref{eq:kernel-expansion} is well defined.
		Then $v=H+T_{k-1}v$ and \eqref{eq:sec3-Tmfz0} give
		\begin{align}\label{eq:sec3-v=}
			v=(L_k(p)u)P_k
			+(H-h_kP_k)+T_kv .
		\end{align}
		Combining \eqref{Sec 3 Lem 3 f-2} with Lemma~\ref{lem:green-kernel}, we obtain
		\begin{align*}
			v=(L_k(p)u)P_k+O(t|z|^k)+o(t|z|^{k-1})=(L_k(p)u)P_k+o(t|z|^{k-1}).
		\end{align*}
		This proves \eqref{eq:leading-term}.
		
		Now let $u\in E_{k+1}(p):=\ker L_k(p)$ and set $g=H-h_kP_k$.
		By \eqref{eq:sec3-v=},
		\[
		v=g+T_kv,
		\qquad v\in X_k,\qquad g\in X_{k+1}.
		\]
		Applying \eqref{eq:kernel-norm} on $X_{k+1}$ and recalling that
		$\max_{1\leq j\leq4}C_jM(2R)<1/2$, we obtain
		\[
		\|T_k^n g\|_{X_{k+1}}
		\le 2^{-n}\|g\|_{X_{k+1}}
		\qquad (n\ge 0).
		\]
		Hence the series
		$
		\widetilde v:=\sum_{n=0}^{\infty}T_k^n g
		$
		converges in $X_{k+1}$ and satisfies
		$\|\widetilde v\|_{X_{k+1}}\le 2\|g\|_{X_{k+1}}$.
		Since $T_k$ is bounded on $X_{k+1}$, taking $T_k$ to $\widetilde  v$ on both sides yields $T_k\widetilde v=\widetilde v-g$, and hence $\widetilde v=g+T_k\widetilde v$.
		
		We claim that $v=\widetilde v$. Observe that $|z|<R$ gives
		\[
		\|\widetilde v\|_{X_k}\le R\|\widetilde v\|_{X_{k+1}}.
		\]
		Thus $\widetilde v,v\in X_k$. Subtracting their equations yields
		$v-\widetilde v=T_k(v-\widetilde v)$. Applying \eqref{eq:kernel-norm} on $X_k$ gives
		\[
		\|v-\widetilde v\|_{X_k}
		=\|T_k(v-\widetilde v)\|_{X_k}
		\le \tfrac12\|v-\widetilde v\|_{X_k}.
		\]
		It follows that $v=\widetilde v\in X_{k+1}$ and \eqref{Sec 3 Lem 3 f-2} gives
		\[
		\|v\|_{X_{k+1}}
		\le 2\|H-h_kP_k\|_{X_{k+1}}
		\le C_R\|u\|_2.
		\]
		This completes the induction.
		
		Finally, $P_k(re^{\mathbf{i}\,\pi/(2k)})=r^k$, so \eqref{eq:leading-term} gives
\[
r^{-k} u\!\left(\Phi_p\bigl(re^{\mathbf{i}\,\pi/(2k)}\bigr)\right)\to L_k(p)u
\]
uniformly on $\{(p,u): u\in E_k(p),\ \|u\|_2\leq 1\}$ as $r\downarrow 0$. By linearity of \eqref{Sec 3 Lem eistimate} in $u$, the same holds with $\|u\|_2\leq 1$ replaced by $\|u\|_2\leq M$ for any fixed $M>0$. Since $E$ is finite-dimensional and its elements are continuous in $\Om$, the function $r^{-k} u\bigl(\Phi_p(re^{\mathbf{i}\,\pi/(2k)})\bigr)$ is continuous in $(p,u)$ for each fixed $0<r<R$. Consequently, as a locally uniform limit of continuous functions, the map $(p,u)\mapsto L_k(p)u$ is continuous on $\{(p,u): p\in\partial\Disk,\ u\in E_k(p)\}$. This completes the proof.
	\end{proof}
	
	\subsection{Nodal order on the doubled disk}
	
	\begin{lemma}\label{lem:boundary-order}
		For every $p\in\partial\Disk$ and every nonzero second eigenfunction
		$u$, there exist $c,r_0>0$ and $\gamma<4$ such that
		\[
		\sup_{B_r^+}|u\circ\Phi_p|\geq c r^\gamma,
		\qquad 0<r<r_0.
		\]
		In particular, $E_4(p)=\{0\}$.
	\end{lemma}
	
	\begin{proof}
		For the method of combining a positive multiplier with
		quasiconformal factorization, see Nazarov, Polterovich and Sodin~\cite[Lemmas~3.3--3.4]{NPS05}. Here, since the conformal weight $|\Phi_p'|^2$ may be unbounded,
		we construct a positive multiplier $m_p$ satisfying
		$-\Delta m_p=\lambda m_p$ in the original domain
		$\Om_p=\Phi_p(B_R^+)$, and then pull it back to $B_R^+$
		via $\Phi_p$.

		Write $v=u\circ\Phi_p$ and $\Om_p=\Phi_p(B_R^+)\subset\Om$. Let $B$ be the disk
		in \eqref{eq:sec3-GDGB}. Define the positive operator
		\[
		\mathcal{J}f(x):=\lambda\int_{\Om_p} G_B(x,y)f(y)\,dA.
		\]
		By the Green kernel estimate \eqref{Sec 3 Lem 1 f-1} on
		$B$ and \eqref{eq:local-mass}, $\mathcal{J}$
		satisfies
		\begin{align*}
			|\mathcal{J}f(x)|\leq \lambda\left(\int_{B}G_B(x,y)^2\,dA\right)^{1/2}\|f\|_{L^2(\Om_p)}\leq C_B\lambda\|f\|_{L^{\infty}(B)}|\Om_p|^{1/2},
		\end{align*}
		with \[|\Om_p|=\int_{\Phi_p(B_R^+)}1dA=\int_{B_R^+}\varrho dA\leq \lambda^{-1}M(R).\]
		Hence
		\[
		\|\mathcal{J}\|=\|\mathcal{J}\|_{L^\infty(B)\to L^\infty(B)}
		\leq C_B\lambda |\Om_p|^{1/2}
		\leq C_B\sqrt{\lambda M(R)}.
		\]
		Fix $1<K<4/3$. Since $M(R)\to0$, we may choose $R$ small so that
		$\|\mathcal{J}\|\leq 1-K^{-1/2}$ for every $p$. Then
		$m_p:=\sum_{n=0}^\infty \mathcal{J}^n1$ satisfies
		\[
		1\leq m_p\leq\sqrt K,\qquad
		-\Delta m_p=\lambda\mathbf 1_{\Om_p} m_p\quad\text{in }B.
		\]
		Then the interior $W^{2,s}$ estimates with $s>2$ give a bounded gradient
		for $m_p$ near $\overline\Om$.
		
		In $B_R^+$, both $v$ and $m_p\circ\Phi_p$ satisfy
		$-\Delta f=\lambda\varrho f$. Thus, setting $w=v/(m_p\circ\Phi_p)$,
		we obtain
		\[
		(m_p\circ\Phi_p)^2\nabla w
		=(m_p\circ\Phi_p)\nabla v-v\nabla(m_p\circ\Phi_p),
		\]
		and hence
		\[
		\Div\bigl((m_p\circ\Phi_p)^2\nabla w\bigr)
		=(m_p\circ\Phi_p)\Delta v-v\Delta(m_p\circ\Phi_p)=0.
		\]
		By conformal invariance, $v$ and $m_p\circ\Phi_p$ have finite
		Dirichlet energy on $B_R^+$. Since $v$ is bounded and
		$m_p\circ\Phi_p\geq1$, it follows that $w\in H^1(B_R^+)$.
		Moreover, Lemma~\ref{lem:first-bound} gives $$|w|\leq |v|\leq C(1-|pe^{\mathbf{i}z}|)=C(1-e^{-t})\leq Ct,$$
		so $w$ has zero trace on $\{z:\operatorname{Im} z=0\} \cap B_R$. Extend $w$ oddly
		and $m_p\circ\Phi_p$ evenly across $\{z:\operatorname{Im} z=0\}$, retaining the same
		notation. For every $\varphi\in C_c^\infty(B_R)$, the function
		$\varphi(s,t)-\varphi(s,-t)$ vanishes on $\{z:\operatorname{Im} z=0\} $ and is an
		admissible test function on $B_R^+$. Hence
		\[
		\int_{B_R}(m_p\circ\Phi_p)^2\nabla w\cdot\nabla\varphi
		=\int_{B_R^+}(m_p\circ\Phi_p)^2\nabla w\cdot
		\nabla\bigl(\varphi(s,t)-\varphi(s,-t)\bigr)=0.
		\]
		Thus $\mathrm{d}((m_p\circ\Phi_p)^2 *\mathrm{d}w)=0$ holds in the weak sense.
		Since $B_R$ is simply connected, there exists $S\in H^1(B_R)$
		such that $\mathrm{d}S=(m_p\circ\Phi_p)^2 *\mathrm{d}w$. On $B_R^+$,
		\[
		\mathrm{d}S
		=*\bigl((m_p\circ\Phi_p)\,\mathrm{d}v-v\,\mathrm{d}(m_p\circ\Phi_p)\bigr).
		\]
		In the coordinates $z=s+\mathbf{i}\,t$,
		\[
		\mathrm{D}(w,S)=
		\begin{pmatrix}
			w_s & w_t\\
			-(m_p\circ\Phi_p)^2w_t & (m_p\circ\Phi_p)^2w_s
		\end{pmatrix}.
		\]
		Its rows are orthogonal. Since $1\leq(m_p\circ\Phi_p)^2\leq K$, taking the operator norm gives
		\[
		\begin{aligned}
			\|\mathrm{D}(w,S)\|^2
			&=(m_p\circ\Phi_p)^4|\nabla w|^2\\
			&=(m_p\circ\Phi_p)^2\det \mathrm{D}(w,S)
			\leq K\det \mathrm{D}(w,S)
			\quad\text{a.e. in }B_R.
		\end{aligned}
		\]
		Set $g=w+\mathbf{i}\,S$ and recall $z=s+\mathbf{i}\,t$. Then $g\in W^{1,2}(B_R;\mathbb C)$ and a direct computation gives
		\[
		g_{\bar z}
		=-\frac{(m_p\circ\Phi_p)^2-1}{(m_p\circ\Phi_p)^2+1}\overline{g_z},
		\]
		and so
		\[
		|g_{\bar z}|=\frac{(m_p\circ\Phi_p)^2-1}{(m_p\circ\Phi_p)^2+1}|g_z|\leq \frac{K-1}{K+1}|g_z|
		\qquad\text{a.e. in }B_R.
		\]
		Moreover, $g$ is nonconstant in every neighborhood of $0$.
		Indeed, constancy would imply $w\equiv w(0)=0$ there, and hence
		$u\equiv0$ by unique continuation, a contradiction. Thus $g$ is $K$-quasiregular
		and has a locally H\"older continuous representative
		\cite[Corollary~5.5.2]{AIM}. Adjusting the additive constant of $S$, we may assume $g(0)=0$.
		
		Since $B_R$ is simply connected, the local form of Stoilow
		factorization \cite[Corollary~5.5.3]{AIM} gives
		\[
		g=h\circ\psi \quad\text{in }B_R,
		\]
		where $\psi:B_R\to B_R$ is quasiconformal and $h$ is holomorphic
		in $B_R$. Since $g=h\circ\psi$ and $h$ is holomorphic, the chain rule gives
		\[
		g_z=h'(\psi)\psi_z,\qquad
		g_{\bar z}=h'(\psi)\psi_{\bar z}
		\qquad\text{a.e. in }B_R.
		\]
		Since the zeros of $h'$ are isolated and a quasiconformal homeomorphism has positive Jacobian almost everywhere, the common factor $h'(\psi)$ can be canceled almost everywhere, yielding
\[
\frac{g_{\bar z}}{g_z}
=\frac{\psi_{\bar z}}{\psi_z}
\quad\text{a.e. on }\{g_z\neq 0\},
\qquad
\left\|\frac{\psi_{\bar z}}{\psi_z}\right\|_{\infty}\leq \frac{K-1}{K+1}.
\]
Therefore, the factor $\psi$ is also $K$-quasiconformal (see \cite[Theorem~5.5.1 and (5.44)]{AIM}). Since $h(\psi(0))=g(0)=0$ and $h$ is nonconstant, we may write
\[
h(\zeta)=(\zeta-\psi(0))^N a(\zeta)
\]
near $\psi(0)$, where $N\geq 1$ and $a$ is holomorphic with $a(\psi(0))\neq 0$. Choose a local holomorphic $N$th root $a^{1/N}$ of $a$ near $\psi(0)$ and set $\chi(z)=(\psi(z)-\psi(0))a^{1/N}(\psi(z))$. The holomorphic map $\zeta\mapsto(\zeta-\psi(0))a^{1/N}(\zeta)$ has nonzero derivative at $\psi(0)$, so it is locally conformal near $\psi(0)$. By the composition property of quasiconformal maps, $\chi$ is a local $K$-quasiconformal map satisfying
\[
\chi(0)=0,\qquad w+\mathbf{i}\,S=\chi^N.
\]
Thus, in the coordinate $\zeta=\chi(z)$, the zero set of $w$ near $0$ is given by
\[
\operatorname{Re}(\zeta^N)=0
\quad\Longleftrightarrow\quad
\zeta\in\bigcup_{j=0}^{2N-1}
e^{\,\mathbf{i}\,(2j+1)\pi/(2N)}[0,\infty).
\]
Since $\chi$ is a local homeomorphism, exactly $2N$ nodal arcs meet at $0$.
        
	We now show that $N\leq3$ by relating the local nodal structure
at $p$ to the number of nodal domains of $u$. The idea is to
double the disk along its boundary and interpret $2N$ as the
degree of $p$ in a finite graph on the sphere. Since $u$ has
exactly two nodal domains, the graph has four faces, allowing
us to apply Euler's formula.

By Lemma~\ref{lem:first-bound}, $u\circ F$ extends continuously
to $\overline{\Disk}$ with zero boundary values.
Let $\widehat Z$ be the zero set of its odd extension to
$\mathbb S^2$, obtained by doubling $\overline{\Disk}$ along
its boundary. In particular, $\widehat Z$ contains the equator.
In the local coordinates at $p$, the odd extension has the
same zero set as the reflected quotient $w$, since $m_p\geq1$.
The preceding factorization therefore shows that $\widehat Z$
is locally a star of degree $2N$ at $p$. The same argument
yields a finite star of even degree at every other equatorial
point. Away from the equator, $\widehat Z$ is locally a single
arc by Lemma~\ref{lem:nodal}. Thus every point of $\widehat Z$
has a neighborhood containing at most one branching point.
By compactness of $\widehat Z$, there are only finitely many
branching points.

Take $p$ and all branching points as vertices. Around each vertex,
remove a small open star in $\widehat Z$, choosing the stars to have
pairwise disjoint closures. The remainder is a compact one-dimensional
manifold with boundary, hence a finite disjoint union of closed
intervals and circles. Its boundary points (solid dots) are precisely
the outer endpoints of the removed stars (dashed arcs).
\par\nobreak\smallskip
\noindent\makebox[\linewidth][c]
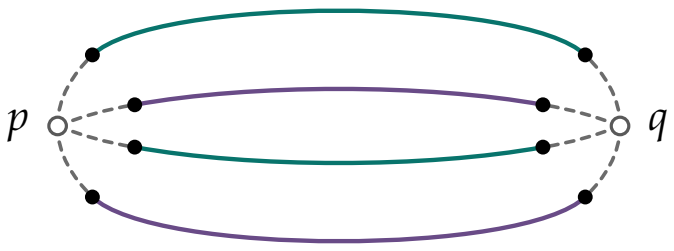
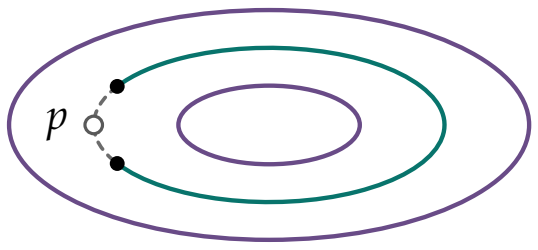
{%
\begin{tikzpicture}[
    x=1cm,y=1cm,font=\footnotesize,
    line cap=round,line join=round,line width=.82pt,
    removed/.style={draw=black!58,line width=.68pt,
                    dash pattern=on 1.55pt off 1.5pt},
    endpoint/.style={circle,fill=black,inner sep=0pt,minimum size=2.8pt},
    center mark/.style={circle,draw=black!65,fill=white,line width=.6pt,
                        inner sep=0pt,minimum size=3.3pt}]
  \definecolor{starEquator}{HTML}{08746C}
  \definecolor{starNodal}{HTML}{694B87}

  \foreach \s/\outercol/\innercol in {1/starEquator/starNodal,-1/starNodal/starEquator}{
    \begin{scope}[yscale=\s]
      \foreach \side in {-1,1}{
        \begin{scope}[xscale=\side]
          \draw[removed] (1.86,0) .. controls (1.86,.19) and (1.76,.34) .. (1.63,.47);
          \draw[removed] (1.86,0) .. controls (1.71,.06) and (1.54,.11) .. (1.35,.14);
        \end{scope}
      }
      \draw[\outercol] (-1.63,.47) node[endpoint]{}
          .. controls (-1.22,.86) and (1.22,.86) .. (1.63,.47) node[endpoint]{};
      \draw[\innercol] (-1.35,.14) node[endpoint]{}
          .. controls (-.58,.28) and (.58,.28) .. (1.35,.14) node[endpoint]{};
    \end{scope}
  }
  \node[center mark] at (-1.86,0) {};
  \node[center mark] at ( 1.86,0) {};
  \node[left=1.5pt]  at (-1.86,0) {$p$};
  \node[right=1.5pt] at ( 1.86,0) {$q$};
  \node at (0,-1.10) {Four closed intervals};

  \begin{scope}[xshift=5.30cm]
    \draw[starNodal] (0,0) ellipse (1.72 and .76);
    \draw[starNodal] (0,0) ellipse (.60 and .26);
    \draw[removed] (150:1.16 and .51) arc (150:210:1.16 and .51);
    \draw[starEquator] (210:1.16 and .51) node[endpoint]{}
        arc (210:510:1.16 and .51) node[endpoint]{};
    \node[center mark] at (-1.16,0) {};
    \node[left=1pt] at (-1.16,0) {$p$};
    \node at (0,-1.10) {One closed interval and two circles};
  \end{scope}
\end{tikzpicture}%
}%
\par\nobreak\smallskip
\noindent
Restoring the stars extends each interval to an edge.
In the left diagram, all four edges join $p$ to $q$.
In the right diagram, the interval becomes a loop at $p$.
Each circle remains a separate component, on which we mark one vertex.
Thus $\widehat Z$ is a finite graph embedded in $\mathbb S^2$,
with
\begin{align}\label{Sec 3 Lem 3 equ-a}
    \deg_{\widehat Z}(p)=2N,\qquad
    \deg_{\widehat Z}(x)\geq2
    \quad\text{for every vertex }x.
\end{align}

		The following figure illustrates three possible configurations of the nodal set:
		\begin{figure}[htbp]
			\centering
			\definecolor{equator}{HTML}{08746C}
			\definecolor{nodal}{HTML}{694B87}
			\definecolor{rim}{HTML}{8997A4}
			\definecolor{positive}{HTML}{F9DCB9}
			\definecolor{negative}{HTML}{DBEAF6}
			\begin{tikzpicture}[
				x=1.25cm,y=1.25cm,font=\scriptsize,line cap=round,line join=round,
				front/.style={line width=.75pt},
				back/.style={line width=.48pt,dash pattern=on 1.6pt off 1.5pt,opacity=.48},
				sign label/.style={font=\normalsize,inner sep=0pt},
				declare function={
					px(\a)=.34*sin(2*\a);
					pz(\a)=.80*sin(\a);
					pyfront(\a)=sqrt(1-px(\a)^2-pz(\a)^2);
				}]
				\def\tilt{11}
				\newcommand{\latparameters}[1]{%
					\pgfmathsetmacro{\rr}{sqrt(1-(#1)^2)}%
					\pgfmathsetmacro{\cutangle}{acos(-(#1)*tan(\tilt)/\rr)}%
				}
				\newcommand{\latitude}[2]{%
					\latparameters{#1}
					\foreach \lo/\hi/\linestyle in
					{\cutangle/{360-\cutangle}/back,{-\cutangle}/\cutangle/front}{
						\draw[#2,\linestyle] plot[domain=\lo:\hi,samples=85,variable=\a]
						({\rr*sin(\a)},{(#1)*cos(\tilt)-\rr*sin(\tilt)*cos(\a)});
					}
				}
				\newcommand{\fillcap}[2]{%
					\latparameters{#1}
					\pgfmathsetmacro{\horizonangle}{asin((#1)/cos(\tilt))}
					\fill[#2] plot[domain=-\cutangle:\cutangle,samples=85,variable=\a]
					({\rr*sin(\a)},{(#1)*cos(\tilt)-\rr*sin(\tilt)*cos(\a)})
					arc[start angle=\horizonangle,end angle={180-\horizonangle},radius=1]
					-- cycle;
				}
				\newcommand{\surfacefinish}{%
					\shade[inner color=white,outer color=rim,opacity=.09] (0,0) circle (1);
					\draw[rim,line width=.40pt] (0,0) circle (1);
				}
				\newcommand{\petal}[1]{%
					plot[domain=0:180,samples=96,variable=\a]
					({px(\a)},{#1*pz(\a)*cos(\tilt)-pyfront(\a)*sin(\tilt)})}
				\newcommand{\markp}{%
					\fill (0,{-sin(\tilt)}) circle[radius=.95pt]
					node[above right,xshift=2.2pt,yshift=-1.1pt,inner sep=1pt] {$p$};
				}
				
				\begin{scope}
					\fill[negative] (0,0) circle (1);
					\fillcap{0}{positive}
					\fill[negative] \petal{1} -- cycle;
					\fill[positive] \petal{-1} -- cycle;
					\surfacefinish
					\latitude{0}{equator}
					\foreach \s in {1,-1}{
						\draw[nodal,front,preaction={draw=white,line width=1.25pt}] \petal{\s};
					}
					\foreach \x in {-.48,.48}{
						\node[sign label] at (\x,.015) {$+$};
						\node[sign label] at (\x,-.37) {$-$};
					}
					\node[sign label] at (0,.39) {$-$};
					\node[sign label] at (0,-.65) {$+$};
					\markp
					\node at (0,-1.25) {$(a)\quad b_0(\widehat Z)=1,\quad N=3$};
				\end{scope}
				
				\begin{scope}[shift={(2.95,0)}]
					\pgfmathsetmacro{\rad}{sqrt(1-.70^2)}
					\pgfmathsetmacro{\cy}{-.70*sin(\tilt)}
					\pgfmathsetmacro{\ry}{\rad*cos(\tilt)}
					\def\ovalpath{(0,\cy) ellipse [x radius=\rad,y radius=\ry]}
					\fill[negative] (0,0) circle (1);
					\fillcap{0}{positive}
					\begin{scope}
						\clip \ovalpath;
						\fill[positive] (-1,-1) rectangle (1,1);
						\fillcap{0}{negative}
					\end{scope}
					\surfacefinish
					\latitude{0}{equator}
					\draw[nodal,front] \ovalpath;
					\fill (-\rad,\cy) circle[radius=.95pt]
					node[above right,inner sep=1.8pt] {$p$};
					\fill (\rad,\cy) circle[radius=.95pt]
					node[above left,inner sep=1.8pt] {$q$};
					\node[sign label] at (0,.80) {$+$};
					\node[sign label] at (0,.32) {$-$};
					\node[sign label] at (0,-.50) {$+$};
					\node[sign label] at (0,-.92) {$-$};
					\node at (0,-1.25) {$(b)\quad b_0(\widehat Z)=1,\quad N=2$};
				\end{scope}
				
				\begin{scope}[shift={(5.90,0)}]
					\fill[positive] (0,0) circle (1);
					\fillcap{-.58}{negative}
					\fillcap{0}{positive}
					\fillcap{.58}{negative}
					\surfacefinish
					\latitude{.58}{nodal}
					\latitude{0}{equator}
					\latitude{-.58}{nodal}
					\foreach \y/\s in {.84/-,.30/+,-.285/-,-.85/+}{
						\node[sign label] at (0,\y) {$\s$};
					}
					\markp
					\node at (0,-1.25) {$(c)\quad b_0(\widehat Z)=3,\quad N=1$};
				\end{scope}
				
				\begin{scope}[shift={(2.95,-1.62)}]
					\draw[equator,front] (-1.62,0) -- ++(.26,0)
					node[right,black] {Equator};
					\draw[nodal,front] (-.29,0) -- ++(.26,0)
					node[right,black] {Interior nodal curves};
				\end{scope}
			\end{tikzpicture}
			\caption{Doubled nodal sets. The order $N$ is taken at $p$.}
			\label{fig:doubled-nodal-sets}
		\end{figure}
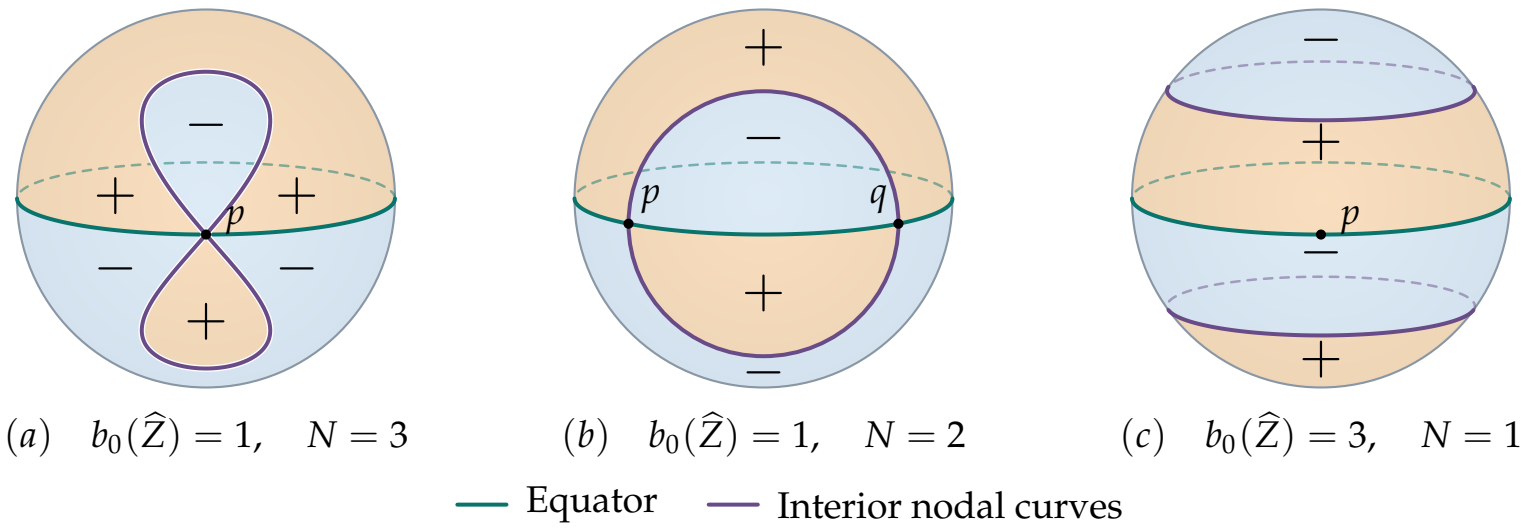
		
		The equator lies in $\widehat Z$, and each open hemisphere contains exactly
		two nodal domains by Lemma~\ref{lem:nodal}. Hence $\mathbb{S}^2\setminus \widehat Z$
		has exactly four connected components. Let $n_V$, $n_E$, and $b_0(\widehat Z)$ denote
		the numbers of vertices, edges, and connected components of $\widehat Z$,
		respectively. Stereographic projection from a point of $\mathbb{S}^2\setminus \widehat Z$
		gives a plane graph with the same $n_V$, $n_E$, and $b_0(\widehat Z)$ and with four
		faces. Thus Euler's formula \cite[Corollary~4.7]{Wilson} gives
		\[
		n_V-n_E+4=b_0(\widehat Z)+1.
		\]
		Counting each edge at both ends, with a loop counted twice at its
		vertex, we obtain
		\begin{align}\label{Sec 3 Lem 3 equ-d}
			n_E-n_V
			=\frac12\sum_{x\in V(\widehat Z)}\deg_{\widehat Z}(x)-\sum_{x\in V(\widehat Z)}1
			=\frac12\sum_{x\in V(\widehat Z)}\bigl(\deg_{\widehat Z}(x)-2\bigr).
		\end{align}
		Using \eqref{Sec 3 Lem 3 equ-a} and $b_0(\widehat Z)\geq1$,  it follows that
		\[
		\begin{aligned}
			4
			&=1+b_0(\widehat Z)+n_E-n_V
			=1+b_0(\widehat Z)+\frac{2N-2}{2}
			+\frac12\sum_{x\in V(\widehat Z)\setminus\{p\}}
			\bigl(\deg_{\widehat Z}(x)-2\bigr)\\
			&\geq 2+\frac{2N-2}{2}=N+1.
		\end{aligned}
		\]
		Hence $N\leq3$. The components disjoint from the equator occur
		in reflected pairs, so $b_0(\widehat Z)$ is odd. The preceding Euler
		identity gives $b_0(\widehat Z)\leq3$. Therefore
		\begin{align}\label{Sec 3 Lem 3 equ-c}
			b_0(\widehat Z)=1\qquad\mathrm{or}\qquad b_0(\widehat Z)=3.
		\end{align}
		
		Finally, choose neighborhoods $U$ and $V$ of $0$ such that
		$\chi:U\to V$ is a $K$-quasiconformal homeomorphism.
		Since a planar quasiconformal map and its inverse have the same
		maximal dilatation \cite[Theorem~3.7.7]{AIM}, the inverse
		$\chi^{-1}:V\to U$ is also $K$-quasiconformal. Then it follows from \cite[Corollary~3.10.3]{AIM} that 
		$\chi^{-1}$ is locally $1/K$-H\"older continuous. Since $\chi^{-1}(0)=0$, there exist
		$c,r_0>0$ such that
		\[
		B_{cr^K}\subset\chi(B_r),
		\qquad 0<r<r_0.
		\]
		Using $v=w\cdot m_p\circ\Phi_p$, $m_p\geq1$, the oddness of $w$, and $w=\operatorname{Re}(\chi^N)$,
		we obtain
		\[
		\sup_{B_r^+}|v|
		\geq \sup_{B_r^+}|w|
		= \sup_{B_r}|w|
		\geq \sup_{|\zeta|<cr^K}|\operatorname{Re}(\zeta^N)|
		= c^N r^{KN}.
		\]
		This proves the asserted lower bound with $\gamma=KN\leq3K<4$.
		If $0\neq u\in E_4(p)$, Lemma~\ref{lem:boundary-terms} gives
		$\sup_{B_r^+}|v|\leq C\|u\|_2r^4$, and consequently
		\[
		0<c^N\leq C\|u\|_2 r^{4-KN}\rightarrow0,
		\quad\text{as }\; r\downarrow0.
		\]
		This contradiction proves $E_4(p)=\{0\}$.
	\end{proof}

	\subsection{Consequences of the boundary analysis}
	
	\begin{proposition}\label{prop:nodal-types}
		For every $0\ne u\in E$, let $Z=F^{-1}(Z_\Om(u))$. Exactly one of the following holds
		(see Figure~\ref{fig:doubled-nodal-sets}):
		\begin{enumerate}
			\item $\overline Z$ is a simple closed curve meeting $\partial\Disk$
			at exactly one point (Figure~\ref{fig:doubled-nodal-sets}, (a));
			\item $\overline Z$ is a simple arc meeting $\partial\Disk$
			precisely at its two endpoints (Figure~\ref{fig:doubled-nodal-sets}, (b));
			\item $\overline Z$ is a simple closed curve contained in $\Disk$ (Figure~\ref{fig:doubled-nodal-sets}, (c)).
		\end{enumerate}
	\end{proposition}
	\begin{proof}
		Let $\widehat Z$ be the doubled nodal graph from the proof of
		Lemma~\ref{lem:boundary-order}. By Lemma~\ref{lem:nodal} and the finite graph structure established
		in the proof of Lemma~\ref{lem:boundary-order}, each component of
		$Z$ is either a simple closed curve in $\Disk$ or a simple open
		arc whose two ends converge to points of $\partial\Disk$.
		
		Let $k$ be the number of open arcs in $\Disk$, and let $b_0=b_0(\widehat Z)$ be
		the number of components of the doubled graph. Each of the $2k$
		arc ends, together with its reflection, contributes two to the
		excess degree at its equatorial vertex. Counting the two ends
		separately even when they meet the same vertex gives
		\[
		\sum_{x\in V(\widehat Z)}\bigl(\deg_{\widehat Z}(x)-2\bigr)=4k.
		\]
		By \eqref{Sec 3 Lem 3 equ-d} in Lemma~\ref{lem:boundary-order}, we
		obtain
		\[
		2k=n_E-n_V=3-b_0.
		\]
		By \eqref{Sec 3 Lem 3 equ-c}, either $b_0=3$ or $b_0=1$.
		If $b_0=3$, then $k=0$, and the two components disjoint from the
		equator form a reflected pair of simple closed curves. Thus $Z$
		is a single simple closed curve in $\Disk$.
		
		If $b_0=1$, then $k=1$, and there is no interior closed curve,
		since such a curve would be a separate component of the doubled
		graph. Hence $Z$ is a single open arc. Its closure is a simple
		arc if its two boundary limits are distinct, and a simple closed
		curve if they coincide.
	\end{proof}

	\begin{corollary}\label{cor:boundary-contact}
		For $0\ne u\in E$, let $Z=F^{-1}(Z_\Om(u))$. Then
		\begin{equation}\label{eq:boundary-contact}
			\overline Z\cap\partial\Disk
			=\{p\in\partial\Disk:L_1(p)u=0\}.
		\end{equation}
		Moreover,
		\begin{equation}\label{eq:first-coefficient-limit}
			L_1(e^{\mathbf{i}\theta})u
			=\lim_{t\downarrow0}
			\frac{u(F(e^{-t+\mathbf{i}\theta}))}{t},
		\end{equation}
		uniformly in $\theta$ and in $u\in E$ with $\|u\|_2\leq1$.
	\end{corollary}
	
	\begin{proof}
		The last assertion \eqref{eq:first-coefficient-limit} follows from \eqref{eq:leading-term} with
		$k=1$, $z=\mathbf{i}t$ and $P_1(z)=\operatorname{Im}z=t$. If $L_1(p)u\ne0$, the same
		expansion \eqref{eq:leading-term} gives, on a sufficiently small half disk,
		\[
		\bigl|u(\Phi_p(z))-(L_1(p)u)t\bigr|
		\leq\tfrac12|L_1(p)u|t.
		\]
		Thus $u\circ\Phi_p$ has a strict constant sign there, which implies
		$p\notin\overline Z$.
		
		Conversely, suppose that $L_1(p)u=0$. By
		Lemma~\ref{lem:boundary-terms}, we have $u\in E_2(p)$.
		If $L_2(p)u\ne0$, take $k=2$. Otherwise, $u\in E_3(p)$, and
		we must have $L_3(p)u\ne0$; otherwise $L_3(p)u=0$ would imply
		$u\in\ker L_3(p)=E_4(p)=\{0\}$, contradicting $u\ne0$. In this
		case, take $k=3$. In either case, $c=L_k(p)u\ne0$, and
		\eqref{eq:leading-term} gives
		\[
		u(\Phi_p(z))
		=c\operatorname{Im}(z^k)+o(t|z|^{k-1}).
		\]
		
		Set $\alpha_+=\pi/(2k)$ and $\alpha_-=3\pi/(2k)$. Both angles
		lie in $(0,\pi)$. Along either ray $z=re^{\mathbf{i}\,\alpha_\pm}$ we have
		$t=r\sin\alpha_\pm$ and $\operatorname{Im}(z^k)=r^k\sin(k\alpha_\pm)=\pm r^k$, so
		\[
		u\bigl(\Phi_p(re^{\mathbf{i}\,\alpha_\pm})\bigr)
		=\pm c r^k+o(r^k).
		\]
		Thus, for every sufficiently small $r>0$, the values at the two
		ends of the circular arc $\{re^{\mathbf{i}\,\alpha}:\alpha_+\leq\alpha
		\leq\alpha_-\}$ have opposite signs. By continuity, there is a
		point $z_r$ on this arc such that $u(\Phi_p(z_r))=0$. Since
		$\Phi_p(z_r)=F(pe^{\mathbf{i}\,z_r})$ and $\operatorname{Im}z_r>0$, the
		point $pe^{\mathbf{i}\,z_r}$ belongs to $Z$. Finally, $|z_r|=r\to0$ gives
		$pe^{\mathbf{i}\,z_r}\to p$. Hence $p\in\overline Z$, proving
		\eqref{eq:boundary-contact}. This completes the proof.
	\end{proof}
	
	\section{Proof of the multiplicity bound}
	\label{sec:stream}
	
	This section is devoted to the proof of Theorem \ref{thm:multiplicity}.
	Throughout this section, we assume by contradiction that $m_2(\Om)=3$, so $\dim E=3$.
	
	\subsection{The three-function determinant}
	\label{sec:determinant}
	
	Fix an $L^2(\Om)$-orthonormal basis $\{u_1,u_2,u_3\}$ of $E$ and write
	\begin{equation}\label{eq:vector-eigenfunction}
		U=(u_1,u_2,u_3)^T,\qquad
		\Delta U=-\lambda U,\qquad D=\det(U,U_x,U_y).
	\end{equation}
	
	\begin{lemma}\label{lem:jets}
		The quantity $D$ has a fixed sign. After interchanging two
		eigenfunctions if necessary, we may assume that $D>0$ in $\Om$.
	\end{lemma}
	
	\begin{proof}
		If $D(p)=0$ for some $p\in\Om$, take $b\in\R^3\setminus\{0\}$ with $b^T(U,U_x,U_y)(p)=0$, namely
		\[
		(b\cdot U)(p)=0,\quad \nabla(b\cdot U)(p)=0 .
		\]
		Since $b\cdot U$ is also a nonzero second eigenfunction, this contradicts Lemma~\ref{lem:nodal}. Thus $D(p)\neq 0$ for any $p\in\Om$.
		The connectivity gives the same sign of $D$ throughout $\Om$.
	\end{proof}
	
	\begin{lemma}\label{lem:log-determinant}
		With this orientation, $-\Delta\log D\geq\lambda$ in $\Om$.
	\end{lemma}
	
	\begin{proof}
		Differentiating $D=\det(U,U_x,U_y)$ gives
		\[
		\begin{aligned}
			D_x&=\det(U,U_{xx},U_y)+\det(U,U_x,U_{xy}),\\
			D_y&=\det(U,U_{xy},U_y)+\det(U,U_x,U_{yy}).
		\end{aligned}
		\]
		Differentiating once more and using $U_{xx}+U_{yy}=-\lambda U$,
		we obtain
		{\allowdisplaybreaks
			\begin{align}\label{eq:sec3-deltaD}
				\Delta D
				&= \det(\Delta U,U_x,U_y)
				+\det(U,\Delta U_x,U_y)
				+\det(U,U_x,\Delta U_y)\nonumber\\
				&\quad +2\det(U_x,U_{xx},U_y)
				+2\det(U_y,U_x,U_{yy})\nonumber\\
				&\quad +2\det(U,U_{xx},U_{xy})
				+2\det(U,U_{xy},U_{yy})\\
				&=-3\lambda D
				+2\det(U_x,U_{xx}+U_{yy},U_y)
				+2\det(U,U_{xx}-U_{yy},U_{xy})\nonumber\\
				&=-\lambda D+4\det(U,U_{xx},U_{xy}).\nonumber
			\end{align}
		}%
		Write $U_{xy}=a_1U+a_2U_x+a_3U_y$. Then
		\[
		a_2D=\det(U,U_{xy},U_y),\qquad a_3D=\det(U,U_x,U_{xy}).
		\]
		Inserting $U_{xy}=a_1U+a_2U_x+a_3U_y$ into $\det(U,U_{xx},U_{xy})$ and using
		$\det(U,U_{xx},U_x)=\det(U,U_x,U_{yy})$ gives
		\[
		\begin{aligned}
			D\det(U,U_{xx},U_{xy})
			&=\det(U,U_{xx},U_y)\det(U,U_x,U_{xy})\\
			&\quad+\det(U,U_{xy},U_y)\det(U,U_x,U_{yy}).
		\end{aligned}
		\]
		Consequently,
		\begin{align*}
			D^2(-\Delta\log D-\lambda)
			&=D_x^2+D_y^2-D(\Delta D+\lambda D)\\
			&=\bigl(\det(U,U_{xx},U_y)-\det(U,U_x,U_{xy})\bigr)^2\\
			&\quad+\bigl(\det(U,U_{xy},U_y)-\det(U,U_x,U_{yy})\bigr)^2
			\geq0 .
		\end{align*}
		Since $D>0$ in $\Om$, the result follows.
	\end{proof}

	\begin{lemma}\label{lem:determinant-boundary}
		Suppose that $m_2(\Om)=3$, and take $U,D$ as in
		\eqref{eq:vector-eigenfunction}, with $D>0$ by Lemma~\ref{lem:jets}.
		Set $\omega(z)=|F'(z)|^2D(F(z))$. Near $\partial\Disk$, we have
		\begin{equation}\label{eq:determinant-boundary}
			c(1-|z|)^4\leq \omega\leq C(1-|z|)^4,\quad
			|\nabla \omega|\leq C(1-|z|)^3,\quad |\Delta \omega|\leq C(1-|z|)^2 ,
		\end{equation}
		where $C>c>0$.
	\end{lemma}
	
	\begin{proof}
		By Corollary~\ref{cor:dimension-three}, $\dim E=3$ and $E=\operatorname{span}\{u_1,u_2,u_3\}$. Fix $p\in\partial\Disk$.
		By Lemmas~\ref{lem:boundary-terms} and~\ref{lem:boundary-order},
		\[
		E_1(p)=E,\qquad E_{j+1}(p)=\ker L_j(p),\qquad E_4(p)=\{0\}.
		\]
		Hence
		\[
		3=\dim E_1(p)-\dim E_4(p)
		=\sum_{j=1}^3\operatorname{rank}L_j(p).
		\]
		Since each $L_j(p)$ is real-valued, each has rank one. Thus
		$\dim E_j(p)=4-j$ for $1\leq j\leq4$. Choose an oriented
		orthonormal basis $(e_1,e_2,e_3)=(e_{1,p},e_{2,p},e_{3,p})$ of $E$ such that
		\[
		e_j\in E_j(p)\cap E_{j+1}(p)^\perp,
		\qquad c_j=c_j(p):=L_j(p)e_j\neq 0,\qquad 1\leq j\leq3.
		\]
		Then $|c_j|=\|L_j(p)\|_{E_j(p)^*}>0$. These norms depend
		continuously on $p$. Indeed, starting with the fixed space $E_1(p)=E$,
		the coefficients of $L_j(p)$ in any continuous local orthonormal
		frame of $E_j(p)$ are continuous by Lemma~\ref{lem:boundary-terms}.
		Since they do not vanish simultaneously, their common orthogonal
		hyperplane $E_{j+1}(p)$ varies continuously as well. By induction
		and compactness of $\partial\Disk$, there are constants independent
		of $p$ such that
		\[
		0<c\leq |c_j|\leq C,\qquad 1\leq j\leq3.
		\]
		
		Keep the chosen basis fixed in the chart at $p$, and write
		$w_j=e_j\circ\Phi_p$ and $W=(w_1,w_2,w_3)^T$. Since $P_j$ is
		homogeneous of degree $j$, \eqref{eq:leading-term} gives
		\begin{equation}\label{eq:sec3-tjwjt}
			t^{-j}w_j(t\zeta)=c_jP_j(\zeta)+o(1)
			\qquad\text{on }B(\mathbf{i},1/2),
		\end{equation}
		uniformly in $p$ as $t\downarrow0$. To obtain the corresponding
		expansion for the derivatives, set
		$V_t(\zeta)=\lambda t^2\varrho(t\zeta)=\lambda t^2|\Phi_p'(t\zeta)|^2$. 
		Set $f_t(\zeta)=\sqrt{\lambda}\,t\Phi_p'(t\zeta)$, so that $f_t$
		is holomorphic on $B(\mathbf{i},1)$ and $V_t=|f_t|^2$.
		Since $B(\mathbf{i}t,t)\subset B_{3t}^+$, the change of variables
		$z=t\zeta$ and \eqref{eq:local-mass} give
		\[
		\int_{B(\mathbf{i},1)} |f_t(\zeta)|^2\,dA
		=\lambda\int_{B(\mathbf{i}t,t)} |\Phi_p'(z)|^2\,dA
		\leq \lambda\int_{B_{3t}^+}\varrho(z)\,dA\leq M(3t).
		\]
		Applying the mean-value inequality to the subharmonic function $|f_t|^2$ and Cauchy's
		estimate to the holomorphic function $f_t$, both on disks of radius $1/4$, we obtain
		\[
		\begin{aligned}
			\sup_{B(\mathbf{i},3/4)} |f_t|^2
			&\leq \frac{16}{\pi}\int_{B(\mathbf{i},1)} |f_t|^2\,dA
			\leq C M(3t),\\
			\sup_{B(\mathbf{i},1/2)} |f_t'|
			&\leq 4\sup_{B(\mathbf{i},3/4)} |f_t|
			\leq C M(3t)^{1/2}.
		\end{aligned}
		\]
		Since  $V_t=|f_t|^2$ and $|\nabla V_t|=2|f_t|\,|f_t'|$, it follows that
		\begin{equation}\label{Sec 3 Lem 3 f-2-b}
			\|V_t\|_{C^1(B(\mathbf{i},1/2))}\leq C M(3t)=o(1)\quad\text{as $t\downarrow0$},
		\end{equation}
		uniformly in $p\in\partial\Disk$.
		
		Since $P_j$ is harmonic and $-\Delta w_j=\lambda\varrho w_j$,
		\[
		(\Delta_\zeta+V_t)
		\bigl(t^{-j}w_j(t\zeta)-c_jP_j(\zeta)\bigr)
		=-V_t c_jP_j(\zeta).
		\]
		Together with \eqref{eq:sec3-tjwjt}, 
		the interior Schauder estimates \cite[Chapter~6]{GT}  give 
		\[
		\left\|t^{-j}w_j(t\,\cdot)-c_jP_j\right\|_{C^2(B(\mathbf{i},1/4))}
		=o(1)
		\]
		uniformly in $p$.
		Evaluating at $\zeta=\mathbf{i}$ yields
		\begin{equation}\label{eq:adapted-derivative-estimates}
			\partial^\alpha w_j(\mathbf{i}\,t)
			=t^{j-|\alpha|}
			\bigl(c_j\partial^\alpha P_j(\mathbf{i})+o(1)\bigr),
			\qquad |\alpha|\leq2,\quad 1\leq j\leq3.
		\end{equation}
		
		Write $D_p=\det(W,W_s,W_t)$. To evaluate $D_p(\mathbf{i}\,t)$, we first factor $t^j$ out of
		row $j$ for $j=1,2,3$ and then factor $t^{-1}$ out of each of
		the two derivative columns. Since $P_j(z)=\operatorname{Im}(z^j)$,
		we obtain
		\begin{equation}\label{eq:local-determinant-leading}
			\begin{aligned}
				D_p(\mathbf{i}\,t)
				&=t^{1+2+3-1-1}
				\left[
				c_1c_2c_3
				\det\!\begin{pmatrix}
					1&0&1\\
					0&2&0\\
					-1&0&-3
				\end{pmatrix}
				+o(1)\right] \\
				&=-4c_1c_2c_3\,t^4+o(t^4),
			\end{aligned}
		\end{equation}
		where the error is uniform in $p$. Recall $U$ defined in \eqref{eq:vector-eigenfunction}.
		Since the two orthonormal bases have the same orientation, there
		exists $\mathcal R=\mathcal R_p\in\mathrm{SO}(3)$ such that $(e_1,e_2,e_3)^T=\mathcal R U$.
		Thus $W=\mathcal R(U\circ\Phi_p)$. Write $z=s+\mathbf{i}t$ and
		$\Phi_p(z)=x(s,t)+\mathbf{i}y(s,t)$. Since $\mathcal R$ is independent
		of $s$ and $t$, the chain rule gives
		\[
		(W,W_s,W_t)(z)
		=\mathcal R(U,U_x,U_y)(\Phi_p(z))
		\begin{pmatrix}
			1&0&0\\
			0&x_s&x_t\\
			0&y_s&y_t
		\end{pmatrix}.
		\]
		Taking determinants and using $\det \mathcal R=1$ and the
		Cauchy--Riemann equations, we obtain
		\[
		D_p(z)=(x_s y_t-x_t y_s)D(\Phi_p(z))
		=|\Phi_p'(z)|^2D(\Phi_p(z)).
		\]
		Now set $\zeta=pe^{\mathbf{i}z}$. Since $\Phi_p(z)=F(\zeta)$,
		we have $\Phi_p'(z)=\mathbf{i}\zeta F'(\zeta)$ and
		$|\zeta|=e^{-\operatorname{Im}z}$. Hence, by $\omega(z)=|F'(z)|^2D(F(z))$,
		\[
		D_p(z)=e^{-2\operatorname{Im}z}|F'(\zeta)|^2D(F(\zeta))
		=e^{-2\operatorname{Im}z}\omega(pe^{\mathbf{i}z})>0,
		\]
		where the positivity follows from $D>0$ in $\Om$ and $F'\ne0$ in $\Disk$. From here and \eqref{eq:local-determinant-leading}, 
		the uniform lower bound on $|c_1c_2c_3|$ gives
		\[
		ct^4\leq D_p(\mathbf{i}\,t)\leq Ct^4,\quad\text{for $t>0$ sufficiently small, where $c>0$}.
		\]
		
		It remains to estimate the derivatives. By
		\eqref{eq:adapted-derivative-estimates}, differentiating one column
		of $D_p$ lowers the total power of $t$ by one, so
		$|\nabla D_p(\mathbf{i}\,t)|\leq Ct^3$. 
		For the Laplacian, differentiating
		$\Delta W=-\lambda\varrho W$ gives
		\[
		\Delta W_\xi=-\lambda\varrho W_\xi-\lambda\varrho_\xi W,
		\qquad \xi\in\{s,t\}.
		\]
		Note that 
		the terms involving $\varrho_s$ and $\varrho_t$ vanish in the
		expansion of $\Delta D_p$, since they are multiples of
		$\det(W,W,W_t)$ and $\det(W,W_s,W)$, respectively.
		Then a similar computation as \eqref{eq:sec3-deltaD} gives
		\[
		\Delta D_p=-\lambda\varrho D_p+4\det(W,W_{ss},W_{st}).
		\]
		At $\mathbf{i}\,t$, it follows from \eqref{Sec 3 Lem 3 f-2-b} and \eqref{eq:local-determinant-leading} that
		\[
		\lambda t^2\varrho(\mathbf{i}\,t)=V_t(\mathbf{i})=o(1),\qquad D_p(\mathbf{i}\,t)=O(t^4),
		\]
		so $\lambda\varrho D_p=o(t^2)$.
		By \eqref{eq:adapted-derivative-estimates}, the last determinant
		is $O(t^{1+2+3-2-2})=O(t^2)$. Thus $|\Delta D_p(\mathbf{i}\,t)|\leq Ct^2$.
		
		Finally, since $\omega(pe^{\mathbf{i}\,z})=e^{2\operatorname{Im}z}D_p(z)$, the product and
		chain rules give
		\[
		ct^4\leq \omega(pe^{-t})\leq Ct^4,\qquad
		|\nabla \omega(pe^{-t})|\leq Ct^3,\qquad
		|\Delta \omega(pe^{-t})|\leq Ct^2
		\]
		for $t>0$ sufficiently small. Since
		every point sufficiently close to $\partial\Disk$ is of the form
		$pe^{-t}$, and $1-|pe^{-t}|=1-e^{-t}\simeq t$, we obtain
		\eqref{eq:determinant-boundary}. The proof is complete.
	\end{proof}
	
	\subsection{Boundary normalization and stream estimates}
	
	For $u,v\in E$, the one-form $*(u\,dv-v\,du)$ is closed, since
	$u\Delta v-v\Delta u=0$. As $\Om$ is simply connected, it admits
	a smooth primitive $S(u,v)$. We can normalize this primitive
	so that $S(u,v)=0$ on $\partial\Om$. Indeed, write
	$\widetilde S=S(u,v)\circ F$. By conformal invariance,
	Lemma~\ref{lem:first-bound}, and \eqref{eq:adapted-derivative-estimates},
	\[
	|\nabla \widetilde S(z)|
	\leq |u\circ F|\,|\nabla(v\circ F)|
	+|v\circ F|\,|\nabla(u\circ F)|
	\leq C(1-|z|)
	\]
	near $\partial\Disk$. Integrating along the positive real radius
	shows that $c:=\lim_{r\uparrow1}\widetilde S(r)$ exists. Moreover, integration
	along the circle $|z|=r$ gives
	\[
	\sup_{\theta}|\widetilde S(re^{\mathbf{i}\,\theta})-\widetilde S(r)|
	\leq 2\pi r\sup_{|z|=r}|\nabla \widetilde S(z)|
	\leq 2\pi Cr(1-r).
	\]
	Thus $\widetilde S(z)\to c$ uniformly as $|z|\to1$. Since
	$F(\overline{r\Disk})\Subset\Om$ for every $r<1$, we have
	$|F^{-1}(x)|\to1$ as $x\to\partial\Om$. Hence $S(u,v)$ extends
	continuously to $\overline\Om$ with the common boundary value $c$.
	Subtracting $c$, we obtain the unique primitive satisfying
	$S(u,v)|_{\partial\Om}=0$. 
	
	\begin{lemma}\label{lem:stream}
		Let $\Svec:=\bigl(S(u_2,u_3),S(u_3,u_1),S(u_1,u_2)\bigr)$
		be defined by the normalized primitives. Then
		$\Svec\in C^\infty(\Om;\R^3)\cap C^0(\overline\Om;\R^3)$ and
		\begin{equation}\label{eq:stream-system}
			\Svec_x=-U\times U_y,\qquad \Svec_y=U\times U_x,\qquad
			\Svec|_{\partial\Om}=0 .
		\end{equation}
		For $Q:=U\cdot\Svec$ and $q:=Q\circ F$,
		\begin{equation}\label{eq:scalar-stream-equation}
			(\Delta+\lambda)Q=2D,\quad
			|\nabla^j q|\leq C(1-|z|)^{6-j},\quad 0\leq j\leq2, 
		\end{equation}
		where the estimates hold near $\partial\Disk$.
	\end{lemma}
	
	\begin{proof}
		By the definition of the normalized primitives $S(u,v)$,
		\[
		dS(u,v)
		=-(uv_y-vu_y)\,dx+(uv_x-vu_x)\,dy,
		\qquad S(u,v)|_{\partial\Om}=0 .
		\]
		Applying this identity to the three components of $\Svec$ gives
		\eqref{eq:stream-system}. Consequently, $$U\cdot \Svec_x=U\cdot \Svec_y=U_x\cdot\Svec_y=U_y\cdot\Svec_x=0,$$  $$U_x\cdot\Svec_x=U_y\cdot\Svec_y=\det(U,U_x,U_y)=D.$$
		Thus, differentiating $Q=U\cdot\Svec$ gives
		\begin{equation}\label{eq:scalar-derivatives}
			Q_\alpha=U_\alpha\cdot\Svec,\qquad
			Q_{\alpha\beta}
			=U_{\alpha\beta}\cdot\Svec+\delta_{\alpha\beta}D,
			\qquad \alpha,\beta\in\{x,y\}.
		\end{equation}
		Taking the trace and using
		$\Delta U=-\lambda U$, we obtain
		\[
		(\Delta+\lambda)Q=2D .
		\]
		
		Fix $p\in\partial\Disk$. Let $(e_1,e_2,e_3)$ be the oriented
		orthonormal basis from Lemma~\ref{lem:determinant-boundary}, and write
		$(e_1,e_2,e_3)^T=\mathcal R U$ with $\mathcal R\in \mathrm{SO}(3)$. Set
		\[
		w_j=e_j\circ\Phi_p,\qquad
		W=(w_1,w_2,w_3)^T=\mathcal R(U\circ\Phi_p),\qquad
		\Sigma=\mathcal R(\Svec\circ\Phi_p).
		\]
		Since $\mathcal R$ preserves the scalar product, $Q\circ\Phi_p=W\cdot\Sigma$.
		
		Write $z=s+\mathbf{i}t$ and $\Phi_p(z)=x(s,t)+\mathbf{i}\,y(s,t)$.
		The Cauchy--Riemann equations give $x_s=y_t$ and $y_s=-x_t$.
		By \eqref{eq:stream-system}, the chain rule, and
		$\mathcal R(a\times b)=(\mathcal R a)\times(\mathcal R b)$, we obtain
		\[
		\begin{aligned}
			\Sigma_s
			&= \mathcal R\bigl(U\times(y_sU_x-x_sU_y)\bigr)
			= -W\times \mathcal R(x_tU_x+y_tU_y)
			= -W\times W_t,\\
			\Sigma_t
			&= \mathcal R\bigl(U\times(y_tU_x-x_tU_y)\bigr)
			= W\times \mathcal R(x_sU_x+y_sU_y)
			= W\times W_s,
		\end{aligned}
		\]
		where $U,U_x,U_y$ are evaluated at $\Phi_p(s+\mathbf{i}\,t)$.
		Finally, $\Svec\circ F$ extends continuously by zero to
		$\partial\Disk$, so
		\[
		\Sigma(s,0)
		=\lim_{t\downarrow0}\mathcal R(\Svec\circ F)
		\bigl(pe^{-t}e^{\mathbf{i}\,s}\bigr)=0.
		\]
		For each cyclic permutation $(i,j,k)$ of $(1,2,3)$, integration
		along the segment from $0$ to $\mathbf{i}\,t$ and
		\eqref{eq:adapted-derivative-estimates} give
		\[
		\begin{aligned}
			|\Sigma_i(\mathbf{i}\,t)|
			&=\left|\int_0^t
			(w_j\partial_s w_k-w_k\partial_s w_j)(\mathbf{i}\,b)\,db\right|\\
			&\leq C\int_0^t b^{j+k-1}\,db
			\leq Ct^{6-i},
		\end{aligned}
		\]
		since $j+k=6-i$.
		
		Since $Q\circ\Phi_p=W\cdot\Sigma$ and
		$\Sigma_s=-W\times W_t$, $\Sigma_t=W\times W_s$, we have
		$W\cdot\Sigma_s=W\cdot\Sigma_t=0$. Hence,
		\[
		\partial_\alpha(Q\circ\Phi_p)=W_\alpha\cdot\Sigma,\quad \alpha\in\{s,t\}.
		\]
		Using \eqref{eq:adapted-derivative-estimates} and the bound
		$|\Sigma_i(\mathbf{i}\,t)|\leq Ct^{6-i}$ obtained above, we get
		\[
		|\nabla^h(Q\circ\Phi_p)(\mathbf{i}\,t)|
		\leq C\sum_{i=1}^3 t^{i-h}t^{6-i}
		\leq Ct^{6-h},
		\quad h=0,1.
		\]
		
		Differentiating once more gives
		\begin{equation}\label{eq:scalar-derivatives3}
			\partial_{\alpha\beta}(Q\circ\Phi_p)
			=W_{\alpha\beta}\cdot\Sigma+W_\alpha\cdot\Sigma_\beta,\quad \alpha,\beta\in\{s,t\}.
		\end{equation}
		By the scalar triple product,
		\[
		\begin{aligned}
			W_s\cdot\Sigma_s
			&=-W_s\cdot(W\times W_t)=\det(W,W_s,W_t),\\
			W_t\cdot\Sigma_t
			&=W_t\cdot(W\times W_s)=\det(W,W_s,W_t),\\
			W_s\cdot\Sigma_t&=W_t\cdot\Sigma_s=0.
		\end{aligned}
		\]
		Thus \eqref{eq:scalar-derivatives3} takes the form
		\[
		\partial_{\alpha\beta}(Q\circ\Phi_p)
		=W_{\alpha\beta}\cdot\Sigma
		+\delta_{\alpha\beta}\det(W,W_s,W_t).
		\]
		By \eqref{eq:adapted-derivative-estimates},
		\eqref{eq:local-determinant-leading} and $|\Sigma_i(\mathbf{i}\,t)|\leq Ct^{6-i}$, it follows that
		\[
		|\nabla^2(Q\circ\Phi_p)(\mathbf{i}\,t)|
		\leq C\sum_{i=1}^3 t^{i-2}t^{6-i}
		+C|\det(W,W_s,W_t)(\mathbf{i}\,t)|
		\leq Ct^4.
		\]
		All constants are uniform in $p$.
		
		Finally, since $(Q\circ\Phi_p)(z)=q(pe^{\mathbf{i}\,z})$ and the local inverses of
		$z\mapsto pe^{\mathbf{i}\,z}$ have uniformly bounded first and second
		derivatives near $p$, the chain rule gives
		\[
		|\nabla^h q(pe^{-t})|\leq Ct^{6-h},
		\qquad 0\leq h\leq2 .
		\]
		As $p$ ranges over $\partial\Disk$ and $t>0$ is sufficiently small,
		the points $pe^{-t}$ cover a collar of $\partial\Disk$.
		Since $1-e^{-t}\simeq t$, this proves
		\eqref{eq:scalar-stream-equation}.
	\end{proof}
	
	\begin{remark}
		The expression for $Q$ also occurs in the superposition
		formula of Taimanov and Tsarev~\cite[\S2.3 and Theorem~5]{TT08}.
		Indeed, in the notation of \cite[(3.11)]{CLZ1}, 
		\[
		\tau\widetilde f-cf
		=uS(v,f)+vS(f,u)+fS(u,v).
		\]
		For $(u,v,f)=(u_1,u_2,u_3)$ the right-hand side is $Q$ if the
		same integration constants are used.
	\end{remark}

	Now we are ready to prove Theorem ~\ref{thm:multiplicity}.
	
	\begin{proof}[\normalfont\bfseries Proof of Theorem~\ref{thm:multiplicity}]
		Suppose that $m_2(\Om)=3$ and write $\lambda=\lambda_2(\Om)$.
		By Lemmas~\ref{lem:jets}, \ref{lem:log-determinant}
		and~\ref{lem:stream}, there exist smooth real functions $D>0$ and
		$Q$ on $\Om$ satisfying
		\[
		-\Delta\log D\geq\lambda,\qquad
		(\Delta+\lambda)Q=2D.
		\]
		Let $F:\Disk\to\Om$ be a Riemann map and set
		\[
		\rho=|F'|^2,\qquad \omega=\rho(D\circ F),\qquad q=Q\circ F.
		\]
		Since $\Delta\log\rho=0$ and $\Delta(u\circ F)=\rho(\Delta u)\circ F$, a direct computation gives
		\begin{equation}\label{eq:disk-system}
			-\Delta\log \omega\geq\lambda\rho,\qquad
			\Delta q+\lambda\rho q=2\omega.
		\end{equation}
		Moreover, \eqref{eq:determinant-boundary}
		and~\eqref{eq:scalar-stream-equation} give
		\begin{equation}\label{eq:eq:disk-system}
			\omega\simeq(1-|z|)^4,\qquad
			|q|\leq C(1-|z|)^6,\qquad
			|\nabla q|\leq C(1-|z|)^5
		\end{equation}
		near $\partial\Disk$. We claim that, for every real
		$f\in C_c^\infty(\Disk)$,
		\begin{align}\label{eq:weighted-compact}
			\int_\Disk\frac{(\Delta f)^2}{\omega}\,dA
			\geq\lambda\int_\Disk\frac{\rho|\nabla f|^2}{\omega}\,dA.
		\end{align}
		
		Equip $\Disk$ with the conformal metric $g=\omega(dx^2+dy^2)$.
		For such $f$, the integrated Bochner formula gives
		\[
		\int_\Disk(\Delta_g f)^2\,dA_g
		=\int_\Disk\left(|\nabla_g^2 f|_g^2
		+K_g|\nabla_g f|_g^2\right)\,dA_g,
		\]
		where $K_g=-\frac12\omega^{-1}\Delta\log \omega$.
		Since $|\nabla_g^2 f|_g^2\geq\tfrac12(\Delta_g f)^2$ in dimension two,
		\[
		\int_\Disk(\Delta_g f)^2\,dA_g
		\geq 2\int_\Disk K_g|\nabla_g f|_g^2\,dA_g.
		\]
		Using $\Delta_g f=\omega^{-1}\Delta f$, $dA_g=\omega\,dA$,
		$|\nabla_g f|_g^2=\omega^{-1}|\nabla f|^2$ and
		$2K_g=-\omega^{-1}\Delta\log \omega$, we obtain
		\begin{equation*}
			\int_\Disk\frac{(\Delta f)^2}{\omega}\,dA
			\geq\int_\Disk\frac{-\Delta\log \omega}{\omega}|\nabla f|^2\,dA
			\geq\lambda\int_\Disk\frac{\rho|\nabla f|^2}{\omega}\,dA,
		\end{equation*}
		namely \eqref{eq:weighted-compact} holds.
		Also, since $\Delta\log\rho=0$,
		\[
		\Delta(\rho/\omega)
		=\frac{\rho}{\omega}
		\left(\bigl|\nabla\log(\rho/\omega)\bigr|^2-\Delta\log \omega\right)
		\geq\lambda\frac{\rho^2}{\omega}.
		\]
		Using $f\Delta f=\tfrac12\Delta(f^2)-|\nabla f|^2$ and
		integrating by parts, we obtain
		\begin{equation}\label{eq:weighted-source}
			\begin{aligned}
				\int_\Disk\frac{\Delta f\,(\Delta f+\lambda\rho f)}{\omega}\,dA
				&=
				\int_\Disk\frac{(\Delta f)^2-\lambda\rho|\nabla f|^2}{\omega}\,dA
				+\frac{\lambda}{2}\int_\Disk f^2\Delta(\rho/\omega)\,dA\\
				&\geq\frac{\lambda^2}{2}
				\int_\Disk\frac{\rho^2f^2}{\omega}\,dA,
			\end{aligned}
		\end{equation}
		where the first integral on the right is nonnegative by
		\eqref{eq:weighted-compact}.
		
		To apply \eqref{eq:weighted-source} to $q$, choose a smooth cutoff
		$0\leq\xi_\varepsilon\leq1$ which equals zero for
		$1-|z|\leq\varepsilon$ and one for $1-|z|\geq2\varepsilon$, with
		$|\nabla^j\xi_\varepsilon|\leq C_j\varepsilon^{-j}$ for $j=1,2$.
		Since $F$ is bounded, Cauchy's estimate gives
		$\rho\leq C(1-|z|)^{-2}$. Then \eqref{eq:disk-system}-\eqref{eq:eq:disk-system} yield
		\[
		|\Delta q|\leq 2\omega+\lambda\rho|q|
		\leq C(1-|z|)^4
		\]
		near $\partial\Disk$. Set $f_\varepsilon=\xi_\varepsilon q$.
		On the support of the derivatives of $\xi_\varepsilon$ we have
		$\varepsilon\leq1-|z|\leq2\varepsilon$. Thus the product rule and
		\eqref{eq:scalar-stream-equation} give
		\[
		|f_\varepsilon|\leq C(1-|z|)^6,\qquad
		|\Delta f_\varepsilon|\leq C(1-|z|)^4
		\]
		for all $z$ in a fixed narrow annulus $1-\delta<|z|<1$, with a constant
		$C$ independent of $\varepsilon$. Since
		$\omega\simeq(1-|z|)^4$, it follows that
		\[
		\frac{|\Delta f_\varepsilon|
			(|\Delta f_\varepsilon|+\lambda\rho|f_\varepsilon|)
			+\rho^2f_\varepsilon^2}{\omega}
		\leq C(1-|z|)^4
		\]
		there. On each compact subset of $\Disk$, $f_\varepsilon=q$ for
		all sufficiently small $\varepsilon$. Applying \eqref{eq:weighted-source} to $f=f_\varepsilon$ and letting $\varepsilon\to 0$, the dominated convergence theorem and $|\nabla q(z)|\leq C(1-|z|)^5$ near $\partial\Disk$ give
		\begin{align*}
			\frac{\lambda^2}{2}\int_\Disk\frac{\rho^2q^2}{\omega}\,dA
			&\leq\int_\Disk\frac{\Delta q\,(\Delta q+\lambda\rho q)}{\omega}\,dA
			=2\int_\Disk\Delta q\,dA\\
			&=2\lim_{r\uparrow1}\int_{|z|=r}\partial_r q\,d\sigma
			=0.
		\end{align*}
		Since $\rho,\omega>0$,
		this forces $q\equiv0$, contradicting
		$\Delta q+\lambda\rho q=2\omega>0$. Hence $m_2(\Om)\leq2$. The proof is complete.
	\end{proof}

	\section{A three-point inequality for the boundary Green function}
	\label{sec:three-point}

	Sections \ref{sec:three-point}-\ref{sec:nodal-proof} are devoted to the proof of Theorem \ref{thm:nodal-line}. In this section, we will use the multiplicity bound $m_2\leq2$ to prove the three-point inequality in
	Proposition~\ref{prop:three-point}, which will play a crucial role in proving Theorem \ref{thm:nodal-line}.

	Let $V$ be a bounded $C^\infty$ Jordan domain, and let
	$G_{V,\mu}$ denote the integral kernel of the resolvent
	$R_\mu=(H_V-\mu)^{-1}$ for
	$\mu\in\R\setminus\operatorname{spec}(H_V)$, where $H_V=-\Delta$ is the
	self-adjoint Dirichlet Laplacian on $L^2(V)$ associated with the
	quadratic form $\int_V|\nabla u|^2\,dA$ on $H_0^1(V)$.
	Thus
	\[
	(R_\mu g)(x)=\int_V G_{V,\mu}(x,y)g(y)\,dA,
	\]
	and
	\[
	(-\Delta_x-\mu)G_{V,\mu}(x,y)=\delta_y(x),
	\qquad G_{V,\mu}(\cdot,y)|_{\partial V}=0.
	\]
	With $\nu_x$ and $\nu_y$ denoting the outward unit normals at
	$x$ and $y$, set
	\begin{equation}\label{eq:Kdef}
		\mathcal K_{V,\mu}(x,y)
		:=\partial_{\nu_x}\partial_{\nu_y}G_{V,\mu}(x,y),
		\qquad x,y\in\partial V,\quad x\ne y.
	\end{equation}
	By $G_{V,\mu}(x,y)=G_{V,\mu}(y,x)$ and elliptic regularity,
	\[
	\mathcal K_{V,\mu}(x,y)=\mathcal K_{V,\mu}(y,x),
	\qquad
	\mathcal K_{V,\mu}
	\in C^\infty\bigl((\partial V\times\partial V)
	\setminus\{(x,x):x\in\partial V\}\bigr).
	\]
	Moreover, if $\mu<\lambda_1(V)$, the positivity of $G_{V,\mu}$
	and the Hopf boundary point lemma give
	\[
	\mathcal K_{V,\mu}(x,y)>0
	\qquad \mathrm{for}\qquad x,y\in\partial V,\ x\ne y.
	\]
	
	Let $\Lambda_\mu$ denote the Dirichlet-to-Neumann operator, namely
	\begin{align}\label{Sec 5 f-1}  
		\begin{cases} (-\Delta-\mu)v=0\quad\text{in }V,\\
			v=g\quad\text{on }\partial V,\end{cases}\quad \Lambda_\mu g:=\partial_\nu v|_{\partial V}.
	\end{align}
	By Green's representation formula,
	\begin{equation}\label{eq:sec5-grer}
		v(x)=-\int_{\partial V}
		\partial_{\nu_y}G_{V,\mu}(x,y)g(y)\,d\sigma(y),
		\qquad x\in V.
	\end{equation}
	Consequently,
	\begin{align}\label{Sec 5 f-2}
		(\Lambda_\mu g)(x)
		=-\int_{\partial V}
		\mathcal K_{V,\mu}(x,y)g(y)\,d\sigma(y),\quad\text{for }x\in\partial V\setminus\operatorname{supp}g.
	\end{align}
	Thus $-\mathcal K_{V,\mu}$ is the off-diagonal kernel of the Dirichlet-to-Neumann map
	$\Lambda_\mu$.
	
	Let $\T=\R/(2\pi\mathbb Z)$ and let
	$\gamma:\T\to\partial V$ be a smooth diffeomorphism.
	Write $x=\gamma(\theta)$ and $y=\gamma(\theta')$. Since
	$d\sigma(x)=|\gamma'(\theta)|\,d\theta$ and
	$d\sigma(y)=|\gamma'(\theta')|\,d\theta'$, we have
	\[
	\begin{aligned}
		\mathcal K_{V,\mu}(x,y)\,d\sigma(x)\,d\sigma(y)
		&=|\gamma'(\theta)||\gamma'(\theta')|
		\mathcal K_{V,\mu}(\gamma(\theta),\gamma(\theta'))
		\,d\theta\,d\theta',\\
		-\partial_\nu v\,d\sigma
		&=-|\gamma'(\theta)|\partial_\nu v(\gamma(\theta))\,d\theta.
	\end{aligned}
	\]
	In particular, the sign of the kernel is preserved under
	a change of boundary coordinates. Throughout, integration against
	$d\theta$ on $\T$ is over one full period $[0,2\pi]$
	with Lebesgue measure. 
	
	The purpose of this section is to prove the following proposition.
	
	\begin{proposition}\label{prop:three-point}
		Suppose that $\lambda_1(V)<\beta<\lambda_2(V)$. For each
		$x_1\in\partial V$ there are $x_2,x_3\in\partial V$ such that
		the three points are pairwise distinct and
		\begin{align}\label{Sec 5 f-0}
		\mathcal K_{V,\beta}(x_i,x_j)\leq0,
		\qquad 1\leq i<j\leq3.
	\end{align}
	\end{proposition}
	
	We prove this proposition by contradiction. The proof is quite long and technical; the basic idea is as follows. Assuming that inequality \eqref{Sec 5 f-0} fails at some boundary point, we use the first spectral pole and the diagonal singularity of the kernel to construct a map of nonzero Brouwer degree. We then attach three exterior domains to $V$ through small openings and reduce the spectral problem to a symmetric $3\times 3$ matrix. To leading order, its three independent off-diagonal entries are governed by the three pairwise values of $\mathcal K_{V,\mu}$ at the centers of the openings, with $\lambda_1(V)<\mu<\beta$. The degree argument allows us to choose the parameters so that the matrix vanishes. The resulting bounded, simply connected domain has a triple second Dirichlet eigenvalue, contradicting Theorem~\ref{thm:multiplicity}.

	\subsection{The first spectral pole}
	
	Fix a Riemann map $f:\Disk\to V$. Since $\partial V$ is a $C^\infty$
	Jordan curve, the Kellogg--Warschawski theorem
	\cite[Theorems~3.5 and~3.6]{Pommerenke} gives
	$f\in C^\infty(\overline\Disk)$ and $f'\ne0$ on $\overline\Disk$.
	Set $\gamma(\theta)=f(e^{\mathbf{i}\theta})$. In this parametrization
	the kernel density is
	\begin{align}\label{Sec 5 f-3}
		\widetilde K_{V,\mu}(\theta,\theta')
		=|\gamma'(\theta)||\gamma'(\theta')|
		\mathcal K_{V,\mu}(\gamma(\theta),\gamma(\theta')),
		\quad |\gamma'(\theta)|=|f'(e^{\mathbf{i}\theta})|.
	\end{align}
	For $\theta\in\mathbb T$ and $x\in V$, set
	\begin{align}\label{Sec 5 f-6}
		\mathcal H(\theta)
		:=\frac{1}{4\pi\sin^2(\theta/2)},\quad
		\mathscr P_\theta(x)
		:=\frac{1-|f^{-1}(x)|^2}{2\pi|e^{\mathbf{i}\theta}-f^{-1}(x)|^2}.
	\end{align}

	We compute the kernel for $\mu=0$. Write $\zeta=e^{\mathbf{i}\theta}$.
	Since $\gamma'(\theta)=\mathbf{i}\zeta f'(\zeta)$, the radial velocity
	$\zeta f'(\zeta)$ is perpendicular to $\gamma'(\theta)$ and has length
	$|\gamma'(\theta)|$. It points outward since $f(r\zeta)$ approaches
	$\gamma(\theta)$ from inside $V$ as $r\uparrow1$, so $
	\zeta f'(\zeta)
	=|\gamma'(\theta)|\,\nu(\gamma(\theta))
	$, where $\nu$ is the unit outer normal of $\partial V$. Then for $h$ smooth
	up to the boundary $\partial V$ near $\gamma(\theta)$, the chain rule gives
	\[
	\left.\partial_r h(f(r\zeta))\right|_{r=1^-}
	=|\gamma'(\theta)|\,\partial_\nu h(\gamma(\theta)).
	\]
	Applying this identity at $\gamma(\theta')=f(e^{\mathbf{i}\theta'})$ to $h(y)=G_{V,0}(f(w),y)$, it follows from
	\eqref{eq:rm-green} that
	\[
	\begin{aligned}
		-|\gamma'(\theta')|\,\partial_{\nu_y}
		G_{V,0}(f(w),\gamma(\theta'))
		&=-\left.\partial_r G_\Disk(w,re^{\mathbf{i}\theta'})
		\right|_{r=1^-}\\
		&=\frac{1-|w|^2}{2\pi|e^{\mathbf{i}\theta'}-w|^2}
		=\mathscr P_{\theta'}(f(w)).
	\end{aligned}
	\]
	Since $d\sigma(y)=|\gamma'(\theta')|\,d\theta'$, Green's representation
	formula \eqref{eq:sec5-grer} identifies $\mathscr P_{\theta'}$ as the harmonic Poisson
	kernel with respect to $d\theta'$. Applying the same normal derivative
	identity in the first variable gives, for $\theta\ne\theta'$, \begin{align}\label{eq:sec5-wdeKV}
		\widetilde K_{V,0}(\theta,\theta')
		=-\left.\partial_r\mathscr P_{\theta'}(f(re^{\mathbf{i}\theta}))
		\right|_{r=1^-}
		=\frac{1}{\pi|e^{\mathbf{i}\theta}-e^{\mathbf{i}\theta'}|^2}
		=\mathcal H(\theta-\theta').
	\end{align}
	In particular,
	\[
	\mathcal H(\theta-\theta')>0,\qquad
	\mathcal H(\theta-\theta')
	\sim\frac{1}{\pi(\theta-\theta')^2}
	\quad\text{as }\theta'\to\theta.
	\]
	
	Let $\phi$ be the positive first eigenfunction with
	$\|\phi\|_{L^2(V)}=1$. By the Hopf boundary point lemma, we set
	\begin{equation}\label{eq:sec5-Axde}
		\widetilde{A}(x):=-\partial_\nu\phi(x)>0,
		\qquad x\in\partial V.
	\end{equation}
	Write $\lambda_j=\lambda_j(V)$ for $j=1,2$. Since $\lambda_1(V)$ is simple, we can 
	write $R_{\mu}=(H_{V}-\mu)^{-1}$ as
	\begin{equation}\label{eq:sec5-spde}
		R_\mu
		=\frac{\langle\,\cdot\,,\phi\rangle\phi}{\lambda_1-\mu}
		+R_\mu^\perp,\quad\text{for }\mu\notin\operatorname{Spec}(H_V).
	\end{equation}
	Let $g\in C^\infty(\overline V)$ and set $w=R_\mu^\perp g$.
	We claim that, for $\mu\ne\lambda_1$ sufficiently close to $\lambda_1$,
	\begin{align}\label{Sec 5 Lem 1 f-1}
		\|R_\mu^\perp g\|_{W^{2,3/2}(V)}
		\leq C\|g\|_{L^{3/2}(V)}
	\end{align}
	with $C$ independent of $\mu$ and $g$. Indeed, the definition $w=R_\mu^\perp g$ implies
	$w\in H_0^1(V)$, $w\perp\phi$, and
	\[
	(-\Delta-\mu)w=g-\langle g,\phi\rangle\phi.
	\]
	Testing this equation against $w$ and using $w\perp\phi$, we obtain
	\[
	\|\nabla w\|_{L^2(V)}^2-\mu\|w\|_{L^2(V)}^2
	=\int_V g w\,dA.
	\]
	By the variational characterization of $\lambda_2$,
	$\lambda_2\|w\|_{L^2(V)}^2\leq\|\nabla w\|_{L^2(V)}^2$.
	For $\mu$ sufficiently close to $\lambda_1$, we have
	$0<\mu\leq(\lambda_1+\lambda_2)/2$. Hence
	\[
	\begin{aligned}
		\frac{\lambda_2-\lambda_1}{2\lambda_2}
		\|\nabla w\|_{L^2(V)}^2
		&\leq \|\nabla w\|_{L^2(V)}^2-\mu\|w\|_{L^2(V)}^2
		=\int_V g w\,dA\\
		&\leq \|g\|_{L^{3/2}(V)}\|w\|_{L^3(V)}
		\leq C\|g\|_{L^{3/2}(V)}\|\nabla w\|_{L^2(V)},
	\end{aligned}
	\]
	where the last inequality follows from the Sobolev embedding
	$H_0^1(V)\hookrightarrow L^3(V)$ and Poincar\'e's inequality.
	It follows that
	\[
	\|w\|_{H_0^1(V)}\leq C\|g\|_{L^{3/2}(V)}
	\]
	with $C$ independent of $\mu$. Applying the global Dirichlet
	estimate \cite[Theorem~9.15 and Lemma~9.17]{GT} to
	$-\Delta w=g-\langle g,\phi\rangle\phi+\mu w$, we conclude that
	\[
	\|w\|_{W^{2,3/2}(V)}
	\leq C\bigl(\|g\|_{L^{3/2}(V)}+\|w\|_{L^{3/2}(V)}\bigr)
	\leq C\|g\|_{L^{3/2}(V)}.
	\]
	By density, \eqref{Sec 5 Lem 1 f-1} holds for every
	$g\in L^{3/2}(V)$.
	
	Let $H_\mu$ denote the integral kernel of $R_\mu^\perp$, so that
	\[
	H_\mu(x,y)=G_{V,\mu}(x,y)
	-\frac{\phi(x)\phi(y)}{\lambda_1(V)-\mu}.
	\]
	By Sobolev embedding, \eqref{Sec 5 Lem 1 f-1} and H\"older's
	inequality, we have
	\begin{equation}\label{eq:sec5-Rmup}
		\|R_\mu^\perp g\|_{L^2(V)}
		\leq C\|R_\mu^\perp g\|_{W^{2,3/2}(V)}
		\leq C\|g\|_{L^{3/2}(V)}
		\leq C\|g\|_{L^2(V)},
	\end{equation}
	uniformly as $\mu\to\lambda_1(V)$.
	
	Fix distinct points $x_0,y_0\in\partial V$ and choose neighborhoods
	$U$ of $x_0$ and $W$ of $y_0$ with disjoint closures.
	For $g\in C_c^\infty(V\cap W)$, set $u=R_\mu^\perp g$.
	Since $g$ vanishes in $V\cap U$, we have
	\[
	(-\Delta-\mu)u=-\langle g,\phi\rangle\phi
	\quad\text{in }V\cap U,\qquad
	u=0\quad\text{on }\partial V\cap U.
	\]
	Since $\phi$ is smooth up to the boundary and
	$|\langle g,\phi\rangle|\leq\|g\|_{L^2(V)}$,
	the $L^2$ bound \eqref{eq:sec5-Rmup} 
	and the local elliptic boundary estimates
	\cite[Theorems~8.12 and~8.13]{GT} give
	\[
	\|u\|_{H^3(V\cap U')}
	\leq C\|g\|_{L^2(V)}
	\]
	for any neighborhood $U'$ of $x_0$ with $U'\Subset U$.
	By Sobolev embedding in dimension two, we obtain
	\begin{align*}
		\left|\int_{V\cap W}
		\partial_{\nu_x}H_\mu(x,y)g(y)\,dA(y)\right|
		&=|\partial_\nu u(x)|\leq \|u\|_{C^1(\overline{V\cap U'})}\\
		&\leq C\|u\|_{H^3(V\cap U')}\leq C\|g\|_{L^2(V)}
	\end{align*}
	for $x\in\partial V\cap U'$.
	Then by $L^2$ duality, the function
	$h_x(y):=\partial_{\nu_x}H_\mu(x,y)$ satisfies
	$\|h_x\|_{L^2(V\cap W)}\leq C$.
	
	Away from the diagonal,
	$(-\Delta_y-\mu)H_\mu(x,y)=-\phi(x)\phi(y)$.
	Differentiating in the outward normal direction at $x$ and recalling
	that $\widetilde{A}(x)=-\partial_\nu\phi(x)$, we obtain
	\[
	(-\Delta_y-\mu)h_x=\widetilde{A}(x)\phi
	\quad\text{in }V\cap W,\qquad
	h_x=0\quad\text{on }\partial V\cap W.
	\]
	Applying the same boundary estimates in the $y$ variable gives
	$|\partial_{\nu_y}h_x(y)|\leq C$ for $y\in\partial V$ near $y_0$,
	uniformly in $x$ near $x_0$ and in $\mu$ near $\lambda_1(V)$.
	Consequently,
	\[
	\begin{aligned}
		\mathcal K_{V,\mu}(x,y)
		&=\frac{\widetilde{A}(x)\widetilde{A}(y)}{\lambda_1(V)-\mu}
		+\partial_{\nu_x}\partial_{\nu_y}H_\mu(x,y)\\
		&=\frac{\widetilde{A}(x)\widetilde{A}(y)}{\lambda_1(V)-\mu}+O(1)
		\qquad\text{as }\mu\to\lambda_1,
	\end{aligned}
	\]
	locally uniformly for distinct boundary points $x,y$.
	To normalize the coefficient of this pole, define
	\begin{equation}\label{eq:sec5-widek1}
		\widehat{\mathcal K}_{V,\mu}(x,y)
		:=\frac{\mathcal K_{V,\mu}(x,y)}{\widetilde{A}(x)\widetilde{A}(y)}.
	\end{equation}
	By \eqref{Sec 5 f-3},
	\begin{equation}\label{eq:sec5-003}
		\frac{\widetilde{K}_{V,\mu}(\theta,\theta')}
		{|\gamma'(\theta)|\widetilde{A}(\gamma(\theta))|\gamma'(\theta')|\widetilde{A}(\gamma(\theta'))}
		=\widehat{\mathcal K}_{V,\mu}(\gamma(\theta),\gamma(\theta')).
	\end{equation}
	In particular, \eqref{eq:sec5-wdeKV} gives
	\begin{equation}\label{eq:sec5-004}
		\widehat{\mathcal K}_{V,0}(\gamma(\theta),\gamma(\theta'))
		=\frac{\mathcal H(\theta-\theta')}
		{\widetilde{A}(\gamma(\theta))|\gamma'(\theta)|
			\widetilde{A}(\gamma(\theta'))|\gamma'(\theta')|}.
	\end{equation}
	
	\begin{lemma}\label{lem:pole}
		Let $\mu=\lambda_1(V)+\delta$, with $\delta>0$ sufficiently
		small. If $d_{\theta,\theta'}$ is the shorter distance between
		$\theta$ and $\theta'$ on $\T$, then, uniformly off the diagonal,
		\begin{equation}\label{eq:ground-pole}
			\widehat{\mathcal K}_{V,\mu}(\gamma(\theta),\gamma(\theta'))
			=-\frac1\delta
			+\widehat{\mathcal K}_{V,0}(\gamma(\theta),\gamma(\theta'))
			+O(1+|\log d_{\theta,\theta'}|).
		\end{equation}
		Moreover, $\widehat{\mathcal K}_{V,\mu}$ tends to $+\infty$ at
		the diagonal, uniformly when $\mu$ ranges over a compact
		subinterval of $(\lambda_1(V),\lambda_2(V))$.
	\end{lemma}
	
	\begin{proof}
		Given $g,h\in C^\infty(\partial V)$,
		let $u=\mathscr P_Vg$ and $v=\mathscr P_Vh$ be the harmonic
		extensions of $g$ and $h$, that is,
		\[
		\begin{cases} -\Delta u=0\quad\text{in }V,\\
			u=g\quad\text{on }\partial V,\end{cases}
		\quad \begin{cases} -\Delta v=0\quad\text{in }V,\\
			v=h\quad\text{on }\partial V.\end{cases}
		\]
		Since
		\begin{equation}\label{eq:sec5-deltamu}
			(-\Delta-\mu)(u+\mu R_\mu u)=0 \quad\text{in }V,
			\qquad (u+\mu R_\mu u)|_{\partial V}=g,
		\end{equation}
		it follows from \eqref{Sec 5 f-1} that $\Lambda_\mu g=\partial_\nu(u+\mu R_\mu u)$.
		Moreover, since $v$ is harmonic and $R_\mu u$ vanishes on
		$\partial V$, integration by parts gives
		\[
		\int_V \nabla v\cdot\nabla(R_\mu u)\,dA=0.
		\]
		Using \eqref{eq:sec5-deltamu}, $v|_{\partial V}=h$, $\Delta u=0$, and
		$\partial_\nu u=\Lambda_0g$, we have
		\begin{align}\label{Sec 5 f-4}
			\int_{\partial V} h\,\Lambda_\mu g\,d\sigma
			&=\int_V \nabla v\cdot\nabla(u+\mu R_\mu u)\,dA\nonumber
			-\mu\int_V v(u+\mu R_\mu u)\,dA\\
			&=\int_{\partial V} h\,\Lambda_0g\,d\sigma
			-\mu\int_V uv\,dA
			-\mu^2\int_V (R_\mu u)v\,dA.
		\end{align}
		For $g,h$ with disjoint supports, write $g,h$ also for their
		pullbacks by $\gamma$. Then \eqref{Sec 5 f-2}, \eqref{Sec 5 f-3} and \eqref{eq:sec5-wdeKV} yield
		\begin{align}\label{eq:sec5-001}
			\int_{\partial V} h\,\Lambda_\mu g\,d\sigma
			&=-\int_0^{2\pi}\!\int_0^{2\pi} h(\theta)g(\theta')\,
			\widetilde K_{V,\mu}(\theta,\theta')\,d\theta'\,d\theta,\\
			\label{eq:sec5-002}  \int_{\partial V} h\,\Lambda_0 g\,d\sigma
			&=-\int_0^{2\pi}\!\int_0^{2\pi} h(\theta)g(\theta')\,
			\mathcal H(\theta-\theta')\,d\theta'\,d\theta.
		\end{align}

		By \eqref{Sec 5 Lem 1 f-1} and the spectral decomposition \eqref{eq:sec5-spde}, the resolvent $R_\mu$ extends continuously from $L^{3/2}(V)$
		to $W^{2,3/2}(V)\hookrightarrow L^\infty(V)$ for
		$\mu\ne\lambda_1$ sufficiently close to $\lambda_1$.
		Moreover, for any compact interval
		$I\subset(\lambda_1(V),\lambda_2(V))$, the same argument as in
		the proof of \eqref{Sec 5 Lem 1 f-1}, using
		\[
		\|\nabla w\|_{L^2(V)}^2-\mu\|w\|_{L^2(V)}^2
		\geq
		\left(1-\frac{\sup I}{\lambda_2(V)}\right)
		\|\nabla w\|_{L^2(V)}^2,
		\quad\text{for }\;w\perp\phi,
		\]
		gives a uniform bound for $R_\mu^\perp$ from $L^{3/2}(V)$
		to $W^{2,3/2}(V)$. Since
		\[
		\begin{aligned}
			\left\|
			\frac{\langle g,\phi\rangle\phi}{\lambda_1-\mu}
			\right\|_{W^{2,3/2}(V)}
			=\frac{|\langle g,\phi\rangle|}{\mu-\lambda_1}
			\|\phi\|_{W^{2,3/2}(V)}
			\leq\frac{C}{\inf I-\lambda_1}
			\|g\|_{L^{3/2}(V)}
		\end{aligned}
		\]
		holds uniformly for $\mu\in I$, we have
		\[
		\sup_{\mu\in I}
		\|R_\mu\|_{L^{3/2}(V)\to W^{2,3/2}(V)}<\infty.
		\]

		Since $f$ is smooth up to $\partial\Disk$, $f'$ is bounded
		on $\Disk$.
		By \eqref{Sec 5 f-6} and
		$1-|w|^2\leq2|e^{\mathbf{i}\theta}-w|$, changing variables $x=f(w)$ leads to
		\[
		\begin{aligned}
			\|\mathscr P_\theta\|_{L^{3/2}(V)}^{3/2}
			=\int_{\Disk}|\mathscr P_\theta(f(w))|^{3/2}
			|f'(w)|^2\,dA
			\leq\frac{\|f'\|_{L^\infty(\Disk)}^2}{\pi^{3/2}}
			\int_{\Disk}\frac{dA}{|e^{\mathbf{i}\theta}-w|^{3/2}},
		\end{aligned}
		\]
		so
		\[
		\sup_{\theta\in\T}
		\|\mathscr P_\theta\|_{L^{3/2}(V)}<\infty.
		\]
		Moreover, by continuity of rotations in $L^{3/2}(\Disk)$, the map
		$\theta\mapsto\mathscr P_\theta$ is continuous in $L^{3/2}(V)$.
		Consequently,
		\[
		\int_V\mathscr P_\theta
		(R_\mu\mathscr P_{\theta'})\,dA
		\]
		is continuous in $(\theta,\theta')$. Also, since
		\[
		1-|w|^2\leq
		2\min\{|e^{\mathbf{i}\theta}-w|,
		|e^{\mathbf{i}\theta'}-w|\},
		\]
		we have
		\[
		\mathscr P_\theta(f(w))\mathscr P_{\theta'}(f(w))
		\leq
		\frac{4}{\pi^2
			|e^{\mathbf{i}\theta}-e^{\mathbf{i}\theta'}|^2}.
		\]
		Thus $\int_V\mathscr P_\theta\mathscr P_{\theta'}\,dA$
		is continuous on
		$\{(\theta,\theta')\in\mathbb T\times\mathbb T:
		\theta\neq\theta'\}$ by dominated convergence.
		
		By the Poisson representations of $u=\mathscr P_Vg$ and
		$v=\mathscr P_Vh$, 
		\[
		u(x)
		=\int_0^{2\pi}\mathscr P_\theta(x)
		g(\theta)\,d\theta,\quad  v(x)
		=\int_0^{2\pi}\mathscr P_\theta(x)
		h(\theta)\,d\theta,
		\]
		Fubini's theorem and the boundedness of
		$R_\mu:L^{3/2}(V)\to L^\infty(V)$ give
		\[
		\begin{aligned}
			\int_V uv\,dA
			&=\int_0^{2\pi}\!\int_0^{2\pi} h(\theta)g(\theta')
			\left(\int_V \mathscr P_\theta\mathscr P_{\theta'}\,dA\right)
			d\theta'\,d\theta,\\
			\int_V (R_\mu u)v\,dA
			&=\int_0^{2\pi}\!\int_0^{2\pi} h(\theta)g(\theta')
			\left(\int_V \mathscr P_\theta
			(R_\mu\mathscr P_{\theta'})\,dA\right)
			d\theta'\,d\theta.
		\end{aligned}
		\]
		Substituting these expressions and \eqref{eq:sec5-001}-\eqref{eq:sec5-002} into \eqref{Sec 5 f-4} and
		using the arbitrariness of $h$ and $g$ with disjoint supports,
		together with the continuity of the kernels off the diagonal,
		we obtain, for every $\theta\ne\theta'$,
		\begin{equation}\label{eq:poisson-identity}
			\widetilde K_{V,\mu}(\theta,\theta')
			=
			\mathcal H(\theta-\theta')
			+\mu\int_V \mathscr P_\theta\mathscr P_{\theta'}\,dA
			+\mu^2\int_V \mathscr P_\theta
			(R_\mu\mathscr P_{\theta'})\,dA .
		\end{equation}
		It remains to estimate the two integral terms on the right-hand
		side of \eqref{eq:poisson-identity}.
		
		\medskip
		\noindent\textbf{Step 1.}
		To estimate the last term on the right-hand side of
		\eqref{eq:poisson-identity}, since
		$W^{2,3/2}(V)\hookrightarrow L^\infty(V)$ and
		$\sup_\theta\|\mathscr P_\theta\|_{L^{3/2}(V)}<\infty$,
		by \eqref{Sec 5 Lem 1 f-1} we have
		\[
		\left|\int_V \mathscr P_\theta
		(R_\mu^\perp\mathscr P_{\theta'})\,dA\right|
		\leq \|\mathscr P_\theta\|_{L^1(V)}
		\|R_\mu^\perp\mathscr P_{\theta'}\|_{L^\infty(V)}
		\leq C.
		\]
		Thus, using \eqref{eq:sec5-spde}, we get that uniformly in $\theta$ and $\theta'$ and for $\mu$
		sufficiently close to $\lambda_1$,
		\begin{align}\label{Sec 5 Lem 1 f-4}
			\mu^2\int_V \mathscr P_\theta(R_\mu\mathscr P_{\theta'})\,dA
			=
			\frac{\mu^2}{\lambda_1-\mu}
			\left(\int_V\mathscr P_\theta\phi\,dA\right)
			\left(\int_V\mathscr P_{\theta'}\phi\,dA\right)+O(1).
		\end{align}
		Since $-\Delta\phi=\lambda_1\phi$, $\phi|_{\partial V}=0$, and
		$\widetilde{A}=-\partial_\nu\phi$, recalling that $u=\mathscr P_Vg$,
		Green's formula gives
		\[
		\lambda_1\int_V u\phi\,dA=\int_V u(-\Delta \phi)\,dA=\int_{\partial V}g\widetilde{A}\,d\sigma.
		\]
		Using the Poisson representation of $u$ on the left and
		$d\sigma=|\gamma'(\theta)|\,d\theta$ on the right, we obtain,
		by the arbitrariness of $g$ and continuity in $\theta$,
		\begin{align}\label{Sec 5 Lem 1 f-2}
			\lambda_1\int_V\mathscr P_\theta\phi\,dA
			=|\gamma'(\theta)|\widetilde{A}(\gamma(\theta)).
		\end{align}
		
		\medskip
		\noindent\textbf{Step 2.}
		It remains to estimate the first integral in
		\eqref{eq:poisson-identity}. The Poisson semigroup
		identity gives
		\[
		\int_0^{2\pi}
		\mathscr P_\theta(f(re^{\mathbf{i}\,t}))
		\mathscr P_{\theta'}(f(re^{\mathbf{i}\,t}))\,dt
		=
		\frac{1-r^4}{2\pi|1-r^2e^{\mathbf{i}\,(\theta-\theta')}|^2}.
		\]
		Changing variables to $z=f(re^{\mathbf{i}\,t})$, so that
		$dA=|f'(re^{\mathbf{i}\,t})|^2r\,dr\,dt$, and using the boundedness
		of $|f'|$ on $\overline{\Disk}$ and the nonnegativity of
		the Poisson kernels, we obtain
		\[
		\int_V\mathscr P_\theta\mathscr P_{\theta'}\,dA
		\leq C\int_0^1
		\frac{(1-r^4)r}{|1-r^2e^{\mathbf{i}\,(\theta-\theta')}|^2}\,dr.
		\]
		The contribution from $0\leq r\leq 1/2$ is uniformly bounded.
		For $1/2\leq r<1$, we have
		\[
		|1-r^2e^{\mathbf{i}\,(\theta-\theta')}|^2
		=(1-r^2)^2+4r^2\sin^2(d_{\theta,\theta'}/2)
		\geq c( (1-r)^2+d_{\theta,\theta'}^2)
		\]
		for some $c>0$, 
		since $0\leq d_{\theta,\theta'}\leq\pi$. Hence, for
		$\theta\ne\theta'$,
		\begin{align}\label{Sec 5 Lem 1 f-3}
			\begin{aligned}
				\int_V\mathscr P_\theta\mathscr P_{\theta'}\,dA
				&\leq C+C\int_{1/2}^1
				\frac{1-r}{(1-r)^2+d_{\theta,\theta'}^2}\,dr\\
				&=C+\frac C2\log\!\left(1+\frac{1}{4d_{\theta,\theta'}^2}\right)
				\leq C\bigl(1+|\log d_{\theta,\theta'}|\bigr).
			\end{aligned}
		\end{align}
		
		Substituting 
		\eqref{Sec 5 Lem 1 f-4}, \eqref{Sec 5 Lem 1 f-2}, and \eqref{Sec 5 Lem 1 f-3}
		into \eqref{eq:poisson-identity}, we obtain
		\begin{align}\label{eq:poisson-identity-1}
			\widetilde K_{V,\mu}(\theta,\theta')
			&=
			\mathcal H(\theta-\theta')
			+\mu\int_V \mathscr P_\theta\mathscr P_{\theta'}\,dA
			+\mu^2\int_V \mathscr P_\theta
			(R_\mu\mathscr P_{\theta'})\,dA \nonumber\\
			&=
			\frac{\mu^2|\gamma'(\theta)||\gamma'(\theta')|
				\widetilde{A}(\gamma(\theta))\widetilde{A}(\gamma(\theta'))}
			{\lambda_1^2(\lambda_1-\mu)}
			\nonumber\\
			&\quad+\mathcal H(\theta-\theta')
			+O\bigl(1+|\log d_{\theta,\theta'}|\bigr),
		\end{align}
		uniformly for $\theta\ne\theta'$ and $\mu\ne\lambda_1$
		sufficiently close to $\lambda_1$.
		Since $\widetilde{A}(\gamma(\theta))|\gamma'(\theta)|$ is bounded above
		and away from zero on $\T$, using \eqref{eq:sec5-003}-\eqref{eq:sec5-004}, 
		\[
		\frac{\mu^2}{\lambda_1^2(\lambda_1-\mu)}
		=\frac{1}{\lambda_1-\mu}
		-\frac{\mu+\lambda_1}{\lambda_1^2},
		\]
		and taking $\mu=\lambda_1+\delta$, we obtain
		\begin{equation}\label{eq:ground-pole-harmonic}
			\widehat{\mathcal K}_{V,\lambda_1+\delta}
			(\gamma(\theta),\gamma(\theta'))
			=-\frac1\delta
			+\widehat{\mathcal K}_{V,0}(\gamma(\theta),\gamma(\theta'))
			+O(1+|\log d_{\theta,\theta'}|),
		\end{equation}
		uniformly for $\theta\ne\theta'$ and all sufficiently
		small $\delta>0$. This proves \eqref{eq:ground-pole}.
		
		Finally, fix a compact interval
		$I\subset(\lambda_1(V),\lambda_2(V))$. By the uniform bound
		for $R_\mu:L^{3/2}(V)\to L^\infty(V)$ established above,
		the term $\mu^2\int_V \mathscr P_\theta
		(R_\mu\mathscr P_{\theta'})\,dA$ in \eqref{eq:poisson-identity} is $O_I(1)$,
		and the term $\mu\int_V \mathscr P_\theta\mathscr P_{\theta'}\,dA$ satisfies the same estimate
		\eqref{Sec 5 Lem 1 f-3}. Consequently,
		\[
		\widehat{\mathcal K}_{V,\mu}(\gamma(\theta),\gamma(\theta'))
		=\widehat{\mathcal K}_{V,0}(\gamma(\theta),\gamma(\theta'))
		+O_I(1+|\log d_{\theta,\theta'}|).
		\]
		Equations \eqref{eq:sec5-004} and \eqref{Sec 5 f-6} give
		\[
		\widehat{\mathcal K}_{V,0}(\gamma(\theta),\gamma(\theta'))
		=
		\frac{\mathcal H(\theta-\theta')}
		{\widetilde A(\gamma(\theta))|\gamma'(\theta)|
			\widetilde A(\gamma(\theta'))|\gamma'(\theta')|}
		\simeq d_{\theta,\theta'}^{-2}
		\]
		uniformly for $\theta\neq\theta'$. Since
		$1+|\log d_{\theta,\theta'}|
		=o(d_{\theta,\theta'}^{-2})$ as $d_{\theta,\theta'}\to0$, we obtain $\widehat{\mathcal K}_{V,\mu}(\gamma(\theta),\gamma(\theta'))\to+\infty$ uniformly for $\mu\in I$, as $d_{\theta,\theta'}\to0$. The proof is complete.
	\end{proof}

	\subsection{The degree computation}
	
	\begin{lemma}\label{lem:degree}
		Suppose that $\lambda_1(V)<\beta<\lambda_2(V)$. Fix
		$x_1\in\partial V$ and assume that, whenever
		$x_1,x_2,x_3\in\partial V$ are pairwise distinct,
		\begin{equation}\label{eq:positive}
			\max_{1\leq i<j\leq3}\mathcal K_{V,\beta}(x_i,x_j)>0.
		\end{equation}
		Let $l_1,l_2$ be the successive positive gaps from $x_1$ to $x_2$
		and from $x_2$ to $x_3$ in the conformal angular coordinate. For $\alpha=\lambda_1(V)+\delta$ with $\delta>0$ sufficiently small,
		there exists a bounded open set $\mathcal P$ in the variables
		$(l_1,l_2,\mu)$, with $\alpha<\mu<\beta$, such that the three
		points are uniformly separated on $\overline{\mathcal P}$
		and the map
		\[
		\mathcal F=\mathcal F (l_1,l_2,\mu)=
		\bigl(\widehat{\mathcal K}_{V,\mu}(x_1,x_2),
		\widehat{\mathcal K}_{V,\mu}(x_2,x_3),
		\widehat{\mathcal K}_{V,\mu}(x_3,x_1)\bigr)
		\]
		has no zero on $\partial\mathcal P$ and satisfies
		\[
		|\deg(\mathcal F,\mathcal P,0)|=1.
		\]
		In particular, the three kernel values vanish simultaneously
		at some point of $\mathcal P$.
	\end{lemma}
	
	\begin{proof}
		After precomposing $f$ with a rotation, we may assume that
		$\gamma(0)=x_1$. Thus
		\[
		x_2=\gamma(l_1),\qquad x_3=\gamma(l_1+l_2),\qquad
		l_3=2\pi-l_1-l_2.
		\]
		Let $\alpha=\lambda_1(V)+\delta<\beta$, with $\delta>0$.
		For $l_1,l_2,l_3>0$ and $\mu\in[\alpha,\beta]$, consider the
		homotopy with values in $\R^3$ given by
		\[
		\mathcal F_t(l_1,l_2,\mu)
		=(1-t)\mathcal F(l_1,l_2,\mu)
		+t\left(\mathcal H(l_i)
		-\frac{\beta-\mu}{\delta(\beta-\alpha)}\right)_{i=1}^3,
		\qquad 0\leq t\leq1.
		\]
		
		\textbf{Step 1:} We first show that, for all sufficiently small $\delta>0$,
		$\mathcal F_t(l_1,l_2,\alpha)\ne0$ for all positive gaps and all
		$t\in[0,1]$. Suppose otherwise. Then there exist a sequence
		$\delta_n\downarrow0$ and, for each $n$, positive gaps
		$l_{1,n},l_{2,n},l_{3,n}$ with sum $2\pi$ and a parameter
		$t_n\in[0,1]$ such that $\mathcal F_{t_n}(l_{1,n},l_{2,n},\alpha_n)=0$, where
		$\alpha_n:=\lambda_1(V)+\delta_n$.
		The point $x_1=\gamma(0)$ is fixed throughout. Write
		\[
		x_{1,n}=x_{4,n}=x_1,\qquad
		x_{2,n}=\gamma(l_{1,n}),\qquad
		x_{3,n}=\gamma(l_{1,n}+l_{2,n}),
		\]
		and let $d_{i,n}=\min\{l_{i,n},2\pi-l_{i,n}\}$. Since
		$\mu=\alpha_n$, the three zero equations are
		\[
		0=(1-t_n)\widehat{\mathcal K}_{V,\alpha_n}(x_{i,n},x_{i+1,n})
		+t_n\bigl(\mathcal H(l_{i,n})-\delta_n^{-1}\bigr),
		\quad i=1,2,3.
		\]
		By \eqref{eq:ground-pole-harmonic}, it follows that
		\[
		\frac1{\delta_n}
		=(1-t_n)\widehat{\mathcal K}_{V,0}(x_{i,n},x_{i+1,n})
		+t_n\mathcal H(l_{i,n})+O(1+|\log d_{i,n}|),
		\quad i=1,2,3,
		\]
		where the implied constant is independent of $n$ and $i$.
		If, for some $i$, the distance $d_{i,n}$ stayed bounded away
		from zero along a subsequence, the corresponding right-hand side
		would remain bounded, whereas $\delta_n^{-1}\to\infty$, a contradiction.
		Thus $d_{i,n}\to0$ for each $i$. In particular,
		$x_{2,n}\to x_1$ and $x_{3,n}\to x_1$.
		
		Since $\mathcal H(l_{i,n})=\mathcal H(d_{i,n})$ and
		$d_{i,n}^2\mathcal H(d_{i,n})\to1/\pi$, formula \eqref{eq:sec5-004} gives
		\[
		d_{i,n}^2\widehat{\mathcal K}_{V,0}(x_{i,n},x_{i+1,n})
		\longrightarrow
		\frac{1}{\pi \widetilde A(x_1)^2|\gamma'(0)|^2},
		\qquad i=1,2,3.
		\]
		Multiplying the equation for $\delta_n^{-1}$ by $d_{i,n}^2$
		and using $d_{i,n}^2(1+|\log d_{i,n}|)\to0$, we obtain
		\[
		\frac{d_{i,n}^2}{\delta_n}
		=\frac{1-t_n}{\pi \widetilde A(x_1)^2|\gamma'(0)|^2}
		+\frac{t_n}{\pi}+o(1),
		\qquad i=1,2,3.
		\]
		For each $n$, the term $\frac{1-t_n}{\pi \widetilde A(x_1)^2|\gamma'(0)|^2}
		+\frac{t_n}{\pi}$ is the same for all three indices,
		and it has a positive lower bound independent of $n$. Hence
		\[
		\frac{\max_{1\leq i\leq3}d_{i,n}}
		{\min_{1\leq i\leq3}d_{i,n}}\longrightarrow1.
		\]
		However, since $x_{2,n}\to x_1$ and $x_{3,n}\to x_1$,
		for all sufficiently large $n$, the three points lie on
		an angular arc of length less than $\pi$. On this arc the largest
		pairwise distance is the sum of the other two, so $\max_i d_{i,n}/\min_i d_{i,n}\geq2$. This contradiction proves $\mathcal F_t(l_1,l_2,\alpha)\ne0$ for all sufficiently small $\delta>0$.
		
		\textbf{Step 2:} Fix such a small $\delta>0$ with $\delta^{-1}>\mathcal H(2\pi/3)$.
		For $0<h<2\pi/3$ to be determined later, set
		\[
		\mathcal P
		:=\{(l_1,l_2):l_1,l_2>h,\ 2\pi-l_1-l_2>h\}
		\times(\alpha,\beta).
		\]
		On $\overline{\mathcal P}$, all arcs joining any two distinct
		marked points have angular length at least $h$. Hence the points
		are uniformly separated and $\mathcal F$ is continuous there.

		On each lateral face $l_i=h$, the points $x_i$ and $x_{i+1}$
		have angular separation $h$, where $x_4=x_1$. Since $\delta$
		is fixed, $[\alpha,\beta]$ is a compact subinterval of $(\lambda_1(V),\lambda_2(V))$. By the uniform diagonal divergence in
		Lemma~\ref{lem:pole} and $\mathcal H(h)\to+\infty$ as $h\downarrow0$, we may choose $h>0$ so small that
		\[
		\widehat{\mathcal K}_{V,\mu}(x_i,x_{i+1})>0
		\qquad\text{on }l_i=h,\quad
		i=1,2,3,\quad \forall\mu\in[\alpha,\beta],
		\]
		and $\mathcal H(h)>\delta^{-1}$. Fix such $h$. Then
		\[
		\mathcal H(h)-\frac{\beta-\mu}{\delta(\beta-\alpha)}
		\geq \mathcal H(h)-\frac1\delta>0,\quad\forall \mu\in [\alpha,\beta].
		\]
		Thus, on $l_i=h$, the $i$th component of $\mathcal F_t$ is a
		convex combination of two positive quantities and is therefore
		positive for every $t\in[0,1]$. Thus $\mathcal F_t$ has no zeros on any of the three
		lateral faces $l_i=h$ for any $t\in [0,1]$.

		On the upper face $\mu=\beta$, at least one component of
		$\mathcal F$ is positive by \eqref{eq:positive} and \eqref{eq:sec5-widek1}, and every
		component of $\mathcal F_1$ is positive. Hence $\mathcal F_t$
		has no zeros on the upper face $\mu=\beta$ for any $t\in [0,1]$. 
		Together with the conclusion on the lower face $\mu=\alpha$ proved in Step 1, this gives $\mathcal F_t\ne0$ on
		$\partial\mathcal P$ for every $t\in[0,1]$. Thus, the topological degree $\deg(\mathcal F_t, \mathcal P, 0)$ is well-defined and is the same constant for any $t\in [0,1]$ by homotopy invariance.

		It remains to compute $\deg(\mathcal F_1, \mathcal P, 0)$. At a zero of $\mathcal F_1$,
		the three components vanish simultaneously, so
		\[
		\mathcal H(l_1)=\mathcal H(l_2)=\mathcal H(l_3)
		=\frac{\beta-\mu}{\delta(\beta-\alpha)}.
		\]
		Since $\mathcal H(s)=1/(4\pi\sin^2(s/2))$ satisfies
		$\mathcal H(s)=\mathcal H(2\pi-s)$ and is strictly decreasing
		on $(0,\pi]$, it follows that
		\[
		l_1=l_2=l_3=\frac{2\pi}{3},
		\]
		and then all the three components of $\mathcal F_1$ equal
		\[
		\mathcal H(2\pi/3)-\frac{\beta-\mu}{\delta(\beta-\alpha)}.
		\]
		This is a strictly increasing  function of $\mu$. Its value
		at $\mu=\alpha$ is $\mathcal H(2\pi/3)-\delta^{-1}<0$, and its
		value at $\mu=\beta$ is $\mathcal H(2\pi/3)>0$. Hence, there is a unique $\mu\in(\alpha,\beta)$ such that $\mathcal H(2\pi/3)-\frac{\beta-\mu}{\delta(\beta-\alpha)}=0$, i.e., $\mathcal F_1(2\pi/3,2\pi/3,\mu)=0$. Since
		$h<2\pi/3$, the point $(2\pi/3,2\pi/3,\mu)$ is the unique zero of $\mathcal F_1$
		in $\mathcal P$.
		
		To compute the Jacobian at this zero, we substitute
		$l_3=2\pi-l_1-l_2$ and obtain
		\[
		\det\frac{\partial\mathcal F_1}{\partial(l_1,l_2,\mu)}
		=
		\frac{\mathcal H'(2\pi/3)^2}{\delta(\beta-\alpha)}
		\begin{vmatrix}
			1 &  0 & 1\\
			0 &  1 & 1\\
			-1 & -1 & 1
		\end{vmatrix}
		=
		\frac{3\mathcal H'(2\pi/3)^2}{\delta(\beta-\alpha)}>0,
		\]
		where $\mathcal H'(2\pi/3)\ne0$ by the explicit formula for
		$\mathcal H$. Thus, the unique zero is nondegenerate and
		has local degree $+1$, which implies
		\[
		\deg(\mathcal F,\mathcal P,0)
		=\deg(\mathcal F_1,\mathcal P,0)=1.
		\] The proof is complete.
	\end{proof}

	\subsection{Three exterior domains and the openings}
	
	Assume \eqref{eq:positive} and fix $\mathcal P$ as in
	Lemma~\ref{lem:degree}. For $(l_1,l_2,\mu)\in\overline{\mathcal P}$,
	let $x_1,x_2,x_3$ be the corresponding marked points, with $x_1$
	fixed.
	
	\begin{lemma}\label{lem:exterior-domains}
		There exist $\tau,c_0,r_0>0$ such that, for every
		$(l_1,l_2,\mu)\in\overline{\mathcal P}$ and
		$\mathbf y=(y_1,y_2,y_3)\in[-\tau,\tau]^3$, there are smooth Jordan domains
		$V_i=V_i(x_i,\mu+y_i)$ exterior to $V$, with pairwise disjoint
		closures, satisfying
		\begin{equation}\label{eq:chambers}
			\lambda_1(V_i)=\mu+y_i,\qquad
			\lambda_2(V_i)-\mu\ge c_0,
			\qquad i=1,2,3.
		\end{equation}
		The common boundary $\partial V_i\cap\partial V$ contains the
		open arclength interval of radius $r_0$ centered at $x_i$.
		The domains depend continuously on $(x_i,\mu+y_i)$ in local
		$C^k$ identifications for every fixed $k$.
	\end{lemma}
	
	\begin{proof}
		We divide the proof into four steps.
		
		\smallskip
		\noindent{\bf Step 1. Construction in exterior coordinates.}
		Let $f_0:\mathbb C\setminus\overline \Disk\to\mathbb C\setminus\overline V$
		be an exterior Riemann map with $f_0(w)=aw+O(1)$ as $w\to\infty$,
		where $a\ne0$. To see that the same boundary regularity holds for
		$f_0$, fix $p\in V$ and set
		\[
		g_0(z)=\begin{cases}\frac{1}{f_0(1/z)-p},\quad0<|z|<1,\\
			0\quad z=0.\end{cases}
		\]
		Since $g_0(z)=z/a+O(z^2)$ near $0$, the extension is conformal there.
		The map $g_0$ sends $\Disk$ conformally onto the bounded $C^\infty$
		Jordan domain obtained by applying $y\mapsto1/(y-p)$ to the exterior
		of $V$, including infinity. By the Kellogg--Warschawski theorem
		\cite[Theorems~3.5 and~3.6]{Pommerenke}, $g_0$ is smooth up to
		$\partial\Disk$ and $g_0'\neq 0$ on $\partial\Disk$. Since $0$ is an
		interior point of $g_0(\Disk)$, $g_0$ has no boundary zeros. Thus
		$f_0(w)=p+\frac1{g_0(1/w)}$ is smooth up to the unit circle and
		$f_0'\neq 0$ on $\partial\Disk$.
		Together with
		$f_0'(w)\to a$ as $|w|\to\infty$, this gives constants $m,M>0$
		such that
		\[
		m\leq |f_0'(w)|\leq M,\qquad \forall |w|\geq1.
		\]
		Write $x_i=f_0(e^{\mathbf i\theta_i^e})$, where the superscript \(e\) in \(\theta_i^e\) stands for “exterior” but does not denote exponentiation. Since $f_0$ maps $\partial\Disk$ homeomorphically onto $\partial V$, the uniform separation
		of the $x_i$ in Lemma~\ref{lem:degree} implies uniform separation of
		the exterior angles $\theta_i^e$. Thus, we may fix $b>0$ such that
		\[
		2b<\min_{\overline{\mathcal P}}\min_{i<j}
		d_{\theta_i^e,\theta_j^e}.
		\]
		Choose a thin convex rectangle $Q_0\subset(-b,b)\times(0,1)$
		with smoothly rounded corners, straight vertical sides and
		$[-b/2,b/2]\times\{0\}$ in its bottom edge. Set
		\[
		Q_h=Q_0+\bigl(\{0\}\times[0,h]\bigr)
		=\bigcup_{0\leq r\leq h}\bigl(Q_0+(0,r)\bigr),\quad h\geq 0.
		\]
		Thus $Q_h$ is obtained by lengthening the vertical sides by $h$
		and translating the top of $Q_0$ upward by $h$, leaving the bottom
		unchanged. Define
		\[
		\Phi_i(s,t):=f_0\!\left(e^{t+\mathbf i(\theta_i^e+s)}\right),
		\qquad V_i(h):=\Phi_i(Q_h).
		\]
		The map $e^{t+\mathbf i(\theta_i^e+s)}$ sends $(s,t)$ to a point of radius $e^t$ and
		angle $\theta_i^e+s$. Thus increasing $h$ extends the image of $Q_h$ under $e^{t+\mathbf i(\theta_i^e+s)}$ radially
		within the same angular sector. Since $b<\pi$, each $\Phi_i$ is
		injective on the strip $|s|\leq b$, $t\geq0$, and $V_i(h)$ is a
		smooth Jordan domain exterior to $V$. The three sectors have
		pairwise disjoint closures. Then by injectivity of $f_0$, the three domains $V_i(h_i)$ have
		pairwise disjoint closures, even if their heights differ.
		
		Since $\Phi_i(0,0)=x_i$ and the bottom edge is fixed, we have
		\[
		\partial V_i(h)\cap\partial V
		\supset\{\Phi_i(s,0):|s|\leq b/2\}.
		\]
		Since $|\partial_s\Phi_i(s,0)|
		=|f_0'(e^{\mathbf i(\theta_i^e+s)})|\geq m$, 
		the latter arc contains an arclength interval of uniform radius $r_0:=mb/2$ about $x_i$.

		\usetikzlibrary{decorations.pathreplacing}
		
		\begin{figure}[H]
			\centering
			\normalfont
			\noindent\makebox[\linewidth][c]{%
				\begin{tikzpicture}[font=\small,line cap=round,line join=round,>=stealth]
					\definecolor{mapink}{HTML}{242D35}
					\definecolor{maparc}{HTML}{006965}
					\definecolor{mapcore}{HTML}{E5F1EF}
					\definecolor{maproom}{HTML}{FAE9D5}
					\definecolor{mapbase}{HTML}{EDC596}
					\definecolor{wholeink}{HTML}{285878}
					
					\tikzset{
						outer/.style={draw=wholeink,line width=.9pt},
						common/.style={draw=maparc,line width=1.8pt},
						aux/.style={draw=mapink!45,line width=.4pt},
						whole/.style={draw=wholeink,line width=.75pt,decorate,
							decoration={brace,amplitude=4pt}},
						level/.style={draw=mapink!80,line width=.45pt},
						level label/.style={anchor=east,font=\scriptsize,text=mapink,
							fill=white,inner sep=.6pt}
					}
					
					\def\mapsegment#1#2{%
						plot[domain=0:1,variable=\u,samples=16]
						({\mapX{#1}{#2}},{\mapY{#1}{#2}})}
					\def\mapline#1#2{%
						-- plot[domain=0:1,variable=\u,samples=16]
						({\mapX{#1}{#2}},{\mapY{#1}{#2}})}
					
					\def\mapoutline#1{%
						\mapsegment{-.54+1.08*\u}{0}
						\mapline{.54+.08*sin(90*\u)}{.08-.08*cos(90*\u)}
						\mapline{.62}{.08+(#1-.16)*\u}
						\mapline{.54+.08*cos(90*\u)}{#1-.08+.08*sin(90*\u)}
						\mapline{.54-1.08*\u}{#1}
						\mapline{-.54-.08*sin(90*\u)}{#1-.08+.08*cos(90*\u)}
						\mapline{-.62}{#1-.08-(#1-.16)*\u}
						\mapline{-.54-.08*cos(90*\u)}{.08-.08*sin(90*\u)}
						-- cycle}
					
					\def\mapchamber{%
						\path[fill=maproom] \mapoutline{.70};
						\path[fill=mapbase] \mapoutline{.26};
						\draw[draw=mapink!60,line width=.42pt] \mapoutline{.26};
						\draw[outer] \mapoutline{.70};
						\draw[common] \mapsegment{-.40+.80*\u}{0};}
					
					\begin{scope}[x=2.18cm,y=2.88cm]
						\def\mapX#1#2{(#1)}
						\def\mapY#1#2{(#2)}
						
						\draw[aux,->] (-.93,0)--(.98,0)
						node[right,text=mapink] {$s$};
						\draw[aux,->] (-.90,.42)--(-.90,.79)
						node[above,text=mapink] {$t$};
						\draw[aux,densely dotted] (-.80,-.025)--(-.80,.84);
						\draw[aux,densely dotted] ( .80,-.025)--( .80,.84);
						
						\begin{scope}[local bounding box=wholeQ]
							\mapchamber
						\end{scope}
						\node at (0,.13) {$Q_0$};
						
						\draw[level] (-.57,.09)--(-.66,.09)--(-.72,.055)
						node[level label] {$t_-$};
						\draw[level] (-.57,.17)--(-.66,.17)--(-.72,.225)
						node[level label] {$t_+$};
						
						\draw[aux] (.54,.26)--(.76,.26) (.54,.70)--(.76,.70);
						\draw[<->,draw=mapink!80,line width=.44pt]
						(.715,.26)--(.715,.70)
						node[midway,fill=white,inner sep=.7pt] {$h$};
						
						\fill[maparc] (0,0) circle[radius=1.55pt];
						\foreach \p/\lab in {-.40/{-b/2},0/{0},.40/{b/2}}{
							\draw[aux] (\p,-.012)--(\p,-.040);
							\node[below,inner sep=1pt] at (\p,-.047) {$\lab$};
						}
						\node[below,inner sep=1pt] at (-.80,-.047) {$-b$};
						\node[below,inner sep=1pt] at ( .80,-.047) {$b$};
					\end{scope}
					
					\draw[whole]
					([xshift=-24pt]wholeQ.south west) --
					([xshift=-24pt]wholeQ.north west)
					node[midway,left=7pt,text=wholeink] {$Q_h$};
					
					\draw[->,draw=mapink,line width=.68pt]
					(2.08,1.00)--(3.76,1.00)
					node[midway,above=2pt] {$\Phi_i$};
					
					\begin{scope}[shift={(5.84,-1.02)},x=1.48cm,y=1.48cm]
						\def\mapX#1#2{-(exp(#2)+.2*exp(-(#2)))*sin(deg(#1))}
						\def\mapY#1#2{ (exp(#2)-.2*exp(-(#2)))*cos(deg(#1))}
						
						\path[fill=mapcore]
						\mapsegment{-1.24+2.48*\u}{0} -- cycle;
						\draw[draw=mapink,line width=.65pt]
						\mapsegment{-1.24+2.48*\u}{0};
						
						\begin{scope}[local bounding box=wholeVi]
							\mapchamber
						\end{scope}
						
						\node at (0,.95) {$\Phi_i(Q_0)$};
						\node at (.60,.51) {$V$};
						\node[anchor=east,inner sep=1pt]
						at (-1.065,.38) {$\partial V$};
						
						\fill[maparc] (0,.80) circle[radius=1.65pt];
						\node[below,inner sep=2.7pt] at (0,.80) {$x_i$};
					\end{scope}
					
					\draw[whole]
					([xshift=6pt]wholeVi.north east) --
					([xshift=6pt]wholeVi.south east)
					node[midway,right=7pt,text=wholeink] {$V_i(h)$};
					
					\node[font=\footnotesize] at (0,-.89)
					{(a) Parameter domain};
					\node[font=\footnotesize] at (5.84,-.89)
					{(b) Image under $\Phi_i$};
					
					\pgfresetboundingbox
					\path[use as bounding box]
					(-3.12,-1.10) rectangle (8.96,2.68);
				\end{tikzpicture}%
			}\par
			\caption{}
			\label{fig:exterior-chamber-map}
		\end{figure}

		\smallskip
		\noindent{\bf Step 2. Range of the first eigenvalue.}
		The absolute Jacobian of $\Phi_i$ is
		\[
		J_i(s,t):=|\det D\Phi_i(s,t)|
		=e^{2t}\left|f_0'\!\left(e^{t+\mathbf i(\theta_i^e+s)}\right)
		\right|^2\in [m^2e^{2t}, M^2e^{2t}],\quad t\ge 0.
		\]
		Since $0<t<1$ on $Q_0$, we have $|V_i(0)|\leq M^2e^2|Q_0|$.
		By the Faber--Krahn inequality, we can choose $Q_0$ thin
		enough that $\lambda_1(V_i(0))>\beta+1$ for all $i$.
		
		To obtain an upper bound for large $h$, we use
		$Q_0+(0,h)=\{(s,t+h): (s,t)\in Q_0\}\subset Q_h$. Let $\varphi_{Q_0}$ be the $L^2$-normalized
		first Dirichlet eigenfunction of $Q_0$. Define $u_h\in H_0^1(V_i(h))$ by
		\[
		u_h\bigl(\Phi_i(s,t+h)\bigr)=\varphi_{Q_0}(s,t),
		\qquad (s,t)\in Q_0,
		\]
		and extend it by zero outside $\Phi_i(Q_0+(0,h))$. Writing $z=s+\mathbf i t$, we have
		$\Phi_i(s,t)=f_0(e^{\mathbf i(\theta_i^e+\bar z)})$.
		Thus $\Phi_i$ is anti-conformal and preserves the Dirichlet energy. Hence
		\[
		\begin{aligned}
			\int_{V_i(h)}|\nabla u_h|^2\,dA
			&=\int_{Q_0}|\nabla\varphi_{Q_0}|^2\,ds\,dt
			=\lambda_1(Q_0),\\
			\int_{V_i(h)}u_h^2\,dA
			&=\int_{Q_0}\varphi_{Q_0}^2(s,t)J_i(s,t+h)\,ds\,dt
			\geq m^2e^{2h}.
		\end{aligned}
		\]
		Then the Rayleigh principle gives
		\[
		\lambda_1(V_i(h))
		\leq \frac{\lambda_1(Q_0)}{m^2}e^{-2h}
		\rightarrow0
		\qquad\text{as }h\to+\infty.
		\]

		\smallskip
		\noindent{\bf Step 3. Continuous dependence and choice of the heights.} Now we prove the continuity of $\lambda_1(V_i(h))$ with respect
		to $h$ by constructing a diffeomorphism between $Q_0$ and $Q_h$
		for every $h\ge0$.
		Choose $0<t_-<t_+$ so that both sides of $Q_0$ are vertical throughout
		the band $t_-\leq t\leq t_+$. Let $\chi\in C^\infty(\mathbb R)$
		be nondecreasing, with $\chi=0$ on $(-\infty,t_-]$ and $\chi=1$
		on $[t_+,+\infty)$. Set
		\[
		T_h(s,t):=(s,t+h\chi(t)),\qquad a_h(t):=1+h\chi'(t)\geq1.
		\]
		On each vertical section of $Q_0$, the second coordinate
		of $T_h$ is strictly increasing, fixes the lower endpoint and
		raises the upper endpoint by $h$. Thus $T_h: Q_0\to Q_h$ is a diffeomorphism. For every fixed $k$, the maps
		$\Phi_i\circ T_h:Q_0\to V_i(h)$ depend continuously on
		$(\theta_i^e,h)$ in $C^k(\overline{Q_0})$.
		
		Set $v=u\circ\Phi_i\circ T_h$. Since
		$DT_h=\operatorname{diag}(1,a_h)$ and $\Phi_i$ preserves the
		Dirichlet energy, the Rayleigh quotient becomes
		\[
		\frac{\int_{V_i(h)}|\nabla u|^2\,dA}
		{\int_{V_i(h)}u^2\,dA}
		=
		\frac{\int_{Q_0}
			\bigl(a_h|v_s|^2+a_h^{-1}|v_t|^2\bigr)\,ds\,dt}
		{\int_{Q_0}v^2(J_i\circ T_h)a_h\,ds\,dt}.
		\]
		On bounded intervals of $h$, the coefficients on the right vary
		continuously in the uniform norm and are bounded away from zero.
		The min--max principle therefore gives continuity of the Dirichlet
		eigenvalues in $(\theta_i^e,h)$. Moreover, $V_i(h)$ increases
		strictly with $h$, so $\lambda_1(V_i(h))$ is strictly decreasing
		by strict domain monotonicity.
		
		Fix $0<\tau_0<\min\{1,\alpha/2\}$. By Step~2, we can choose $H>0$
		independently of the marked points so that, for $|y_i|\leq\tau_0$,
		\[
		\lambda_1(V_i(H))<\alpha-\tau_0
		\leq\mu+y_i\leq\beta+\tau_0<\lambda_1(V_i(0)).
		\]
		Thus there is a unique $\widetilde h_i\in(0,H)$ such that
		$\lambda_1(V_i(\widetilde h_i))=\mu+y_i$.
		The uniqueness of $\widetilde h_i\in(0,H)$ and the continuity of $\lambda_1(V_i(h))$ in $(\theta_i^e,h)$ give continuous dependence of $\widetilde h_i$ on
		$(\theta_i^e,\mu+y_i)$. Setting $V_i:=V_i(\widetilde h_i)$,
		we obtain the claimed local $C^k$ identifications from
		$\Phi_i\circ T_{\widetilde h_i}$.
		
		\smallskip
		\noindent{\bf Step 4. A uniform spectral gap.}
		Since each $V_i$ is connected, its first eigenvalue is simple.
		By continuity and compactness,
		\[
		2c_0:=
		\min_{\substack{(l_1,l_2,\mu)\in\overline{\mathcal P}\\
				\mathbf y\in[-\tau_0,\tau_0]^3,\ 1\leq i\leq3}}
		\bigl(\lambda_2(V_i)-\lambda_1(V_i)\bigr)>0.
		\]
		Taking $\tau=\min\{\tau_0,c_0\}$, we obtain that for $|y_i|\leq \tau$,
		\[
		\lambda_2(V_i)-\mu
		=\lambda_2(V_i)-\lambda_1(V_i)+y_i
		\geq 2c_0-\tau\geq c_0,
		\]
		which proves \eqref{eq:chambers}. The proof is complete.
	\end{proof}

	For $0<\varepsilon<r_0$, let $I_i$ be the open arclength interval
	of radius $\varepsilon$ centered at $x_i$, and set
	\begin{equation}\label{eq:joined}
		\Om_0=V\cup\bigcup_{i=1}^3V_i,\qquad
		\Om_\varepsilon=\Om_0\cup\bigcup_{i=1}^3I_i.
	\end{equation}
	Then $\Om_\varepsilon$ is connected although $\Om_0$ is not connected.
	
	\begin{figure}[H]
		\centering
		\begin{tikzpicture}[
			x=1.04cm,y=1.04cm,font=\scriptsize,line cap=round,line join=round,
			wall/.style={draw=black!90,line width=.74pt,solid},
			window/.style={draw=windowink,line width=1.1pt,
				dash pattern=on 2.6pt off 2.2pt},
			tip/.style={draw=black!88,fill=white,line width=.55pt},
			guide/.style={draw=black!49,line width=.44pt,densely dotted},
			leader/.style={draw=black!65,line width=.42pt}]
			\definecolor{windowink}{HTML}{006B66}
			\definecolor{corefill}{HTML}{E6F1EF}
			\definecolor{roomfill}{HTML}{FAE8D3}
			\definecolor{tubefill}{HTML}{B5DAD3}
			
			\def\windowtube#1{%
				\fill[tubefill]
				plot[domain=-18:18,samples=45,variable=\u]
				({90-\u}:{#1*(1+pi/20*(1-(\u/18)^2))})
				-- plot[domain=18:-18,samples=45,variable=\u]
				({90-\u}:{#1*(1-pi/20*(1-(\u/18)^2))}) -- cycle;}
			\def\roomedge{(-35:1.4)
				.. controls +(235:.18) and +(180:.28) .. (1.56,-1.03)
				.. controls +(0:.49) and +(270:.55) .. (\reach,0)
				.. controls +(90:.55) and +(0:.49) .. (1.56,1.03)
				.. controls +(180:.28) and +(125:.18) .. (35:1.4)}
			
			\fill[corefill] (0,0) circle[radius=1.4];
			\foreach \ang/\reach in {90/2.54,210/2.38,315/2.50}{
				\begin{scope}[rotate=\ang]
					\fill[roomfill] \roomedge arc (35:-35:1.4) -- cycle;
					\draw[wall] \roomedge;
			\end{scope}}
			\windowtube{1.4}
			\foreach \start/\finish in {108/192,228/297,333/432}
			\draw[wall] (\start:1.4) arc (\start:\finish:1.4);
			\foreach \ang in {90,210,315}{
				\begin{scope}[rotate=\ang]
					\draw[window] (-18:1.4) arc (-18:18:1.4);
					\foreach \a in {-18,18}
					\draw[tip] (\a:1.4) circle[radius=1.15pt];
			\end{scope}}
			\fill[windowink] (90:1.4) circle[radius=.9pt];
			\node at (0,0) {$V$};
			\foreach \ang/\i/\r in {90/1/2.15,210/2/1.95,315/3/2.04}
			\node at (\ang:\r) {$V_{\i}$};
			\foreach \ang/\i/\r in {90/1/1.15,210/2/1.08,315/3/1.08}
			\node[text=windowink] at (\ang:\r) {$I_{\i}$};
			
			\coordinate (sourceSW) at (-.70,{1.4-1.25/3});
			\coordinate (sourceNE) at ( .70,{1.4+1.25/3});
			\coordinate (zoomSW) at (3.15,-1.10);
			\coordinate (zoomNW) at (3.15,1.40);
			\draw[guide] (sourceSW) rectangle (sourceNE);
			\draw[guide] (sourceNE) -- (zoomNW);
			\draw[guide] (sourceNE |- sourceSW) -- (zoomSW);
			
			\begin{scope}[shift={(5.25,.15)}]
				\begin{scope}
					\clip (-2.10,-1.25) rectangle (2.10,1.25);
					\fill[roomfill] (-2.10,-1.25) rectangle (2.10,1.25);
					\begin{scope}[shift={(0,-4.2)}]
						\fill[corefill] (0,0) circle[radius=4.2];
						\windowtube{4.2}
						\draw[wall] (44:4.2) arc (44:72:4.2);
						\draw[wall] (108:4.2) arc (108:136:4.2);
						\draw[window] (72:4.2) arc (72:108:4.2);
						\foreach \a in {72,108}
						\draw[tip] (\a:4.2) circle[radius=1.7pt];
						\fill[windowink] (90:4.2) circle[radius=1.25pt];
					\end{scope}
					\draw[->,draw=black!78,line width=.52pt]
					(-.39,-.28) -- (-.44,.23);
					\node at (1.60,.91) {$V_1$};
					\node at (-1.67,-.93) {$V$};
					\node at (.60,.30) {$N_1$};
					\node[below=2pt,inner sep=.7pt] at (0,0) {$x_1$};
					\draw[draw=windowink,line width=.42pt]
					(-1.06,.49) -- (-.93,.32) -- (-.91,-.10);
					\node[anchor=south east,text=windowink,inner sep=.65pt]
					at (-1.06,.49) {$I_1$};
					\draw[leader] (1.16,-.81) -- (1.57,-.74) -- (1.77,-.39);
					\node[anchor=east,inner sep=1pt]
					at (1.16,-.81) {Dirichlet slit};
				\end{scope}
				\draw[draw=black!39,line width=.42pt]
				(-2.10,-1.25) rectangle (2.10,1.25);
			\end{scope}
			
			\node at (0,-2.25) {(a) $\Om_\varepsilon$};
			\node at (5.25,-2.25) {(b) Enlargement of $I_1$};
		\end{tikzpicture}
		\caption{}
		\label{fig:windows}
	\end{figure}

	\begin{lemma}\label{lem:closed-open-windows}
		If $\mathbf y=0$, then
		\begin{align}\label{eq:closed-window-spectrum}
			\lambda_1(\Om_0)=\lambda_1(V)
			<\lambda_2(\Om_0)=\lambda_3(\Om_0)
			=\lambda_4(\Om_0)=\mu<\lambda_5(\Om_0).
		\end{align}
		The $\mu$-eigenspace is spanned by the first eigenfunctions of
		$V_1,V_2,V_3$, extended by zero to $\Om_0$. Furthermore, 
		there exists $\varepsilon_0\in(0,r_0)$, independent of the
		parameters, such that $\Om_\varepsilon$ is a bounded simply
		connected domain for every $0<\varepsilon<\varepsilon_0$ and
		every $\mathbf y\in[-\tau,\tau]^3$.
	\end{lemma}
	
	\begin{proof}
		The Dirichlet Laplacian on $\Om_0$ is the direct sum
		\[
		H_{\Om_0}=H_V\oplus H_{V_1}\oplus H_{V_2}\oplus H_{V_3}.
		\]
		When $\mathbf y=0$, we have
		\[
		\lambda_1(V)<\mu<\lambda_2(V),\qquad
		\lambda_1(V_i)=\mu<\lambda_2(V_i),\quad i=1,2,3.
		\]
		Thus $V$ contributes the unique eigenvalue below $\mu$, and each
		$V_i$ contributes one eigenfunction at $\mu$. This proves  \eqref{eq:closed-window-spectrum}.
		
		Use arclength and signed normal coordinates $(s,t)$ centered at
		$x_i$, with $t>0$ on the $V_i$ side, and set
		\begin{align}\label{Sec 5 N epsilon}
			N_i=\left\{\,|s|<\varepsilon,\quad
			|t|<\frac{\varepsilon^2-s^2}{2\varepsilon}\,\right\}.
		\end{align}
		By the uniform common arcs, the $C^1$ continuity of the domains,
		and compactness of the parameter set, we may choose
		$\varepsilon_0>0$ uniformly so that the $N_i$ are pairwise
		disjoint, meet no $V_j$ with $j\ne i$, and satisfy
		\[
		I_i=N_i\cap\{t=0\},\qquad
		N_i\cap V=N_i\cap\{t<0\},\qquad
		N_i\cap V_i=N_i\cap\{t>0\}.
		\]
		In particular, $N_i\subset\Om_\varepsilon$, so each point of
		$I_i$ is interior to $\Om_\varepsilon$. The opening $I_1$
		and its neighborhood $N_1$ are shown in Figure~\ref{fig:windows}(b).
		Since
		\[
		\Om_\varepsilon
		=V\cup\bigcup_{i=1}^3(V_i\cup N_i),
		\]
		and $N_i$ is simply connected with $N_i\cap V_i$ connected,
		each $V_i\cup N_i$ is simply connected by the van Kampen theorem.
		Moreover,
		\[
		V\cap(V_i\cup N_i)=V\cap N_i=N_i\cap\{t<0\}
		\]
		is nonempty and simply connected, and $V_i\cup N_i$ are
		pairwise disjoint. Thus, successive applications of the van Kampen
		theorem show that $\Om_\varepsilon$ is simply
		connected.
	\end{proof}

	\subsection{The quadratic form and its finite-dimensional reduction}
	
	We now open the intervals $I_i$ to connect $V$ with $V_1,V_2,V_3$
	and study the eigenvalues $\lambda_j(\Om_\varepsilon)$ of the resulting domain $\Om_\varepsilon$, aiming to
	establish the same spectral property as in \eqref{eq:closed-window-spectrum}.
	For sufficiently small $\varepsilon$, we shall construct a
	symmetric matrix $\mathcal M$ acting on the three ground-state
	coefficients such that
	\[
	\mathcal M=0
	\quad\Longleftrightarrow\quad
	\lambda_1(\Om_\varepsilon)<\mu
	=\lambda_2(\Om_\varepsilon)=\lambda_3(\Om_\varepsilon)=\lambda_4(\Om_\varepsilon)
	<\lambda_5(\Om_\varepsilon) .
	\]
	The reduction has two steps. We first express the shifted Dirichlet
	form in terms of the three coefficients \(t_i\) and the common
	traces \(g_i\) on the openings $I_i$. We then eliminate \(g=(g_1,g_2,g_3)\)
	by completing the square.
	
	\textbf{Traces on the openings.}
	For a bounded plane domain \(\mathcal V\), write
	\begin{align}\label{Sec 5 Def Q}
		\mathcal Q_{\mathcal V,\mu}(u,v)
		=\int_{\mathcal V}(\nabla u\cdot\nabla v-\mu uv)\,dA,
		\qquad
		\mathcal Q_{\mathcal V,\mu}[u]=\mathcal Q_{\mathcal V,\mu}(u,u).
	\end{align}
	Using the arclength coordinate $\sigma$ centered at $x_i$,
	we identify $I_i$ with the interval
	$(-\varepsilon,\varepsilon)\subset\R$ and extend each trace
	by zero outside $I_i$. Define
	\[
	\mathcal X_i
	=\left\{
	g\in H^{1/2}(\R):
	\operatorname{supp}g\subset\overline{I_i}
	\right\},\quad  \|g\|_{\mathcal X_i}^2
	=\int_{\R}|\zeta|\,|\widehat g(\zeta)|^2\,d\zeta, 
	\]
	where the Fourier transform is unitary. Set
	\[
	\begin{aligned}
		\mathcal X&=\bigoplus_{i=1}^3\mathcal X_i,
	\end{aligned}
	\]
	with
	\[
	\|g\|_{\mathcal X}^2=\sum_{i=1}^3\|g_i\|_{\mathcal X_i}^2,
	\qquad g=(g_1,g_2,g_3)\in \mathcal X.
	\]
	
	The Poincar\'e and H\"older inequalities give
	\begin{equation}\label{eq:window-norms}
		\|g\|_{L^2(I_i)}\le C\sqrt{\varepsilon}\,\|g\|_{\mathcal X_i},
		\qquad
		\|g\|_{L^1(I_i)}\le C\varepsilon\|g\|_{\mathcal X_i}.
	\end{equation}
	Indeed, since \(g=0\) on \((3\varepsilon,4\varepsilon)\), the
	double-integral formula for the \(H^{1/2}\) seminorm
	\[
	\|g\|_{\mathcal X_i}^2
	=\frac1{2\pi}
	\int_{\mathbb R}\int_{\mathbb R}
	\frac{|g(s)-g(t)|^2}{|s-t|^2}\,ds\,dt
	\]
	gives
	\[
	\|g\|_{\mathcal X_i}^2
	\ge c\int_{I_i}\int_{3\varepsilon}^{4\varepsilon}
	\frac{|g(\sigma)|^2}{|\sigma-s|^2}\,ds\,d\sigma
	\ge \frac{c}{\varepsilon}\|g\|_{L^2(I_i)}^2,
	\]
	and then the
	Cauchy--Schwarz inequality gives the \(L^1\) bound.

	We claim that
	$\|\cdot\|_{\mathcal X_i}$ and $\|\cdot\|_{H^{1/2}(\R)}$
	are uniformly equivalent on $\mathcal X_i$.
	Indeed, for $g\in\mathcal X_i$, Plancherel's theorem gives
	\[
	\begin{aligned}
		\|g\|_{\mathcal X_i}^2
		&\leq \|g\|_{H^{1/2}(\R)}^2
		=\int_{\R}(1+|\zeta|^2)^{1/2}
		|\widehat g(\zeta)|^2\,d\zeta\\
		&\leq \int_{\R}(1+|\zeta|)|\widehat g(\zeta)|^2\,d\zeta
		=\|g\|_{L^2(\R)}^2+\|g\|_{\mathcal X_i}^2.
	\end{aligned}
	\]
	Since $g$ vanishes outside $\overline{I_i}$, it follows from \eqref{eq:window-norms} that
	\[
	\|g\|_{L^2(\R)}^2=\|g\|_{L^2(I_i)}^2
	\leq C^2\varepsilon\|g\|_{\mathcal X_i}^2,
	\] Hence, for
	$0<\varepsilon<\varepsilon_0$,
	\begin{equation}\label{eq:sec5-008}
		\|g\|_{\mathcal X_i}
		\leq \|g\|_{H^{1/2}(\R)}
		\leq (1+C^2\varepsilon)^{1/2}\|g\|_{\mathcal X_i}
		\leq (1+C^2\varepsilon_0)^{1/2}\|g\|_{\mathcal X_i}.
	\end{equation}
	The support condition is preserved under $L^2(\R)$ convergence,
	so $\mathcal X_i$ is a closed subspace of $H^{1/2}(\R)$.
	It follows that $\mathcal X_i$ is also a Hilbert space with
	the norm $\|\cdot\|_{\mathcal X_i}$.

	\noindent\textbf{Matching traces across the openings $I_i$.} We now analyze the structure of $H^1_0(\Om_{\varepsilon})$ by gluing functions in $H^1(V)$ and $\bigoplus_{i=1}^3H^1(V_i)$.
Define
    \begin{align*}H_{\oplus}:=\bigg\{&(u_V,u_1,u_2,u_3)\in H^1(V)\oplus\bigoplus_{i=1}^3 H^1(V_i):\\ &\; \text{there exists \(g=(g_1,g_2,g_3)\in\mathcal X\)}
    \;\text{such that \eqref{eq:matching-traces} holds}\bigg\},\end{align*}
	where 
	\begin{equation}\label{eq:matching-traces}
			\operatorname{Tr}_{\partial V}u_V=\sum_{i=1}^3 g_i,
			\qquad
			\operatorname{Tr}_{\partial V_i}u_i=g_i,
			\quad i=1,2,3,
		\end{equation}
		and \(g_i\) is considered the common trace on $\partial V$ and $\partial V_i$ after extension by zero
		on both \(\partial V\setminus I_i\) and
		\(\partial V_i\setminus I_i\).

	\begin{lemma}\label{lem:matching-traces}
	Restriction to \(V,V_1,V_2,V_3\) defines an isometric isomorphism from \(H_0^1(\Om_\varepsilon)\) onto \(H_{\oplus}\), where \(H_0^1(\Om_\varepsilon)\) and the space \(H_{\oplus}\) of tuples are both equipped with the \(H^1\) norm.
\end{lemma}
	
	\begin{proof}
		Let $\mathcal R$ denote the restriction map
		\[
		\mathcal R u=(u|_V,u|_{V_1},u|_{V_2},u|_{V_3}).
		\]
		Since the openings have zero planar measure, every
		$u\in H_0^1(\Om_\varepsilon)$ satisfies
		\[
		\|u\|_{H^1(\Om_\varepsilon)}^2
		=\|u|_V\|_{H^1(V)}^2
		+\sum_{i=1}^3\|u|_{V_i}\|_{H^1(V_i)}^2.
		\]
		Thus $\mathcal R$ is an isometry into the product space.
		Its range is closed because $H_0^1(\Om_\varepsilon)$ is complete.
		For $u\in C_c^\infty(\Om_\varepsilon)$, the restrictions to $V$
		and $V_i$ have the same trace on $I_i$, namely $u|_{I_i}$, which
		belongs to $C_c^\infty(I_i)\subset \mathcal X_i$. Thus $\mathcal Ru\in H_{\oplus}$.

		Now let $u\in H_0^1(\Om_\varepsilon)$. By density, choose
		$u_n\in C_c^\infty(\Om_\varepsilon)$ such that $u_n\to u$ in
		$H^1(\Om_\varepsilon)$. Since $\mathcal R$ is an isometry,
		$u_n|_{\mathcal V}\to u|_{\mathcal V}$ in $H^1(\mathcal V)$ for each
		$\mathcal V\in\{V,V_1,V_2,V_3\}$.
		Let $g_{i,n}=u_n|_{I_i}$, extended by zero outside $I_i$.
		For each $n$, the trace identities for smooth functions give
		\[
		\operatorname{Tr}_{\partial V}(u_n|_V)
		=\sum_{i=1}^3 g_{i,n},\qquad
		\operatorname{Tr}_{\partial V_i}(u_n|_{V_i})=g_{i,n}.
		\]
		By \eqref{eq:sec5-008}, the norms $\|\cdot\|_{H^{1/2}(\R)}$ and $\|\cdot\|_{\mathcal X_i}$ are equivalent on $\mathcal X_i$. Localization in a fixed arclength chart and the trace theorem on $V_i$ give
		\[
		\begin{aligned}
			\|g_{i,n}-g_{i,m}\|_{H^{1/2}(\R)}
			&\leq C\bigl\|\operatorname{Tr}_{\partial V_i}
			\bigl((u_n-u_m)|_{V_i}\bigr)\bigr\|_{H^{1/2}(\partial V_i)}\\
			&\leq C\|(u_n-u_m)|_{V_i}\|_{H^1(V_i)}
			\rightarrow 0
			\quad\text{as }n,m\to\infty.
		\end{aligned}
		\]
		Thus $g_{i,n}$ converges to some $g_i$ in $H^{1/2}(\R)$.
		By the Sobolev embedding, $g_{i,n}$ also converges to $g_i$ in $L^2(\R)$. Since each $g_{i,n}$ vanishes outside $I_i$, we have
		$\operatorname{supp}g_i\subseteq\overline{I_i}$, so $g_i\in\mathcal X_i$.
		By the same norm equivalence, the zero extensions of $g_{i,n}$
		converge to those of $g_i$ in both $H^{1/2}(\partial V)$ and
		$H^{1/2}(\partial V_i)$. By continuity of the trace
		operators on the four smooth domains, we obtain
		\eqref{eq:matching-traces}. Thus $\mathcal Ru\in H_{\oplus}$.

	Conversely, let $(u_V,u_1,u_2,u_3)\in H_{\oplus}$, so that \eqref{eq:matching-traces} holds with common traces $g_i\in\mathcal X_i$. We need to glue the four functions together to form $u\in H^1_0(\Om_\varepsilon)$. We first assume that $g_i\in C_c^\infty(I_i)$, and then pass to the limit to obtain the general case.
    
		\smallskip
		\noindent{\bf Step 1. Gluing when $g_i\in C_c^\infty(I_i)$.} Recall that $N_i$ is given by \eqref{Sec 5 N epsilon}; see also Figure~\ref{fig:windows}(b). It can be parameterized by arclength and signed normal coordinates $(s,t)$, in which the opening $I_i$ is given by $|s|<\varepsilon$ and $t=0$.
		Since $\operatorname{supp}g_i$ is a compact subset of
		$(-\varepsilon,\varepsilon)$, we may choose $\eta_i>0$ such that
		\[
		\operatorname{supp}g_i\times[-\eta_i,\eta_i]\subset N_i.
		\]
		Choose $\chi_i\in C_c^\infty(-\eta_i,\eta_i)$ equal to one near
		zero and set
		\[
		\widetilde g_i(s,t)=g_i(s)\chi_i(t).
		\]
		Extending by zero outside $N_i$, we obtain
		$\widetilde g_i\in C_c^\infty(\Om_\varepsilon)$ whose trace
		on $I_i$ from either side is $g_i$ because $\chi_i(0)=1$.
		Set
		\[
		w_V=u_V-\sum_{i=1}^3\widetilde g_i|_V,\qquad
		w_i=u_i-\widetilde g_i|_{V_i},\quad i=1,2,3.
		\]
		Since $t=0$ on $I_i$ and $\chi_i(0)=1$, the matching trace conditions \eqref{eq:matching-traces} give
		\[
		w_V\in H_0^1(V),\qquad w_i\in H_0^1(V_i),\quad i=1,2,3.
		\]
		Their zero extensions $\widetilde w_V$ and $\widetilde w_i$ to
		$\Om_\varepsilon$ belong to $H_0^1(\Om_\varepsilon)$. 
		Define
		\[
		u=\widetilde w_V+\sum_{i=1}^3\widetilde w_i
		+\sum_{i=1}^3\widetilde g_i
		\in H_0^1(\Om_\varepsilon).
		\]
		 Indeed,  $N_j\cap V_i=\varnothing$ for $j\neq i$, so  we can get
		
		\[
		u|_V=w_V+\sum_{i=1}^3\widetilde g_i|_V=u_V,\qquad
		u|_{V_i}=w_i+\widetilde g_i|_{V_i}=u_i.
		\]
		This completes the gluing for $g_i\in C_c^\infty(I_i)$.
		
		\smallskip
		\noindent{\bf Step 2. Approximation of general traces.}
		For $g_i\in\mathcal X_i$ and $0<r<1$, the function
		$g_{i,r}(s)=g_i(s/r)$ is supported in
		$[-r\varepsilon,r\varepsilon]$. By continuity of dilations in $H^{1/2}(\R)$, we have $g_{i,r}\to g_i$ as $r\uparrow 1$. Approximating $g_{i,r}$ then yields $\overline{C_c^\infty(I_i)}^{\,H^{1/2}(\R)}=\mathcal X_i$; in particular, we can choose
		\[
		g_i^{(n)}\in C_c^\infty(I_i),\qquad
		g_i^{(n)}\rightarrow g_i\quad\text{in }H^{1/2}(\R).
		\]
		
		For each $\mathcal V\in\{V,V_1,V_2,V_3\}$,
		let $E_{\mathcal V}:H^{1/2}(\partial \mathcal V)\to H^1(\mathcal V)$ be a bounded right inverse
		of the trace, so
		$\operatorname{Tr}_{\partial \mathcal V}(E_{\mathcal V} f)=f$. Set
		\[
		\begin{aligned}
			u_V^{(n)}
			&=u_V+E_V\!\left(\sum_{i=1}^3(g_i^{(n)}-g_i)\right),\\
			u_i^{(n)}
			&=u_i+E_{V_i}(g_i^{(n)}-g_i),\qquad i=1,2,3,
		\end{aligned}
		\]
		where each difference $g_i^{(n)}-g_i$ is extended by zero outside $I_i$ on the
		corresponding boundary. By construction,
		\[
		\operatorname{Tr}_{\partial V}u_V^{(n)}
		=\sum_{i=1}^3g_i^{(n)},\qquad
		\operatorname{Tr}_{\partial V_i}u_i^{(n)}=g_i^{(n)}.
		\]
		Since
		the zero-extended differences $g_i^{(n)}-g_i$ tend to zero in $H^{1/2}$ on the
		corresponding boundaries, the boundedness of the right inverses gives
		\[
		u_V^{(n)}\to u_V\quad\text{in }H^1(V),\qquad
		u_i^{(n)}\to u_i\quad\text{in }H^1(V_i).
		\]
		By Step~1, each $(u_V^{(n)}, u_1^{(n)}, u_2^{(n)}, u_3^{(n)})$ belongs to the range of
		$\mathcal R$. Since this range is closed in the product $H^1$
		norm, it also contains the limiting tuple $(u_V,u_1,u_2,u_3)$.
		This proves the converse and completes the proof.
	\end{proof}

	\noindent\textbf{Decomposition of \(u_V\) and \(u_i\).}
	For \(u\in H_0^1(\Om_\varepsilon)\), write \(u_V=u|_V\) and
	\(u_i=u|_{V_i}\). Let \(g_i\) be their common trace on \(I_i\),
	extended by zero on the rest of each boundary, and set
	\(g=(g_1,g_2,g_3)\).
	
	Let \(\psi_i\) be the positive \(L^2\)-normalized first eigenfunction
	of \(V_i\). Since \(\lambda_1(V_i)=\mu+y_i\), the operator
	\(H_{V_i}-\mu\) has kernel \(\operatorname{span}\{\psi_i\}\) when
	\(y_i=0\). We keep the ground-state coefficient as a
	separate variable and set
	\[
	t_i:=\langle u_i,\psi_i\rangle_{L^2(V_i)},\qquad
	Y_i:=\{w\in H_0^1(V_i) : \langle w,\psi_i\rangle_{L^2(V_i)}=0\}.
	\]
	On \(V\), the inequality
	\(\lambda_1(V)<\mu<\lambda_2(V)\), together with the Fredholm
	alternative, gives for each \(i\) a unique solution \(v_V(g_i)\in H^1(V)\) of
	\begin{equation}\label{Sec 5 v-V}
		(-\Delta-\mu)v_V(g_i)=0,\qquad
		\operatorname{Tr}_{\partial V}v_V(g_i)=g_i.
	\end{equation}
	Recall the functional $\mathcal Q_{V_i,\mu}[v]$ defined in \eqref{Sec 5 Def Q}.
	\begin{lemma}
		For each \(i\), the variational problem
		\begin{equation}\label{Sec 5 Variation 1}
			\inf\left\{
			\mathcal Q_{V_i,\mu}[v]:
			v\in H^1(V_i),\quad
			\langle v,\psi_i\rangle_{L^2(V_i)}=0,\quad
			\operatorname{Tr}_{\partial V_i}v=g_i
			\right\}
		\end{equation}
		has a unique minimizer \(v_i(g_i)\). With these liftings, \(u\)
		has the unique decomposition
		\[
		\begin{aligned}
			u_V &= \sum_{i=1}^3 v_V(g_i)+w_V,             & w_V &\in H_0^1(V),\\
			u_i &= v_i(g_i)+t_i\psi_i+w_i, & w_i &\in Y_i.
		\end{aligned}
		\]
	\end{lemma}
	
	\begin{proof}
		Let \(\mathscr P_{V_i}g_i\) be the harmonic lifting of \(g_i\)
		and set
		\[
		h:=\mathscr P_{V_i}g_i
		-\langle\mathscr P_{V_i}g_i,\psi_i\rangle_{L^2(V_i)}\psi_i.
		\]
		Since \(\psi_i\) has zero trace, \(h\) still has trace \(g_i\),
		and \(h\perp\psi_i\). Thus the admissible set in
		\eqref{Sec 5 Variation 1} is the nonempty affine space \(h+Y_i\).
		For \(w\in Y_i\), the variational characterization of
		\(\lambda_2(V_i)\) gives
		\[
		\mathcal Q_{V_i,\mu}[w]
		\geq
		\left(1-\frac{\mu}{\lambda_2(V_i)}\right)
		\|\nabla w\|_{L^2(V_i)}^2.
		\]
		Since \(\mu<\lambda_2(V_i)\), the form $\mathcal Q_{V_i,\mu}$ is coercive on \(Y_i\).
		Hence the minimizer $v_i(g_i)$ of \eqref{Sec 5 Variation 1} exists  and is unique, and its Euler--Lagrange
		equation is
		\begin{align}\label{Sec 5 E-L}
			\mathcal Q_{V_i,\mu}(v_i(g_i),w)=0
			\qquad\text{for every }w\in Y_i.
		\end{align}
		
		Since \(\sum_{i=1}^3 v_V(g_i)\) and \(v_i(g_i)\) have the same
		boundary traces as \(u_V\) and \(u_i\), respectively, we have
		\[
		u_V-\sum_{i=1}^3 v_V(g_i)\in H_0^1(V),\qquad
		u_i-v_i(g_i)\in H_0^1(V_i).
		\]
		Moreover, \(v_i(g_i)\perp\psi_i\), so
		\[
		\langle u_i-v_i(g_i),\psi_i\rangle_{L^2(V_i)}
		=\langle u_i,\psi_i\rangle_{L^2(V_i)}=t_i.
		\]
		Since \(\|\psi_i\|_{L^2(V_i)}=1\), it follows that
		\[
		w_V:=u_V-\sum_{i=1}^3 v_V(g_i)\in H_0^1(V),\qquad
		w_i:=u_i-v_i(g_i)-t_i\psi_i\in Y_i.
		\]
		This gives the desired decomposition. 
        
        To prove uniqueness, note that the traces of \(u\) determine \(g\), and hence also the liftings \(v_V(g_i), v_i(g_i)\). Multiplying both sides by \(\psi_i\) and integrating then determines \(t_i\), so the remainders \(w_i\) are also uniquely determined.
	\end{proof}
	
	To prove the following lemma, we introduce some new notation. First, we define \(\mathcal L:\mathcal X\to\R^3\) by
\begin{equation}\label{eq:sec5-021}
	(\mathcal Lg)_i=\mathcal L_i(g_i)
	:=\int_{I_i}(\partial_\nu\psi_i)g_i\,d\sigma,
\end{equation}
where \(\nu\) is the outward normal to \(V_i\). For \(g,\tilde g\in\mathcal X\), we also define the symmetric operator \(\mathcal B:\mathcal X\to\mathcal X^*\) by 
	\begin{equation}\label{eq:sec5-009}
		\langle\mathcal Bg,\tilde g\rangle
		:=\sum_{i,j=1}^3\mathcal Q_{V,\mu}
		\bigl(v_V(g_j),v_V(\tilde g_i)\bigr)
		+\sum_{i=1}^3\mathcal Q_{V_i,\mu}
		\bigl(v_i(g_i),v_i(\tilde g_i)\bigr).
	\end{equation}
	
	\begin{lemma}\label{lemm5-8}
		Fix the geometry, \(\mu\), and \(\varepsilon>0\) as above.
		The coordinate map
		\[
		\begin{aligned}
			T_\varepsilon\colon H_0^1(\Om_\varepsilon)
			&\longrightarrow H_0^1(V)\times\prod_{i=1}^3 Y_i\times\R^3\times\mathcal X,\\
			u &\longmapsto \bigl(w_V,(w_i)_{i=1}^3,t,g\bigr)
		\end{aligned}
		\]
		is a bounded linear bijection with bounded inverse, where $t=(t_1,t_2,t_3)^T$. The target carries
		the product norm, with the \(H^1(V_i)\) norm on each \(Y_i\).
		In these coordinates,
		\begin{align}\label{eq:form}
			\mathcal Q_{\Om_\varepsilon,\mu}[u]
			=\mathcal Q_{V,\mu}[w_V]
			+\sum_{i=1}^3\mathcal Q_{V_i,\mu}[w_i]+\mathfrak q(t,g),
		\end{align}
		where
		\begin{align}\label{eq:form-1}
			\mathfrak q(t,g)
			=\sum_{i=1}^3y_it_i^2+2t^T\mathcal Lg
			+\langle\mathcal Bg,g\rangle.
		\end{align}
		For \(i\ne j\), the blocks of \(\mathcal B\) satisfy
		\begin{equation}\label{eq:off-block}
			\langle\mathcal B_{ij}g_j,g_i\rangle
			=-\int_{I_i}\int_{I_j}\mathcal K_{V,\mu}(x,y)
			g_i(x)g_j(y)\,d\sigma(y)\,d\sigma(x).
		\end{equation}
	\end{lemma}
	
	\begin{proof}
		By the defining equations \eqref{Sec 5 v-V}, \eqref{Sec 5 E-L} and uniqueness, the lifting maps
		\[
		\begin{aligned}
			v_V:\mathcal X_i\longrightarrow H^1(V),\quad
			v_i:\mathcal X_i\longrightarrow H^1(V_i)
		\end{aligned}
		\]
		are all linear.
		Given any tuple \((w_V,(w_i)_{i=1}^3,t,g)\) in the target, set
		\[
		u_V=w_V+\sum_{i=1}^3 v_V(g_i),\qquad
		u_i=w_i+t_i\psi_i+v_i(g_i).
		\]
		These functions have matching traces, so Lemma~\ref{lem:matching-traces}
		glues them into a function \(u\in H_0^1(\Om_\varepsilon)\).
		Since \(w_i,v_i(g_i)\perp\psi_i\) and \(\|\psi_i\|_{L^2(V_i)}=1\),
		the coefficient of \(\psi_i\) is exactly \(t_i=\langle u_i, \psi_i\rangle_{L^2(V_i)}\).
		The uniqueness of the decomposition in the preceding lemma now shows
		that \(T_\varepsilon\) is a linear bijection.
		
		To bound \(T_\varepsilon\), the trace theorem on \(V_i\)
		in the arclength chart of \(I_i\) gives
		\begin{equation}\label{eq:sec5-007}\|g_i\|_{\mathcal X_i}\le C\|u_i\|_{H^1(V_i)},\quad
			|t_i|=|\langle u_i,\psi_i\rangle_{L^2(V_i)}|\le\|u_i\|_{L^2(V_i)}.\end{equation}
		For \(z\in H_0^1(V)\) and \(z_i\in Y_i\), the defining equations
		\eqref{Sec 5 v-V} and \eqref{Sec 5 E-L}, together with
		\(\mathcal Q_{V_i,\mu}(\psi_i,z_i)=y_i\langle\psi_i,z_i\rangle_{L^2(V_i)}=0\) because $\lambda_1(V_i)=\mu+y_i$, give
		\[
		\mathcal Q_{V,\mu}(w_V,z)=\mathcal Q_{V,\mu}(u_V,z),\qquad
		\mathcal Q_{V_i,\mu}(w_i,z_i)=\mathcal Q_{V_i,\mu}(u_i,z_i).
		\]
		Since \(\lambda_1(V)<\mu<\lambda_2(V)\), the Dirichlet operator
		\(-\Delta-\mu\colon H_0^1(V)\to H^{-1}(V)\) has a bounded inverse.
		On \(Y_i\), the form \(\mathcal Q_{V_i,\mu}\) is coercive by the
		preceding lemma. Applying these bounds to the two identities yields
		\[
		\|w_V\|_{H^1(V)}\le C\|u_V\|_{H^1(V)},\qquad
		\|w_i\|_{H^1(V_i)}\le C\|u_i\|_{H^1(V_i)}.
		\]
		Together with \eqref{eq:sec5-007}, these inequalities
		prove that \(T_\varepsilon\) is bounded. Each \(Y_i\) is closed in
		\(H_0^1(V_i)\), and \eqref{eq:sec5-008} shows that the norm of \(\mathcal X_i\)
		is equivalent to the \(H^{1/2}(\R)\) norm and $\mathcal X_i$ is a closed subspace of $H^{1/2}(\R)$. Thus, both spaces of the 
		bijection $T_\varepsilon$ are Hilbert spaces. The bounded inverse theorem
		gives the bound for \(T_\varepsilon^{-1}\).
		
		On \(V\), testing \eqref{Sec 5 v-V} with \(w_V\in H_0^1(V)\)
		gives
		\[
		\mathcal Q_{V,\mu}(v_V(g_i),w_V)=0,
		\qquad i=1,2,3,
		\]
		so
		\[
		\mathcal Q_{V,\mu}[u_V]
		=\mathcal Q_{V,\mu}[w_V]
		+\sum_{i,j=1}^3\mathcal Q_{V,\mu}
		\bigl(v_V(g_j),v_V(g_i)\bigr).
		\]
		On \(V_i\), since \(w_i\in Y_i\), the Euler--Lagrange equation \eqref{Sec 5 E-L}
		for \(v_i(g_i)\) and the eigenfunction equation for \(\psi_i\)
		give, respectively,
		\begin{align}\label{Sec 5 equ-s}
			\mathcal Q_{V_i,\mu}(v_i(g_i),w_i)=0,\qquad
			\mathcal Q_{V_i,\mu}(\psi_i,w_i)
			=y_i\langle\psi_i,w_i\rangle_{L^2(V_i)}=0.
		\end{align}
		Furthermore, Green's formula and \(v_i(g_i)\perp\psi_i\)
		give
		\[
		\mathcal Q_{V_i,\mu}(\psi_i,v_i(g_i))
		=y_i(\psi_i,v_i(g_i))_{L^2(V_i)}
		+\int_{I_i}(\partial_\nu\psi_i)g_i\,d\sigma
		=\mathcal L_i(g_i).
		\]
		Together with \(\mathcal Q_{V_i,\mu}[\psi_i]=y_i\) by \eqref{Sec 5 equ-s}, it follows from $u_i=w_i+t_i\psi_i+v_i(g_i)$ that
		\[
		\mathcal Q_{V_i,\mu}[u_i]
		=\mathcal Q_{V_i,\mu}[w_i]
		+\mathcal Q_{V_i,\mu}[v_i(g_i)]
		+y_it_i^2+2t_i\mathcal L_i(g_i).
		\]
		From here and \eqref{eq:sec5-009},
		we obtain \eqref{eq:form}-\eqref{eq:form-1}.
		
		Finally, for \(i\ne j\),
		it follows from \eqref{eq:sec5-009}, \eqref{Sec 5 v-V} and Green's formula on \(V\) that
		\[
		\langle\mathcal B_{ij}g_j,g_i\rangle
		=\mathcal Q_{V,\mu}(v_V(g_j),v_V(g_i))
		=\int_{I_i}\partial_\nu v_V(g_j)(x)\,g_i(x)\,d\sigma(x).
		\]
		Since \(I_i\) and \(I_j\) are separated, \eqref{Sec 5 f-2} gives
		\[
		\partial_\nu v_V(g_j)(x)
		=-\int_{I_j}\mathcal K_{V,\mu}(x,y)g_j(y)\,d\sigma(y),
		\qquad x\in I_i,
		\]
		where \(\nu\) is now the outward normal to \(V\).
		Substitution yields \eqref{eq:off-block}. The proof is complete.
	\end{proof}
	
	\begin{lemma}\label{lem:B}
		Uniformly on \(\overline{\mathcal P}\times[-\tau,\tau]^3\), for all
		sufficiently small \(\varepsilon>0\),
		\begin{align}\label{Sec 5 Lem 4 equ}
			c\|g_i\|_{\mathcal X_i}^2
			\le\langle\mathcal B_{ii}g_i,g_i\rangle
			\le C\|g_i\|_{\mathcal X_i}^2,\qquad
			\|\mathcal B_{ij}\|_{\mathcal X_j\to\mathcal X_i^*}
			\le C\varepsilon^2,\quad i\ne j.
		\end{align}
		In particular, \(\mathcal B\) is coercive and
		\(\|\mathcal B^{-1}\|_{\mathcal X^*\to\mathcal X}\le C\).
	\end{lemma}
	
	\begin{proof}
		Fix \(i\) and extend \(g_i\in\mathcal X_i\) by zero outside \(I_i\).
		For \(\mathcal V\in\{V,V_i\}\), recall that \(\mathscr P_{\mathcal V}g_i\)
		is the harmonic extension of \(g_i\) to \(\mathcal V\).
		Write \(v=v_{\mathcal V}(g_i)\), with the convention
		\(v_{V_i}(g_i)=v_i(g_i)\).
		We first show that
		\begin{equation}\label{Sec 5 claim-1}
			\mathcal Q_{\mathcal V,\mu}[v_{\mathcal V}(g_i)]
			=\|\nabla\mathscr P_{\mathcal V}g_i\|_{L^2(\mathcal V)}^2
			+O\bigl(\varepsilon\|g_i\|_{\mathcal X_i}^2\bigr).
		\end{equation}
		
		\medskip
		\noindent\textbf{Step 1. \(L^2\) and energy estimates for \(\mathscr P_{\mathcal V}g_i\).}
		By the trace theorem \cite[Theorem~3.37]{McLean}, the map
		\(\operatorname{Tr}:H^1(\mathcal V)\to H^{1/2}(\partial\mathcal V)\)
		is bounded and admits a bounded right inverse \(E_{\mathcal V}\).
		By Lemma~\ref{lem:exterior-domains}, the domains form a compact
		family in the \(C^2\) topology, so the trace and elliptic estimates
		below are uniform.
		
		Let \(w\) solve \(-\Delta w=\mathscr P_{\mathcal V}g_i\)
		in \(\mathcal V\) with the zero Dirichlet boundary condition. Applying the trace
		bound to \(\nabla w\) and using the global Dirichlet estimate
		\cite[Theorem~9.15 and Lemma~9.17]{GT}, we obtain
		\[
		\|\partial_\nu w\|_{L^2(\partial\mathcal V)}
		\le C\|w\|_{H^2(\mathcal V)}
		\le C\|\mathscr P_{\mathcal V}g_i\|_{L^2(\mathcal V)}.
		\]
		Since \(\mathscr P_{\mathcal V}g_i\) is harmonic and
		\(w\in H_0^1(\mathcal V)\), Green's formula gives
		\[
		\|\mathscr P_{\mathcal V}g_i\|_{L^2(\mathcal V)}^2
		=-\int_{I_i}g_i\,\partial_\nu w\,d\sigma
		\le C\|g_i\|_{L^2(I_i)}\|\mathscr P_{\mathcal V}g_i\|_{L^2(\mathcal V)}.
		\]
		Together with \eqref{eq:window-norms}, this yields
		\begin{equation}\label{eq:poisson-l2}
			\|\mathscr P_{\mathcal V}g_i\|_{L^2(\mathcal V)}^2
			\le C\|g_i\|_{L^2(I_i)}^2
			\le C\varepsilon\|g_i\|_{\mathcal X_i}^2.
		\end{equation}
		
		In the arclength coordinate centered at \(x_i\), we identify
		\(g_i\) with its zero extension to \(\R\). Since \(g_i\) is supported
		in \(\overline{I_i}\), localization in a chart of fixed radius
		and \eqref{eq:sec5-008} give
		\begin{equation}\label{eq:window-trace-norm}
			\|g_i\|_{H^{1/2}(\partial\mathcal V)}
			\simeq \|g_i\|_{H^{1/2}(\R)}
			\simeq \|g_i\|_{\mathcal X_i}.
		\end{equation}
		Since \(\operatorname{Tr}(\mathscr P_{\mathcal V}g_i)=g_i\),
		the boundedness of \(\operatorname{Tr}\) and \eqref{eq:poisson-l2}
		imply
		\[
		\begin{aligned}
			\|g_i\|_{\mathcal X_i}^2
			\le C\|\mathscr P_{\mathcal V}g_i\|_{H^1(\mathcal V)}^2
			\le C\|\nabla\mathscr P_{\mathcal V}g_i\|_{L^2(\mathcal V)}^2
			+C\varepsilon\|g_i\|_{\mathcal X_i}^2.
		\end{aligned}
		\]
		By taking $\varepsilon_0$ smaller if necessary, we may assume $C\varepsilon\leq 1/2$ for all $0<\varepsilon\leq \varepsilon_0$, so
		$$\|g_i\|_{\mathcal X_i}^2\le C\|\mathscr P_{\mathcal V}g_i\|_{H^1(\mathcal V)}^2\leq C\|\nabla\mathscr P_{\mathcal V}g_i\|_{L^2(\mathcal V)}^2.$$
		For the upper bound, we use the fact that
		\(\mathscr P_{\mathcal V}g_i\) minimizes the Dirichlet energy
		among all functions with trace \(g_i\). Comparing it with
		\(E_{\mathcal V}g_i\) and using \eqref{eq:window-trace-norm},
		we obtain
		\[
		\|\nabla\mathscr P_{\mathcal V}g_i\|_{L^2(\mathcal V)}^2
		\le \|\nabla(E_{\mathcal V}g_i)\|_{L^2(\mathcal V)}^2
		\le C\|g_i\|_{H^{1/2}(\partial\mathcal V)}^2
		\le C\|g_i\|_{\mathcal X_i}^2.
		\]
		Thus
		\begin{equation}\label{Sec 5 f-7}
			c\|g_i\|_{\mathcal X_i}^2
			\le \|\nabla\mathscr P_{\mathcal V}g_i\|_{L^2(\mathcal V)}^2
			\le C\|g_i\|_{\mathcal X_i}^2.
		\end{equation}
		
		\medskip
		\noindent\textbf{Step 2. Energy expansion on \(V\).}
		Take \(\mathcal V=V\), so that \(v=v_V(g_i)\).
		Since \(v\) and \(\mathscr P_Vg_i\) have the same trace,
		\(v-\mathscr P_Vg_i\in H_0^1(V)\). By \eqref{Sec 5 v-V}
		and the harmonicity of \(\mathscr P_Vg_i\),
		\[
		(-\Delta-\mu)(v-\mathscr P_Vg_i)=\mu\mathscr P_Vg_i.
		\]
		Since \(\mu\) ranges over a compact subinterval of
		\((\lambda_1(V),\lambda_2(V))\), the resolvent \(R_\mu\) is
		uniformly bounded on \(L^2(V)\). Hence
		\begin{equation}\label{eq:central-lift}
			v=\mathscr P_Vg_i+\mu R_\mu(\mathscr P_Vg_i),\qquad
			\|v\|_{L^2(V)}\le C\|\mathscr P_Vg_i\|_{L^2(V)}.
		\end{equation}
		Testing the equations for \(v\) and \(\mathscr P_Vg_i\) with
		\(v-\mathscr P_Vg_i\in H_0^1(V)\) gives
		\[
		\begin{aligned}
			\mathcal Q_{V,\mu}(v,v-\mathscr P_Vg_i)=0,\quad
			\int_V\nabla\mathscr P_Vg_i
			\cdot\nabla(v-\mathscr P_Vg_i)\,dA=0.
		\end{aligned}
		\]
		Consequently, by \eqref{eq:central-lift} and \eqref{eq:poisson-l2},
		\[
		\begin{aligned}
			\mathcal Q_{V,\mu}[v]
			&=\mathcal Q_{V,\mu}(v,\mathscr P_Vg_i)
			=\|\nabla\mathscr P_Vg_i\|_{L^2(V)}^2-\mu\langle v,\mathscr P_Vg_i\rangle_{L^2(V)}\\
			&=\|\nabla\mathscr P_Vg_i\|_{L^2(V)}^2
			+O\bigl(\varepsilon\|g_i\|_{\mathcal X_i}^2\bigr).
		\end{aligned}
		\]
		
		\medskip
		\noindent\textbf{Step 3. Energy expansion on \(V_i\).}
		Take \(\mathcal V=V_i\), so that \(v=v_i(g_i)\) and $\langle v,\psi_i\rangle_{L^2(V_i)}=0$.
		We first project \(\mathscr P_{V_i}g_i\) onto \(\psi_i^\perp\)
		in \(L^2(V_i)\) by setting
		\begin{equation}\label{eq:sec5-013}
			a=\langle\mathscr P_{V_i}g_i,\psi_i\rangle_{L^2(V_i)},\qquad
			h=\mathscr P_{V_i}g_i-a\psi_i.
		\end{equation}
		Since \(\|\psi_i\|_2=1\) and \(\psi_i\) has zero trace,
		\(h\perp\psi_i\) and \(\operatorname{Tr}h=g_i\).
		Thus \(v-h\in Y_i\).
		For every \(w\in Y_i\), the harmonicity of \(\mathscr P_{V_i}g_i\)
		and the eigenfunction equation for \(\psi_i\) give
		\begin{equation}\label{eq:sec5-017}
			\int_{V_i}\nabla h\cdot\nabla w\,dA
			=-a\lambda_1(V_i)\langle \psi_i, w\rangle_{L^2(V_i)}=0.
		\end{equation}
		Then the Euler--Lagrange equation \eqref{Sec 5 E-L} yields
		\[
		\mathcal Q_{V_i,\mu}(v-h,w)=\mu\langle h,w\rangle_{L^2(V_i)}
		\qquad\text{for every }w\in Y_i.
		\]
		The spectrum of \(H_{V_i}\) on \(\psi_i^\perp\) starts at
		\(\lambda_2(V_i)\).
		Thus the preceding identity and the gap
		\(\lambda_2(V_i)-\mu\ge c_0\) in \eqref{eq:chambers} give
		\begin{equation}\label{eq:restricted-lift}
			v=h+\mu(H_{V_i}|_{\psi_i^\perp}-\mu)^{-1}h,\qquad
			\bigl\|(H_{V_i}|_{\psi_i^\perp}-\mu)^{-1}\bigr\|
			_{\psi_i^\perp\to\psi_i^\perp}\le c_0^{-1}.
		\end{equation}
		Together with \eqref{eq:sec5-013}, we get
		\begin{equation}\label{eq:sec5-019}
			\|v\|_{L^2(V_i)}\le C\|h\|_{L^2(V_i)}\le C\|\mathscr P_{V_i}g_i\|_{L^2(V_i)},
		\end{equation}

		Taking \(w=v-h\) in \eqref{Sec 5 E-L} and \eqref{eq:sec5-017}, we obtain
		\[
		\mathcal Q_{V_i,\mu}[v]
		=\mathcal Q_{V_i,\mu}(v,h)
		=\|\nabla h\|_{L^2(V_i)}^2-\mu\langle v,h\rangle_{L^2(V_i)}.
		\]
		Since \(\mathscr P_{V_i}g_i\) is harmonic and
		\(\psi_i\in H_0^1(V_i)\),
		\[
		\int_{V_i}\nabla\mathscr P_{V_i}g_i
		\cdot\nabla\psi_i\,dA=0.
		\]
		Using $h=\mathscr P_{V_i}g_i-a\psi_i$ and
		\(\|\nabla\psi_i\|_2^2=\lambda_1(V_i)\), we obtain
		\[
		\begin{aligned}
			\mathcal Q_{V_i,\mu}[v]
			&=\|\nabla\mathscr P_{V_i}g_i\|_{L^2(V_i)}^2
			+\lambda_1(V_i)a^2-\mu\langle v,h\rangle_{L^2(V_i)}\\
			&=\|\nabla\mathscr P_{V_i}g_i\|_{L^2(V_i)}^2
			+O\bigl(\varepsilon\|g_i\|_{\mathcal X_i}^2\bigr),
		\end{aligned}
		\]
		where we have used \(|a|\le\|\mathscr P_{V_i}g_i\|_{L^2(V_i)}\), the uniform
		bound on \(\lambda_1(V_i)=\mu+y_i\), \eqref{eq:sec5-019} and \eqref{eq:poisson-l2}.
		This proves \eqref{Sec 5 claim-1} in both cases.
		
		\medskip
		\noindent\textbf{Step 4. Block estimates and coercivity of \(\mathcal B\).}
		By \eqref{eq:sec5-009} and \eqref{Sec 5 claim-1},
		\[
		\begin{aligned}
			\langle\mathcal B_{ii}g_i,g_i\rangle
			&=\mathcal Q_{V,\mu}[v_V(g_i)]
			+\mathcal Q_{V_i,\mu}[v_i(g_i)]\\
			&=\|\nabla\mathscr P_Vg_i\|_{L^2(V)}^2
			+\|\nabla\mathscr P_{V_i}g_i\|_{L^2(V_i)}^2
			+O\bigl(\varepsilon\|g_i\|_{\mathcal X_i}^2\bigr).
		\end{aligned}
		\]
		This, together with \eqref{Sec 5 f-7}, implies the first estimate in \eqref{Sec 5 Lem 4 equ} 
		for sufficiently small \(\varepsilon\).
		
		For \(i\ne j\),  \(I_i\) and \(I_j\) are uniformly
		separated, so the kernel \(\mathcal K_{V,\mu}\) in \eqref{eq:off-block} is uniformly bounded on
		\(I_i\times I_j\). By \eqref{eq:off-block} and \eqref{eq:window-norms},
		\[
		|\langle\mathcal B_{ij}g_j,g_i\rangle|
		\le C\|g_i\|_{L^1(I_i)}\|g_j\|_{L^1(I_j)}
		\le C\varepsilon^2\|g_i\|_{\mathcal X_i}\|g_j\|_{\mathcal X_j}.
		\]
		This proves \eqref{Sec 5 Lem 4 equ}. Consequently,
		\[
		\begin{aligned}
			\langle\mathcal Bg,g\rangle
			\ge c\sum_{i=1}^3\|g_i\|_{\mathcal X_i}^2
			-2C\varepsilon^2\sum_{i<j}
			\|g_i\|_{\mathcal X_i}\|g_j\|_{\mathcal X_j}
			\ge (c-C\varepsilon^2)\|g\|_{\mathcal X}^2.
		\end{aligned}
		\]
		Thus \(\mathcal B\) is uniformly coercive for sufficiently small
		\(\varepsilon\). The Lax--Milgram theorem gives
		\(\|\mathcal B^{-1}\|_{\mathcal X^*\to\mathcal X}\le C\). The proof is complete.
	\end{proof}

	Recall from \eqref{eq:sec5-021} that $(\mathcal Lg)_i=\mathcal L_i(g_i)
	=\int_{I_i}(\partial_\nu\psi_i)g_i\,d\sigma$.
	Let \(\mathcal L^*:\R^3\to\mathcal X^*\) denote the dual map
	defined by \(\langle\mathcal L^*t,g\rangle=t^T\mathcal Lg\).
	Define 
	\begin{equation}\label{eq:M}
		\mathcal M:=\operatorname{diag}(y_1,y_2,y_3)
		-\mathcal L\mathcal B^{-1}\mathcal L^* .
	\end{equation}
	By Lemma~\ref{lem:B}, the composition $\mathcal L\mathcal B^{-1}\mathcal L^*$
	is a well-defined linear map on \(\R^3\).
	Since \(\mathcal B\) is symmetric, so is \(\mathcal B^{-1}\). Hence, for any \(s,t\in\R^3\),
	\[
	s^T\mathcal M t
	=\sum_{i=1}^3 y_i s_i t_i
	-\langle\mathcal L^*s,\mathcal B^{-1}\mathcal L^*t\rangle
	=t^T\mathcal M s.
	\]
	Thus \(\mathcal M\) is a real symmetric matrix
	in the standard basis of \(\R^3\).
	Write \(N_{\Om_\varepsilon}(\mu)\) for the number of eigenvalues
	strictly below \(\mu\), and \(\operatorname{ind}_-(\mathcal M)\) for
	the number of negative eigenvalues of \(\mathcal M\), both counted
	with multiplicity. Recall \(\mathfrak q(t,g)\) defined in \eqref{eq:form-1}.
	
	\begin{lemma} \label{lemm5-10}
		For each \(t\in\R^3\), the unique minimizer of \(\mathfrak q(t,\cdot)\)
		is \(g_t=-\mathcal B^{-1}\mathcal L^*t\), and
		\begin{equation}\label{eq:sec5-023}
			\min_{g\in\mathcal X}\mathfrak q(t,g)=t^T\mathcal Mt.
		\end{equation}
		Moreover,
		\begin{equation}\label{eq:inertia}
			N_{\Om_\varepsilon}(\mu)
			=1+\operatorname{ind}_-(\mathcal M),
			\qquad
			\dim\ker(H_{\Om_\varepsilon}-\mu)=\dim\ker\mathcal M .
		\end{equation}
	\end{lemma}
	
	\begin{proof}
		For fixed \(t\in\R^3\), set
		$
		g_t=-\mathcal B^{-1}\mathcal L^*t.
		$
		Since \(\mathcal Bg_t=-\mathcal L^*t\), we have
		\[
		\langle\mathcal Bg_t,g\rangle=-t^T\mathcal Lg,
		\qquad
		\langle\mathcal Bg_t,g_t\rangle
		=t^T\mathcal L\mathcal B^{-1}\mathcal L^*t.
		\]
		Thus, by \eqref{eq:form-1} and \eqref{eq:M}, completing the square gives
		\begin{align}\label{Sec 5 complete squre}
			\mathfrak q(t,g)
			=t^T\mathcal Mt
			+\langle\mathcal B(g-g_t),g-g_t\rangle.
		\end{align}
		By the coercivity of \(\mathcal B\) in Lemma~\ref{lem:B}, the second
		term is nonnegative and vanishes precisely when \(g=g_t\). Hence
		\(g_t\) is the unique minimizing trace and \eqref{eq:sec5-023} holds.

		Set \(\widetilde g=g-g_t\). 
		Substituting \eqref{Sec 5 complete squre} into \eqref{eq:form}, we obtain
		\begin{equation}\label{eq:sec5-027}
			\mathcal Q_{\Om_\varepsilon,\mu}[u]
			=\mathcal Q_{V,\mu}[w_V]
			+\sum_{i=1}^3\mathcal Q_{V_i,\mu}[w_i]
			+\langle\mathcal B\widetilde g,\widetilde g\rangle
			+t^T\mathcal Mt.
		\end{equation}
		Since \(g_t=-\mathcal B^{-1}\mathcal L^*t\) is linear in $t$, the change of variables
		$
		(t,g)\mapsto(t,\widetilde g)
		$
		is a
		linear bijection on \(\R^3\times\mathcal X\), with inverse
		\((t,\widetilde g)\mapsto(t,\widetilde g+g_t)\).
		Thus, for any choice of
		\[
		w_V\in H_0^1(V),\quad w_i\in Y_i\quad(i=1,2,3),\quad
		t\in\R^3,\quad \widetilde g\in\mathcal X,
		\]
		the bijectivity of \(T_\varepsilon\) in Lemma \ref{lemm5-8} gives a unique function
		\[
		u=T_\varepsilon^{-1}\bigl(w_V,(w_i)_{i=1}^3,t,g\bigr)
		\in H_0^1(\Om_\varepsilon).
		\]
		Hence these coordinates \(w_V\in H_0^1(V)\),
		\(w_i\in Y_i\), \(t\in\R^3\) and \(\widetilde g\in\mathcal X\)
		can be prescribed independently. Thus \eqref{eq:sec5-027} expresses the full quadratic form as a direct sum.
		
		We first compute its negative index. Let \(\phi\) be the
		\(L^2(V)\)-normalized first Dirichlet eigenfunction of \(V\), and
		write
		\[
		w_V=a\phi+w_V^\perp,
		\qquad (w_V^\perp,\phi)_{L^2(V)}=0.
		\]
		The eigenfunction equation gives
		\(\mathcal Q_{V,\mu}(\phi,w_V^\perp)=0\). Hence
		\begin{align}\label{Sec 5 Lem 5 f-1}
			\mathcal Q_{V,\mu}[w_V]
			=(\lambda_1(V)-\mu)a^2+\mathcal Q_{V,\mu}[w_V^\perp],
		\end{align}
		where, by the variational characterization of \(\lambda_2(V)\),
		\begin{align}\label{Sec 5 Lem 5 f-2}
			\mathcal Q_{V,\mu}[w_V^\perp]
			\ge (\lambda_2(V)-\mu)\|w_V^\perp\|_{L^2(V)}^2.
		\end{align}  
		Since \(\lambda_1(V)<\mu<\lambda_2(V)\), the form is negative
		definite on \(\operatorname{span}\{\phi\}\) and positive definite
		on its \(L^2(V)\)-orthogonal complement in \(H_0^1(V)\).
		
		Similarly, every \(w_i\in Y_i\) is orthogonal to \(\psi_i\), so
		\eqref{eq:chambers} gives
		\begin{align}\label{Sec 5 Lem 5 f-3}
			\mathcal Q_{V_i,\mu}[w_i]
			\ge (\lambda_2(V_i)-\mu)\|w_i\|_{L^2(V_i)}^2
			\ge c_0\|w_i\|_{L^2(V_i)}^2.
		\end{align}  
		The trace term is also positive definite, since Lemma~\ref{lem:B} shows
		\[
		\langle\mathcal B\widetilde g,\widetilde g\rangle
		\ge c\|\widetilde g\|_{\mathcal X}^2.
		\]
		By \eqref{Sec 5 Lem 5 f-1}--\eqref{Sec 5 Lem 5 f-3} and the estimate
above, only the first eigenspace on \(V\) and the negative eigenspace
of \(\mathcal M\) contribute to the negative index in \eqref{eq:sec5-027}.
The min--max principle therefore gives
\[
\operatorname{ind}_-(\mathcal Q_{\Om_\varepsilon,\mu})
=1+\operatorname{ind}_-(\mathcal M).
\]

For the second identity in \eqref{eq:inertia}, recall that
		\(u\in\ker(H_{\Om_\varepsilon}-\mu)\) if and only if
		\[
		\mathcal Q_{\Om_\varepsilon,\mu}(u,\varphi)=0
		\qquad\text{for every }\varphi\in H_0^1(\Om_\varepsilon).
		\]
		In the coordinates of Lemma~\ref{lemm5-8}, write
		\[
		T_\varepsilon\varphi
		=\bigl(z,(z_i)_{i=1}^3,s,(\varphi|_{I_i})_{i=1}^3\bigr),
		\]
		where \(z\in H_0^1(V)\), \(z_i\in Y_i\), \(s\in\R^3\), and
		\(\varphi|_{I_i}\) denotes the common trace in \eqref{eq:matching-traces}.
		Since \(\widetilde g=g-g_t=g+\mathcal B^{-1}\mathcal L^*t\),
		polarizing \eqref{eq:sec5-027} gives
		\[
		\begin{aligned}
		\mathcal Q_{\Om_\varepsilon,\mu}(u,\varphi)
		=\mathcal Q_{V,\mu}(w_V,z)
		+\sum_{i=1}^3\mathcal Q_{V_i,\mu}(w_i,z_i)
		+\underbrace{\bigl\langle\mathcal B\widetilde g,
		(\varphi|_{I_i})_{i=1}^3+\mathcal B^{-1}\mathcal L^*s\bigr\rangle}_{(I)}
		+s^T\mathcal Mt.
		\end{aligned}
		\]

		Suppose now that \(u\in\ker(H_{\Om_\varepsilon}-\mu)\).
		By Lemma~\ref{lemm5-8}, we may prescribe the coordinates of
		\(\varphi\) independently. To isolate the four terms in turn, we take
		\[
		\begin{aligned}
		T_\varepsilon\varphi=(z,0,0,0)
		&\quad\Longrightarrow\quad\mathcal Q_{V,\mu}(w_V,z)=0,\\
		T_\varepsilon\varphi=(0,(w_i)_{i=1}^3,0,0)
		&\quad\Longrightarrow\quad\sum_{i=1}^3\mathcal Q_{V_i,\mu}[w_i]=0,\\
		T_\varepsilon\varphi=(0,0,0,\widetilde g)
		&\quad\Longrightarrow\quad\langle\mathcal B\widetilde g,\widetilde g\rangle=0,\\
		T_\varepsilon\varphi=(0,0,s,-\mathcal B^{-1}\mathcal L^*s)
		&\quad\Longrightarrow\quad s^T\mathcal Mt=0.
		\end{aligned}
		\]
		The first identity holds for every \(z\in H_0^1(V)\). Thus \(w_V=0\),
		since \(\mu\in(\lambda_1(V),\lambda_2(V))\) lies outside the Dirichlet
		spectrum of \(V\). By \eqref{Sec 5 Lem 5 f-3}, each summand in the
		second identity is nonnegative and vanishes only if \(w_i=0\).
		Hence \(w_i=0\) for all \(i\). The third identity and the coercivity
		of \(\mathcal B\) give \(\widetilde g=0\), so \(g=g_t\).
In the last line, the choice of trace \(-\mathcal B^{-1}\mathcal L^*s\)
		makes the term $(I)$ disappear.
		Since \(s\in\R^3\) is arbitrary, we obtain \(t\in\ker\mathcal M\).

		Conversely, if \(t\in\ker\mathcal M\), the polarized identity gives
		\(T_\varepsilon^{-1}(0,0,t,g_t)\in\ker(H_{\Om_\varepsilon}-\mu)\).
		Thus \(u\mapsto t\) is a linear isomorphism, and
		\[
		\dim\ker(H_{\Om_\varepsilon}-\mu)=\dim\ker\mathcal M.\qedhere
		\]
	\end{proof}
	
	Since \(\mathcal M\) is a \(3\times3\) symmetric matrix,
	\(\dim\ker\mathcal M=3\) is equivalent to \(\mathcal M=0\).
	In that case \(\operatorname{ind}_-(\mathcal M)=0\), so
	\eqref{eq:inertia} gives exactly one eigenvalue below \(\mu\)
	and exactly three eigenvalues equal to \(\mu\). Thus
	\begin{equation}\label{eq:sec5-031}
		\mathcal M=0
		\quad\Longleftrightarrow\quad
		\lambda_1(\Om_\varepsilon)
		<\lambda_2(\Om_\varepsilon)
		=\lambda_3(\Om_\varepsilon)
		=\lambda_4(\Om_\varepsilon)
		=\mu
		<\lambda_5(\Om_\varepsilon).
	\end{equation}
	
	We next estimate the entries of the matrix $\mathcal M$.
	For this purpose, define the linear functional
	$\ell_i:\mathcal X_i\to\R$ by
	\(\ell_i(g):=\int_{I_i}g\,d\sigma\).
	Then \eqref{eq:window-norms} gives
	\[
	|\ell_i(g)|\leq \|g\|_{L^1(I_i)}
	\leq C\varepsilon\|g\|_{\mathcal X_i},
	\qquad g\in\mathcal X_i,
	\]
	and hence $\|\ell_i\|_{\mathcal X_i^*}\leq C\varepsilon$.
	For the reverse bound, fix $g_0\in C_c^\infty(-1,1)$ with
	$\int_{-1}^1 g_0(s)\,ds=1$ and set
	$g_\varepsilon(\sigma)=g_0(\sigma/\varepsilon)$.
	Then $g_\varepsilon\in C_c^\infty(I_i)\subset\mathcal X_i$ and
	\[
	\ell_i(g_\varepsilon)
	=\int_{-\varepsilon}^{\varepsilon}
	g_0(\sigma/\varepsilon)\,d\sigma
	=\varepsilon\int_{-1}^1 g_0(s)\,ds
	=\varepsilon.
	\]
	Since $\widehat{g_\varepsilon}(\zeta)
	=\varepsilon\widehat g_0(\varepsilon\zeta)$, the change of variables
	$\eta=\varepsilon\zeta$ gives
	\[
	\begin{aligned}
		\|g_\varepsilon\|_{\mathcal X_i}^2
		=\varepsilon^2\int_{\R}|\zeta|\,
		|\widehat g_0(\varepsilon\zeta)|^2\,d\zeta
		=\int_{\R}|\eta|\,|\widehat g_0(\eta)|^2\,d\eta
		=:C_0^2,
	\end{aligned}
	\]
	where $C_0>0$ depends only on $g_0$. Thus, 
	\[
	\|\ell_i\|_{\mathcal X_i^*}
	=\sup_{0\neq g\in\mathcal X_i}
	\frac{|\ell_i(g)|}{\|g\|_{\mathcal X_i}}
	\geq\frac{|\ell_i(g_\varepsilon)|}
	{\|g_\varepsilon\|_{\mathcal X_i}}
	=\frac{\varepsilon}{C_0}.
	\]
	Combining the two bounds, we obtain
	$\|\ell_i\|_{\mathcal X_i^*}\simeq\varepsilon$.
	
	By \eqref{Sec 5 Lem 4 equ}, there is a unique trace
	\(h_i\in\mathcal X_i\) on $I_i$  satisfying
	\begin{equation}\label{eq:sec5-31}
		\langle\mathcal B_{ii}h_i,g\rangle
		=\mathcal L_i(g)
		=\int_{I_i}(\partial_\nu\psi_i)g\,d\sigma,
		\quad\text{for every }g\in\mathcal X_i.
	\end{equation}
	When all other window traces are set to zero, the definition of
	\(\mathcal B_{ii}\) gives
	\[
	\langle\mathcal B_{ii}h_i,g\rangle
	=\mathcal Q_{V,\mu}\bigl(v_V(h_i),v_V(g)\bigr)
	+\mathcal Q_{V_i,\mu}\bigl(v_i(h_i),v_i(g)\bigr).
	\]
	Thus the left-hand side pairs the liftings of \(h_i\) and \(g\)
	on the two domains $V$ and $V_i$ meeting at \(I_i\). Set
	\[
	s_i=\ell_i(h_i)=\int_{I_i}h_i\,d\sigma.
	\]
	
	\begin{lemma}
		Uniformly on \(\overline{\mathcal P}\times[-\tau,\tau]^3\),
		we have \(-s_i\simeq\varepsilon^2\) and
		\begin{equation}\label{eq:couplings}
			\begin{aligned}
				\mathcal M_{ij}
				=-s_is_j\mathcal K_{V,\mu}(x_i,x_j)
				+O(\varepsilon^5), &&i\ne j,\quad
				\mathcal M_{ii}
				=y_i+O(\varepsilon^2).
			\end{aligned}
		\end{equation}
	\end{lemma}
	
	\begin{proof}
		Using \eqref{eq:sec5-31}, 
		\eqref{Sec 5 Lem 4 equ}, the uniform bound on \(\partial_\nu\psi_i\),
		and \eqref{eq:window-norms}, we obtain
		\[
		c\|h_i\|_{\mathcal X_i}^2
		\le \langle\mathcal B_{ii}h_i,h_i\rangle
		=\mathcal L_i(h_i)
		\le C\|h_i\|_{L^1(I_i)}
		\le C\varepsilon\|h_i\|_{\mathcal X_i}.
		\]
		Hence \(\|h_i\|_{\mathcal X_i}\le C\varepsilon\) and
		\(\|h_i\|_{L^1(I_i)}\le C\varepsilon^2\).
		
		To determine the sign and size of \(s_i\), the uniform \(C^2\)
		bound gives $|\partial_\nu\psi_i(x)-\partial_\nu\psi_i(x_i)|\leq C\varepsilon$ for $x\in I_i$, so for every \(g\in\mathcal X_i\),
		\begin{equation}\label{Sec 5 Lem 6 f-1}
			\bigl|\mathcal L_i(g)-\partial_\nu\psi_i(x_i)\ell_i(g)\bigr|
			\le C\varepsilon\|g\|_{L^1(I_i)}
			\le C\varepsilon^2\|g\|_{\mathcal X_i}.
		\end{equation}
		Hopf's lemma and compactness of the smooth family give
		\(\partial_\nu\psi_i(x_i)\le -c<0\) uniformly.
		Since \(\mathcal L_i(g)=\langle\mathcal B_{ii}h_i,g\rangle\),
		the boundedness of \(\mathcal B_{ii}\) and \eqref{Sec 5 Lem 6 f-1}
		give
		\[
		|\partial_\nu\psi_i(x_i)|\,|\ell_i(g)|
		\le \bigl(C\|h_i\|_{\mathcal X_i}+C\varepsilon^2\bigr)
		\|g\|_{\mathcal X_i}.
		\]
		Taking the supremum over \(\|g\|_{\mathcal X_i}=1\) and using
		\(\|\ell_i\|_{\mathcal X_i^*}\simeq\varepsilon\), we obtain
		\[
		c\varepsilon
		\le C\|h_i\|_{\mathcal X_i}+C\varepsilon^2.
		\]
		Together with the upper bound \(\|h_i\|_{\mathcal X_i}\le C\varepsilon\) above, this gives
		\(\|h_i\|_{\mathcal X_i}\simeq\varepsilon\) for sufficiently
		small \(\varepsilon\). Hence Lemma~\ref{lem:B} yields
		\[
		\langle\mathcal B_{ii}h_i,h_i\rangle
		\simeq\|h_i\|_{\mathcal X_i}^2\simeq\varepsilon^2.
		\]
		By taking \(g=h_i\) in \eqref{Sec 5 Lem 6 f-1}, we see from  \eqref{eq:sec5-31} and \(\ell_i(h_i)=s_i\) that
		\[
		\langle\mathcal B_{ii}h_i,h_i\rangle
		=\partial_\nu\psi_i(x_i)s_i+O(\varepsilon^3).
		\]
		Since \(\partial_\nu\psi_i(x_i)\) is uniformly negative and bounded,
		it follows that
		\begin{equation}\label{eq:s-leading}
			-s_i\simeq\varepsilon^2,\qquad
			\|h_i\|_{L^1(I_i)}\le C\varepsilon^2.
		\end{equation}
		
		To estimate the entries of \(\mathcal M\), fix \(t\in\R^3\)
		and take the trial trace
		\[
		\widetilde g_t=(-t_1h_1,-t_2h_2,-t_3h_3).
		\]
		Since \(\langle\mathcal B_{ii}h_i,h_i\rangle=\mathcal L_i(h_i)\) and $t^T\mathcal L \widetilde g_t=-\sum_{i=1}^3 \mathcal L_i(h_i)t_i^2$,
		substitution into \eqref{eq:form-1} gives
		\begin{align}\label{Sec 5 q_t}
			\mathfrak q(t,\widetilde g_t)
			=\sum_{i=1}^3\bigl(y_i-\mathcal L_i(h_i)\bigr)t_i^2
			+2\sum_{i<j}t_it_j\langle\mathcal B_{ij}h_j,h_i\rangle. 
		\end{align}
		To compare this value with the minimum \(\mathfrak q(t,g_t)=t^T\mathcal Mt\),
		recall from Lemma \ref{lemm5-10} that \(\mathcal Bg_t=-\mathcal L^*t\). For every
		\(g=(g_1,g_2,g_3)\in\mathcal X\), the equation
		\(\langle\mathcal B_{ii}h_i,g_i\rangle=\mathcal L_i(g_i)\) gives
		\begin{align*}
			\langle\mathcal Bg_t,g\rangle
			=-t^T\mathcal Lg=-\sum_{i=1}^{3}t_i\mathcal L_i(g_i)
			=-\sum_{i=1}^{3}t_i\langle\mathcal B_{ii}h_i,g_i\rangle.
		\end{align*}
		It follows that
		\[
		\langle\mathcal B(\widetilde g_t-g_t),g\rangle
		=-\sum_{i\ne j}t_j\langle\mathcal B_{ij}h_j,g_i\rangle.
		\]
		By \eqref{Sec 5 Lem 4 equ} and
		\(\|h_j\|_{\mathcal X_j}\le C\varepsilon\),
		the right-hand side is bounded in absolute value by
		\(C\varepsilon^3|t|\,\|g\|_{\mathcal X}\).
		Taking \(g=\widetilde g_t-g_t\) and using the coercivity of $\mathcal B$ in Lemma~\ref{lem:B} gives
		\[
		\|\widetilde g_t-g_t\|_{\mathcal X}\le C\varepsilon^3|t|.
		\]
		The completed-square identity \eqref{Sec 5 complete squre} therefore yields
		\[
		0\le \mathfrak q(t,\widetilde g_t)-t^T\mathcal Mt
		=\langle\mathcal B(\widetilde g_t-g_t),\widetilde g_t-g_t\rangle
		\le C\varepsilon^6|t|^2.
		\]
		Comparing \eqref{Sec 5 q_t} with $t^T\mathcal Mt+O(\varepsilon^6|t|^2)$ gives
		\[
		\mathcal M_{ij}
		=\langle\mathcal B_{ij}h_j,h_i\rangle+O(\varepsilon^6)
		\qquad i\ne j.
		\]
		Finally, since the first derivatives of $\mathcal K_{V,\mu}$ are uniformly
		bounded on the separated $I_i$ and $I_j$, we see from \eqref{eq:off-block} that
		\begin{align}
			\mathcal M_{ij}
			&=-\int_{I_i}\int_{I_j}\mathcal K_{V,\mu}(x,y)
			h_i(x)h_j(y)\,d\sigma(y)\,d\sigma(x)+O(\varepsilon^6)\nonumber\\
			&=-\mathcal K_{V,\mu}(x_i,x_j)
			\int_{I_i}h_i(x)\,d\sigma(x)
			\int_{I_j}h_j(y)\,d\sigma(y)\nonumber\\
			&\qquad+O\bigl(\varepsilon\|h_i\|_{L^1(I_i)}\|h_j\|_{L^1(I_j)}\bigr)+O(\varepsilon^6)\nonumber\\
			&=-s_is_j\mathcal K_{V,\mu}(x_i,x_j)
			+O(\varepsilon^5).
		\end{align}
		For the diagonal entries, taking $t$ to be the $i$th
		standard basis vector in the estimate
		\[
		0\leq \mathfrak q(t,\widetilde g_t)-t^T\mathcal Mt
		\leq C\varepsilon^6|t|^2
		\]
		and using \eqref{Sec 5 q_t}, we obtain
		\[
		\mathcal M_{ii}
		=y_i-\mathcal L_i(h_i)+O(\varepsilon^6)
		=y_i+O(\varepsilon^2).
		\]
		The proof is complete.
	\end{proof}

	\begin{proposition}\label{prop:triple}
		Under the hypothesis of Lemma~\ref{lem:degree}, there are a
		bounded simply connected plane domain $\Om_\varepsilon$
		and a number $\mu$ such that
		\begin{equation}\label{eq:triple}
			\lambda_1(\Om_\varepsilon)
			<\lambda_2(\Om_\varepsilon)
			=\lambda_3(\Om_\varepsilon)
			=\lambda_4(\Om_\varepsilon)=\mu
			<\lambda_5(\Om_\varepsilon).
		\end{equation}
	\end{proposition}
	
	\begin{proof}
		By \eqref{eq:sec5-031}, it suffices to choose the six parameters
		\((l_1,l_2,\mu,\mathbf y)\) so that \(\mathcal M=0\).
		To this end, define on
		\(\overline{\mathcal P}\times[-\tau,\tau]^3\) the map
		\[
		\Phi_\varepsilon(l_1,l_2,\mu,\mathbf y)
		=
		\left(
		\left(-\frac{\mathcal M_{ij}}{s_is_j\widetilde A(x_i)\widetilde A(x_j)}\right)
		_{(i,j)=(1,2),(2,3),(3,1)},
		(\mathcal M_{ii})_{i=1}^3
		\right).
		\]
		Since \(\widetilde A>0\) and \(-s_i\simeq\varepsilon^2\) by
		\eqref{eq:s-leading}, all denominators are nonzero for sufficiently
		small \(\varepsilon\). Thus, by symmetry of \(\mathcal M\),
		\(\Phi_\varepsilon=0\) if and only if \(\mathcal M=0\).
		
		We will prove below that $\Phi_\varepsilon$ is continuous for $\varepsilon>0$ sufficiently small. Once this is proved, by \eqref{eq:couplings} and \(-s_i\simeq\varepsilon^2\), we have that, uniformly
		on \(\overline{\mathcal P}\times[-\tau,\tau]^3\),
		\[
		-\frac{\mathcal M_{ij}}{s_is_j\widetilde A(x_i) \widetilde A(x_j)}
		=\widehat{\mathcal K}_{V,\mu}(x_i,x_j)+O(\varepsilon)
		\quad(i\ne j),
		\quad
		\mathcal M_{ii}=y_i+O(\varepsilon^2).
		\]
		Consequently, \(\Phi_\varepsilon\) converges uniformly to
		\((l_1,l_2,\mu,\mathbf y)\mapsto(\mathcal F(l_1,l_2,\mu),\mathbf y)\).
		This limit is nonzero on
		\(\partial(\mathcal P\times(-\tau,\tau)^3)\) by Lemma \ref{lem:degree}.
		Then for sufficiently small \(\varepsilon\),  \(\Phi_\varepsilon\ne0\)  on \(\partial(\mathcal P\times(-\tau,\tau)^3)\). Thus, the homotopy invariance and the product formula
		for the Brouwer degree give
		\[
		\deg\bigl(\Phi_\varepsilon,\mathcal P\times(-\tau,\tau)^3,0\bigr)
		=\deg(\mathcal F,\mathcal P,0)
		\deg\bigl(\mathrm{id},(-\tau,\tau)^3,0\bigr)
		=\deg(\mathcal F,\mathcal P,0)\ne0 .
		\]
		This implies the existence of \((l_1,l_2,\mu,\mathbf y)\in \mathcal P\times(-\tau,\tau)^3\) at which
		\(\Phi_\varepsilon=0\), and hence \(\mathcal M=0\).
		The corresponding domain \(\Om_\varepsilon\) is bounded and
		simply connected by construction, and \eqref{eq:triple} follows from \eqref{eq:sec5-031}.

		Therefore, it remains to prove that $\Phi_\varepsilon$ is continuous.
		Fix \(\varepsilon>0\) sufficiently small and write
		\(\eta=(l_1,l_2,\mu,\mathbf y)\). We prove in six steps that
		\[
		\Phi_\varepsilon(\eta)\longrightarrow\Phi_\varepsilon(\eta_0)
		\qquad\text{as }\eta\to\eta_0
		\]
		for every \(\eta_0\in\overline{\mathcal P}\times[-\tau,\tau]^3\).
		We write \(\mu_\eta\) and \(y_i(\eta)\) for the corresponding
		components of \(\eta\) and use the subscript \(0\) to denote
		evaluation at \(\eta_0\).
		
		\medskip
		\noindent\textbf{Step 1. Identification of the domains and the arcs \(I_i\).}
		For \(i=1,2,3\), write
		\(V_{i,\eta}=V_i(x_i(\eta),\mu_\eta+y_i(\eta))\).
		Let \(\xi_{i,\eta}(s)\) denote the point on \(\partial V\) at
		signed arclength \(s\) from \(x_i(\eta)\). In this coordinate,
		the arc \(I_i\) in \eqref{eq:joined} is given by
		\[
		I_i(\eta)=\{\xi_{i,\eta}(s):|s|<\varepsilon\}
		\subset\partial V\cap\partial V_{i,\eta}.
		\]
		Since \(\varepsilon\) is fixed, both \(\mathcal X_i\) and
		\(\ell_i(g_i)=\int_{-\varepsilon}^{\varepsilon}g_i(s)\,ds\)
		are independent of \(\eta\).

		For \(D_\eta=V\) or \(D_\eta=V_{i,\eta}\), we seek a diffeomorphism
		\(F_\eta:\overline{D_0}\to\overline{D_\eta}\) that preserves the
		centered arclength coordinate \(s\) on each opening and satisfies
		\[
		F_\eta\longrightarrow\mathrm{id}
		\quad\text{in }C^1(\overline{D_0})
		\quad\text{as }\eta\to\eta_0.
		\]
		As in the proof of Lemma~\ref{lem:closed-open-windows}, use arclength
		and signed normal coordinates \((s,t)\) centered at \(x_i(\eta_0)\),
		with \(t<0\) in \(V\) and \(t>0\) in \(V_{i,0}\)
		(see Figure~\ref{fig:windows}(b)).

		Fix \(\varepsilon<r<r_0\). By Lemmas~\ref{lem:degree}
		and~\ref{lem:exterior-domains}, the closed arcs
		\(\overline{I_i(\eta_0)}\) admit pairwise disjoint two-sided collars
		contained in \(|s|<r\). For each \(i\), fix a smooth cutoff
		\(0\leq\chi_i(s,t)\leq1\) compactly supported in the \(i\)-th collar
		and equal to one near \(\overline{I_i(\eta_0)}\).
		We use the same cutoff on both sides of the opening, restricting it
		to \(t\leq0\) in Case~1 and to \(t\geq0\) in Case~2
		(see Figure~\ref{fig:opening-cutoff}(a)).
		\begin{figure}[H]
		  \centering
		  \begin{minipage}[b]{.479\linewidth}
		    \centering
		    \begin{tikzpicture}[x=1.14cm,y=1.14cm,font=\scriptsize,
		        line cap=round,line join=round,
		        wall/.style={draw=black!90,line width=.74pt},
		        window/.style={draw=windowink,line width=1.1pt,
		                       dash pattern=on 2.6pt off 2.2pt},
		        tip/.style={draw=black!88,fill=white,line width=.55pt},
		        leader/.style={draw=black!72,line width=.45pt}]
		      \definecolor{windowink}{HTML}{006B66}
		      \definecolor{corefill}{HTML}{E6F1EF}
		      \definecolor{roomfill}{HTML}{FAE8D3}
		      \definecolor{tubefill}{HTML}{B5DAD3}
		      \begin{scope}
		        \clip (-2.29,-1.36) rectangle (2.29,1.30);
		        \fill[roomfill] (-2.29,-1.36) rectangle (2.29,1.30);
		        \begin{scope}[shift={(0,-4.2)}]
		          \fill[corefill] (0,0) circle[radius=4.2];
		          \path[fill=nodal!17,draw=nodal,dash pattern=on 2.3pt off 1.75pt,line width=.46pt]
		            plot[domain=0:360,samples=161,variable=\u]
		            ({90-25.7*cos(\u)}:{4.2+1.112*sin(\u)}) -- cycle;
		          \path[fill=tubefill,draw=windowink,line width=.54pt]
		            plot[domain=0:360,samples=161,variable=\u]
		            ({90-21.1*cos(\u)}:{4.2+.744*sin(\u)}) -- cycle;
		          \path[draw=windowink!83,densely dotted,line width=.42pt]
		            plot[domain=-18:18,samples=55,variable=\u]
		            ({90-\u}:{4.2*(1+pi/20*(1-(\u/18)^2))})
		            -- plot[domain=18:-18,samples=55,variable=\u]
		            ({90-\u}:{4.2*(1-pi/20*(1-(\u/18)^2))}) -- cycle;
		          \draw[wall] (44:4.2) arc (44:72:4.2);
		          \draw[wall] (108:4.2) arc (108:136:4.2);
		          \draw[window] (72:4.2) arc (72:108:4.2);
		          \foreach \a in {72,108}
		            \draw[tip] (\a:4.2) circle[radius=1.42pt];
		          \fill[windowink] (90:4.2) circle[radius=1.1pt];
		        \end{scope}
		      \end{scope}
		      \draw[draw=black!39,line width=.42pt] (-2.29,-1.36) rectangle (2.29,1.30);
		      \node at (-1.88,1.075) {\(V_{i,0}\)};
		      \node at (-1.88,.78) {\(t>0\)};
		      \node at (-1.88,-.89) {\(t<0\)};
		      \node at (-1.88,-1.16) {\(V\)};
		      \node at (.73,.16) {\(N_i\)};
		      \node[below=2pt,inner sep=.8pt] at (0,0) {\(x_i(\eta_0)\)};
		      \draw[windowink,line width=.42pt] (-.83,.060)--(-.90,-.098);
		      \node[text=windowink!90!black] at (-.82,.19) {\(I_i\)};
		      \draw[leader,->] (-.45,-.28)--(-.50,.22) node[above,inner sep=.65pt] {\(t\)};
		      \node at (0,.32) {\(\chi_i=1\)};
		      \node[text=nodal!90!black] at (0,.89) {\(0<\chi_i<1\)};
		      \node[text=nodal!90!black] at (0,-.907) {\(0<\chi_i<1\)};
		      \node at (1.79,1.01) {\(\chi_i=0\)};
		      \node at (1.79,-1.08) {\(\chi_i=0\)};
		    \end{tikzpicture}
		    \par\smallskip
		    \scriptsize\strut (a) The two-sided cutoff near \(I_i(\eta_0)\)
		  \end{minipage}\hspace{.032\linewidth}%
		  \begin{minipage}[b]{.479\linewidth}
		    \centering
		    \begin{tikzpicture}[x=.88cm,y=1cm,font=\scriptsize,>=stealth,
		        line cap=round,line join=round]
		      \path[use as bounding box] (-3.29,-.94) rectangle (3.29,2.09);
		      \fill[equator!13] (-1.7583,0) rectangle (1.7583,1.43);
		      \foreach \a in {-1,1}{
		        \begin{scope}[xscale=\a]
		          \fill[nodal!16] (1.7583,0)--(1.7583,1.43)
		            .. controls (1.98,1.43) and (1.92,0) .. (2.1417,0)--cycle;
		          \draw[black!60,densely dotted,line width=.42pt] (1.50,-.56)--(1.50,1.43);
		        \end{scope}
		      }
		      \draw[->,black!75,line width=.47pt] (-3.015,0)--(3.00,0) node[right,inner sep=2pt] {\(s\)};
		      \draw[->,black!75,line width=.47pt] (0,-.085)--(0,1.97)
		        node[right,inner sep=2pt] {\(\chi_i(s,0)\)};
		      \draw[black!60,densely dotted,line width=.42pt] (-2.42,1.43)--(-1.7583,1.43);
		      \node[left=1pt] at (-2.40,1.43) {\(1\)};
		      \foreach \x/\lab in {-2.72/{-r},2.72/{r}}{
		        \draw[black!85,line width=.53pt] (\x,-.055)--(\x,.055);
		        \node[anchor=base,inner sep=1pt] at (\x,-.30) {\(\lab\)};
		      }
		      \node[anchor=base,inner sep=1pt] at (0,-.30) {\(0\)};
		      \node[anchor=base,fill=white,inner sep=1.15pt] at (-1.50,-.30) {\(-\varepsilon\)};
		      \node[anchor=base,fill=white,inner sep=1.15pt] at (1.50,-.30) {\(\varepsilon\)};
		      \foreach \a in {-1,1}{
		        \begin{scope}[xscale=\a]
		          \draw[black!80,line width=1.0pt] (2.1417,0)--(2.94,0);
		          \draw[nodal,line width=1.05pt] (1.7583,1.43)
		            .. controls (1.98,1.43) and (1.92,0) .. (2.1417,0);
		          \draw[black!80] (1.50,-.04)--(1.50,.04);
		          \draw[black!85,line width=.62pt] (1.50,-.56)--(2.94,-.56);
		        \end{scope}
		      }
		      \draw[equator,line width=1.12pt] (-1.7583,1.43)--(1.7583,1.43);
		      \draw[equator,line width=1pt,dash pattern=on 2.6pt off 2.2pt] (-1.50,-.56)--(1.50,-.56);
		      \foreach \a in {-1.50,1.50}{
		        \fill[equator!80!black] (\a,1.43) circle[radius=1.35pt];
		        \draw[fill=white,line width=.47pt] (\a,-.56) circle[radius=1.40pt];
		      }
		      \fill[equator] (0,-.56) circle[radius=1.10pt];
		      \node[below=2pt,inner sep=1pt] at (0,-.56) {\(I_i(\eta_0)\)};
		    \end{tikzpicture}
		    \par\smallskip
		    \scriptsize\strut (b) Its restriction to \(t=0\)
		  \end{minipage}
		  \setlength{\abovecaptionskip}{5pt}
		  \caption{\(\chi_i(s,0)=1\) near \([-\varepsilon,\varepsilon]\) and \(\chi_i(s,0)=0\) near \(\pm r\).}
		  \label{fig:opening-cutoff}
		\end{figure}

		\smallskip
		\noindent\emph{Case 1. \(D_\eta=V\).}
		Although \(V\) is fixed, a single map must carry each \(I_i(\eta_0)\)
		onto \(I_i(\eta)\) for \(i=1,2,3\).
		Let \(d_{i,\eta}\) be the signed arclength from \(x_i(\eta_0)\)
		to \(x_i(\eta)\). Then
		\[
		\xi_{i,\eta}(s)=\xi_{i,0}(s+d_{i,\eta}),
		\qquad d_{i,\eta}\to0.
		\]
		On the \(V\) side of the \(i\)-th collar, set
		\[
		F_\eta(s,t)=\bigl(s+\chi_i(s,t)d_{i,\eta},\,t\bigr),
		\]
		and set \(F_\eta=\mathrm{id}\) elsewhere in \(\overline V\).
		The point \(\xi_{i,0}(s)\) has local coordinates \((s,0)\).
		For \(|s|<\varepsilon\), we have \(\chi_i(s,0)=1\)
		(see Figure~\ref{fig:opening-cutoff}(b)), so
		\[
		F_\eta(s,0)
		=\bigl(s+\chi_i(s,0)d_{i,\eta},\,0\bigr)
		=(s+d_{i,\eta},0).
		\]
		In terms of the boundary parametrization, this translation gives
		\[
		F_\eta(\xi_{i,0}(s))
		=\xi_{i,0}(s+d_{i,\eta})
		=\xi_{i,\eta}(s),
		\qquad |s|<\varepsilon,\quad i=1,2,3.
		\]

		\smallskip
		\noindent\emph{Case 2. \(D_\eta=V_{i,\eta}\) for a fixed \(i\).}
		Here the domain varies, but we need to match $I_i(\eta_0)$ and $I_i(\eta)$.
		Lemma~\ref{lem:exterior-domains} gives diffeomorphisms
		\(G_\eta:\overline{D_0}\to\overline{D_\eta}\) with
		\(G_\eta\to\mathrm{id}\) in \(C^1(\overline{D_0})\).
		Since \(G_\eta\) need not preserve the arclength coordinate \(s\),
		we first find the preimage of \(\xi_{i,\eta}(s)\) under \(G_\eta\)
		(see Figure~\ref{fig:boundary-correction}(a)).

		Since \(r<r_0\), the arc \(\xi_{i,0}([-r,r])\)
		lies strictly inside the common boundary arc of \(V\) and \(D_0\).
		By the translation formula in Case~1 and the \(C^1\) convergence
		of \(G_\eta\) to the identity, the preimages remain on the common arc
		for \(\eta\) close to \(\eta_0\). We may therefore write
		\[
		G_\eta^{-1}(\xi_{i,\eta}(s))
		=\xi_{i,0}(\sigma_{i,\eta}(s)),\qquad |s|\le r,
		\]
		where \(\sigma_{i,\eta}\to\mathrm{id}\) in \(C^1([-r,r])\).

		For \(|s|<\varepsilon\), we first move \(\xi_{i,0}(s)\) along \(\partial D_0\)
		to this preimage and then apply \(G_\eta\) (see Figure~\ref{fig:boundary-correction}(b)).
		The required shift in arclength is \(\sigma_{i,\eta}(s)-s\).
		Since the support of \(\chi_i\) lies in \(|s|<r\), where
		\(\sigma_{i,\eta}\) is defined, we can use the same cutoff to
		extend this shift into \(D_0\). On the \(V_{i,0}\) side of the
		\(i\)-th collar, set
		\[
		C_\eta(s,t)
		=\bigl(s+\chi_i(s,t)(\sigma_{i,\eta}(s)-s),\,t\bigr),
		\]
		and set \(C_\eta=\mathrm{id}\) elsewhere in \(\overline{D_0}\).
		Let \(F_\eta=G_\eta\circ C_\eta\).
		Since \(\chi_i(s,0)=1\) for \(|s|<\varepsilon\), we obtain
		\[
		F_\eta(\xi_{i,0}(s))
		=G_\eta\bigl(\xi_{i,0}(\sigma_{i,\eta}(s))\bigr)
		=\xi_{i,\eta}(s).
		\]

		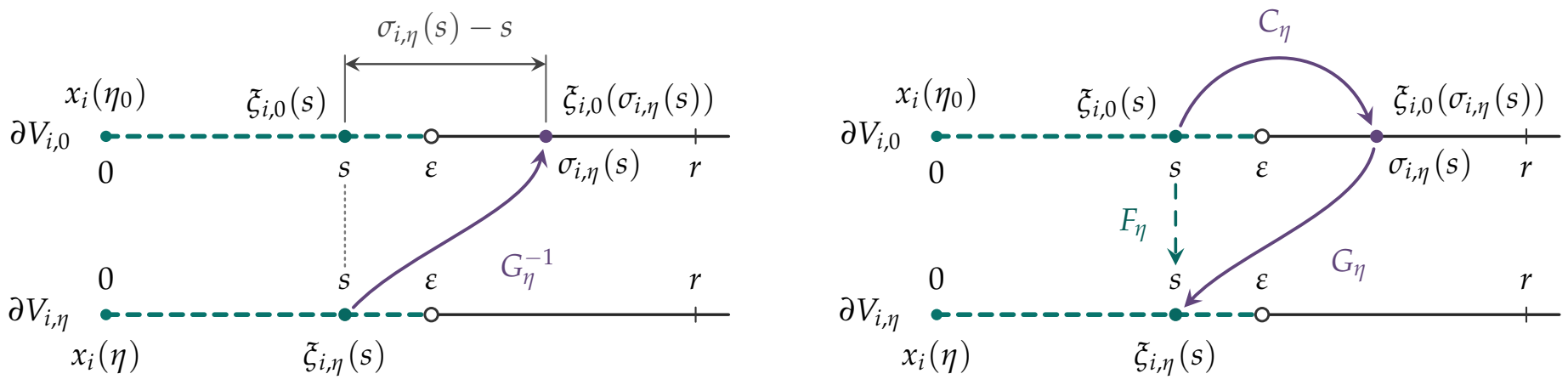
\begin{figure}[H]
		  \centering
		  \begin{minipage}[b]{.479\linewidth}
		    \centering
		    \begin{tikzpicture}[x=0.547cm,y=0.75cm,font=\scriptsize,>=stealth,
		        line cap=round,line join=round,
		        opening/.style={draw=equator,line width=1.05pt,dash pattern=on 2.6pt off 2.2pt},
		        tip/.style={draw=black!80,fill=white,line width=.55pt},
		        direct/.style={draw=equator!90!black,->,dashed,line width=.68pt},
		        pathmap/.style={draw=nodal!92!black,->,line width=.72pt}]
		      \foreach \h in {0,1.85}{
		        \draw[black!85,line width=.64pt] (1.00,\h)--(5.23,\h);
		        \draw[opening] (-3.63,\h)--(1.00,\h);
		        \draw[tip] (1.00,\h) circle (1.45pt);
		        \draw[black!80] (4.76,\h) ++(0,-.075)--++(0,.15);
		        \fill[equator] (-3.63,\h) circle (1.25pt);
		        \fill[equator!90!black] (-.23,\h) circle (1.45pt);
		      }
		      \node[left=4pt] at (-3.63,1.85) {\(\partial V_{i,0}\)};
		      \node[left=4pt] at (-3.63,0) {\(\partial V_{i,\eta}\)};
		      \node[above=2pt] at (-3.63,1.85) {\(x_i(\eta_0)\)};
		      \node[below=2pt] at (-3.63,0) {\(x_i(\eta)\)};
		      \foreach \p/\lab in {-3.63/{0},-.23/{s},1.00/{\varepsilon},4.76/{r}}{
		        \node[below=2pt] at (\p,1.85) {\(\lab\)};
		        \node[above=2pt] at (\p,0) {\(\lab\)};
		      }
		      \node[above left=2pt,inner sep=1.5pt] at (-.23,1.85) {\(\xi_{i,0}(s)\)};
		      \node[below=2pt] at (-.23,0) {\(\xi_{i,\eta}(s)\)};
		      \node[above right=2pt,inner sep=1.5pt] at (2.63,1.85)
		          {\(\xi_{i,0}(\sigma_{i,\eta}(s))\)};
		      \fill[nodal!92!black] (2.63,1.85) circle (1.45pt);
		      \node[below right=1pt,inner sep=1.5pt] at (2.63,1.85) {\(\sigma_{i,\eta}(s)\)};
		      \draw[black!52,densely dotted,line width=.46pt] (-.23,.50)--(-.23,1.35);
		      \draw[black!62,line width=.4pt] (-.23,2.00)--(-.23,2.69) (2.63,2.00)--(2.63,2.69);
		      \draw[black!75,line width=.45pt,<->] (-.23,2.60)--(2.63,2.60)
		        node[midway,above=0pt] {\(\sigma_{i,\eta}(s)-s\)};
		      \draw[pathmap] (-.11,.074) .. controls (.64,.65) and (2.38,1.08) .. (2.59,1.72)
		        node[pos=.55,below right=2pt,text=nodal!90!black] {\(G_\eta^{-1}\)};
		    \end{tikzpicture}
		    \par\smallskip
		    \scriptsize\strut (a) Locating the preimage under \(G_\eta\)
		  \end{minipage}\hspace{.032\linewidth}%
		  \begin{minipage}[b]{.479\linewidth}
		    \centering
		    \begin{tikzpicture}[x=0.547cm,y=0.75cm,font=\scriptsize,>=stealth,
		        line cap=round,line join=round,
		        opening/.style={draw=equator,line width=1.05pt,dash pattern=on 2.6pt off 2.2pt},
		        tip/.style={draw=black!80,fill=white,line width=.55pt},
		        direct/.style={draw=equator!90!black,->,dashed,line width=.68pt},
		        pathmap/.style={draw=nodal!92!black,->,line width=.72pt}]
		      \foreach \h in {0,1.85}{
		        \draw[black!85,line width=.64pt] (1.00,\h)--(5.23,\h);
		        \draw[opening] (-3.63,\h)--(1.00,\h);
		        \draw[tip] (1.00,\h) circle (1.45pt);
		        \draw[black!80] (4.76,\h) ++(0,-.075)--++(0,.15);
		        \fill[equator] (-3.63,\h) circle (1.25pt);
		        \fill[equator!90!black] (-.23,\h) circle (1.45pt);
		      }
		      \node[left=4pt] at (-3.63,1.85) {\(\partial V_{i,0}\)};
		      \node[left=4pt] at (-3.63,0) {\(\partial V_{i,\eta}\)};
		      \node[above=2pt] at (-3.63,1.85) {\(x_i(\eta_0)\)};
		      \node[below=2pt] at (-3.63,0) {\(x_i(\eta)\)};
		      \foreach \p/\lab in {-3.63/{0},-.23/{s},1.00/{\varepsilon},4.76/{r}}{
		        \node[below=2pt] at (\p,1.85) {\(\lab\)};
		        \node[above=2pt] at (\p,0) {\(\lab\)};
		      }
		      \node[above left=2pt,inner sep=1.5pt] at (-.23,1.85) {\(\xi_{i,0}(s)\)};
		      \node[below=2pt] at (-.23,0) {\(\xi_{i,\eta}(s)\)};
		      \node[above right=2pt,inner sep=1.5pt] at (2.63,1.85)
		          {\(\xi_{i,0}(\sigma_{i,\eta}(s))\)};
		      \fill[nodal!92!black] (2.63,1.85) circle (1.45pt);
		      \node[below right=1pt,inner sep=1.5pt] at (2.63,1.85) {\(\sigma_{i,\eta}(s)\)};
		      \draw[pathmap] (-.16,1.96) .. controls (.38,2.88) and (2.02,2.88) .. (2.56,1.96)
		          node[midway,above=0pt,text=nodal!90!black] {\(C_\eta\)};
		      \draw[pathmap] (2.59,1.72) .. controls (2.38,1.08) and (.64,.65) .. (-.11,.074)
		          node[pos=.45,below right=2pt,text=nodal!90!black] {\(G_\eta\)};
		      \draw[direct] (-.23,1.35)--(-.23,.51)
		          node[midway,left=2pt,text=equator!80!black] {\(F_\eta\)};
		    \end{tikzpicture}
		    \par\smallskip
		    \scriptsize\strut (b) Applying \(C_\eta\) and then \(G_\eta\)
		  \end{minipage}
		  \setlength{\abovecaptionskip}{5pt}
		  \caption{Here \(0<s<\varepsilon<\sigma_{i,\eta}(s)<r\). The shift is exaggerated.}
		  \label{fig:boundary-correction}
		\end{figure}

		Finally, \(F_\eta\) in Case~1 and \(C_\eta\) in Case~2 both fix \(t\).
		Since the cutoffs are independent of \(\eta\), \(d_{i,\eta}\to0\) and
		\(\sigma_{i,\eta}\to\mathrm{id}\) in \(C^1([-r,r])\) imply that both
		maps converge to the identity in \(C^1\).
		For \(\eta\) sufficiently close to \(\eta_0\), the first coordinate
		of each map has positive derivative with respect to \(s\) and agrees
		with \(s\) near both ends of each collar. Hence both maps are
		diffeomorphisms of \(\overline{D_0}\) onto itself.
		In Case~2, since \(G_\eta\to\mathrm{id}\) in \(C^1\), so does
		\(F_\eta=G_\eta\circ C_\eta\).
The maps \(F_\eta\) on \(\overline V\) and \(\overline{V_{i,0}}\)
		thus agree on \(I_i(\eta_0)\), sending \(\xi_{i,0}(s)\) to
		\(\xi_{i,\eta}(s)\). Hence the pullback in Step~2 preserves the
		common trace \(g_i(s)\).

		\medskip
		\noindent\textbf{Step 2. Continuity of the forms and harmonic liftings.}
		In both cases of Step~1, we work on the fixed domain \(D_0\) and take
		\(F_{\eta_0}=\mathrm{id}\).
		For \(u,z\in H^1(D_0)\), set \(u^\eta=u\circ F_\eta^{-1}\)
		and \(z^\eta=z\circ F_\eta^{-1}\). A change of variables gives
		\[
		\begin{aligned}
			a_\eta(u,z)
			&:=\int_{D_\eta}\nabla u^\eta\cdot\nabla z^\eta\,dA
			=\int_{D_0}(A_\eta\nabla u)\cdot\nabla z\,dA,\\
			m_\eta(u,z)
			&:=\int_{D_\eta}u^\eta z^\eta\,dA
			=\int_{D_0}J_\eta uz\,dA,
		\end{aligned}
		\]
		where \(J_\eta=|\det DF_\eta|\) and
		\(A_\eta=J_\eta(DF_\eta)^{-1}(DF_\eta)^{-T}\).
		Since \(F_\eta\to\mathrm{id}\) in \(C^1\), we have \(A_\eta\to I\)
		and \(J_\eta\to1\) uniformly on \(D_0\). Hence
		\[
		\|a_\eta-a_0\|+\|m_\eta-m_0\|
		\le \|A_\eta-I\|_{L^\infty(D_0)}
		+\|J_\eta-1\|_{L^\infty(D_0)}\longrightarrow0.
		\]
		Here the two form norms are taken on \(H^1(D_0)\) and \(L^2(D_0)\),
		respectively. For \(\eta\) close to \(\eta_0\), the uniform convergence
		of \(A_\eta\) and Poincar\'e's inequality give
		\[
		a_\eta(z,z)\geq\tfrac12\|\nabla z\|_{L^2(D_0)}^2
		\geq c\|z\|_{H^1(D_0)}^2,\qquad z\in H_0^1(D_0),
		\]
		with \(c>0\) independent of \(\eta\).

		We now compare the harmonic liftings on \(D_0\).
		For \(g_i\in\mathcal X_i\), set
		\[
		U_\eta g_i=(\mathscr P_{D_\eta}g_i)\circ F_\eta,
		\qquad U_0g_i=\mathscr P_{D_0}g_i.
		\]
		By Step~1, \(F_\eta\) preserves the centered arclength coordinate on
		the opening. Thus, for almost every \(s\in(-\varepsilon,\varepsilon)\),
		\[
		(\operatorname{Tr}U_\eta g_i)(\xi_{i,0}(s))
		=(\operatorname{Tr}\mathscr P_{D_\eta}g_i)(\xi_{i,\eta}(s))
		=g_i(s)
		=(\operatorname{Tr}U_0g_i)(\xi_{i,0}(s)).
		\]
		Both traces vanish on the rest of \(\partial D_0\), so
		\(d_\eta:=U_\eta g_i-U_0g_i\) belongs to \(H_0^1(D_0)\).

		For \(z\in H_0^1(D_0)\), we have \(z^\eta\in H_0^1(D_\eta)\).
		Testing the weak equations on \(D_\eta\) and \(D_0\) with
		\(z^\eta\) and \(z\), respectively, gives
		\[
		a_\eta(U_\eta g_i,z)
		=\int_{D_\eta}\nabla(\mathscr P_{D_\eta}g_i)\cdot\nabla z^\eta\,dA
		=0,\qquad a_0(U_0g_i,z)=0.
		\]
		It follows that
		\[
		a_\eta(d_\eta,z)
		=-a_\eta(U_0g_i,z)
		=(a_0-a_\eta)(U_0g_i,z).
		\]
		Since \(d_\eta\) has zero trace, we may take \(z=d_\eta\).
		By uniform coercivity,
		\[
		\begin{aligned}
			c\|d_\eta\|_{H^1(D_0)}^2
			&\leq a_\eta(d_\eta,d_\eta)
			=(a_0-a_\eta)(U_0g_i,d_\eta)\\
			&\leq\|a_\eta-a_0\|\,\|U_0g_i\|_{H^1(D_0)}
			\|d_\eta\|_{H^1(D_0)}.
		\end{aligned}
		\]
		The \(L^2\) and energy estimates \eqref{eq:poisson-l2} and
		\eqref{Sec 5 f-7} in the proof of Lemma~\ref{lem:B} give
		\(\|U_0g_i\|_{H^1(D_0)}\leq C\|g_i\|_{\mathcal X_i}\).
		We therefore obtain
		\[
		\|(U_\eta-U_0)g_i\|_{H^1(D_0)}
		\leq C\|a_\eta-a_0\|\,\|g_i\|_{\mathcal X_i}.
		\]
		Since \(C\) is independent of \(g_i\), taking the supremum over
		\(\|g_i\|_{\mathcal X_i}\leq1\) shows that
		\(U_\eta\to U_0\) in operator norm from \(\mathcal X_i\) to \(H^1(D_0)\).
		
		\medskip
		\noindent\textbf{Step 3. Continuity of the lifting \(v_V\).}
		Take \(D_\eta=V\). By \eqref{Sec 5 Def Q}, the pulled-back
		operator \(S_\eta:H_0^1(V)\to H^{-1}(V)\) is given by
		\[
		\langle S_\eta u,z\rangle
		=a_\eta(u,z)-\mu_\eta m_\eta(u,z).
		\]
		By Step~2, \(S_\eta\to S_0\) in operator norm. Since
		\(\lambda_1(V)<\mu_0<\lambda_2(V)\) by Lemma~\ref{lem:degree},
		\(S_0\) is invertible. Hence \(S_\eta^{-1}\to S_0^{-1}\)
		in operator norm.
		
		By \eqref{Sec 5 v-V} and the harmonicity of \(\mathscr P_Vg_i\),
		\[
		S_\eta\bigl(v_V(g_i)\circ F_\eta-U_\eta g_i\bigr)
		=\mu_\eta m_\eta(U_\eta g_i,\cdot).
		\]
		Thus the pulled-back version of \eqref{eq:central-lift} is
		\[
		v_V(g_i)\circ F_\eta
		=U_\eta g_i+\mu_\eta S_\eta^{-1}
		\bigl(m_\eta(U_\eta g_i,\cdot)\bigr).
		\]
		Together with Step~2, this proves operator-norm continuity of
		\(g_i\mapsto v_V(g_i)\circ F_\eta\) from \(\mathcal X_i\)
		to \(H^1(V)\).
		
		\medskip
		\noindent\textbf{Step 4. Continuity of the first eigenfunction on \(V_i\).}
		Take \(D_\eta=V_i(x_i(\eta),\mu_\eta+y_i(\eta))\) and set
		\(\Psi_\eta=\psi_i\circ F_\eta\). By \eqref{eq:chambers},
		\(\lambda_1(D_\eta)=\mu_\eta+y_i(\eta)\to\lambda_1(D_0)\).
		The normalization and eigenfunction equation become
		\[
		m_\eta(\Psi_\eta,\Psi_\eta)=1,\quad
		a_\eta(\Psi_\eta,z)=\lambda_1(D_\eta)m_\eta(\Psi_\eta,z),
		\quad z\in H_0^1(D_0).
		\]
		Taking \(z=\Psi_\eta\) and using the uniform coercivity from
		Step~2, we see that \(\Psi_\eta\) is bounded in \(H_0^1(D_0)\).
		The convergence of the forms then gives
		\[
		m_0(\Psi_\eta,\Psi_\eta)\longrightarrow1,\qquad
		a_0(\Psi_\eta,\Psi_\eta)\longrightarrow\lambda_1(D_0).
		\]
		By compactness of \(H_0^1(D_0)\hookrightarrow L^2(D_0)\) and weak
		lower semicontinuity, every weak limit is a nonnegative normalized
		minimizer of the Rayleigh quotient on \(D_0\). By simplicity of
		\(\lambda_1(D_0)\), this limit must be \(\Psi_0\). Therefore,
		\[
		\Psi_\eta\longrightarrow\Psi_0\quad\text{strongly in }H^1(D_0).
		\]
		
		The orthogonal projection onto \(\R\psi_i\) pulls back to
		\[
		\Pi_\eta f=m_\eta(f,\Psi_\eta)\Psi_\eta.
		\]
		Thus \(\Pi_\eta\to\Pi_0\) in operator norm from \(L^2(D_0)\)
		to \(H_0^1(D_0)\). By \eqref{eq:sec5-013}, the pullback of \(h\) is
		\[
		\widehat h_\eta=(I-\Pi_\eta)U_\eta g_i,\qquad
		m_\eta(\widehat h_\eta,\Psi_\eta)=0.
		\]
		It follows from Step~2 that \(g_i\mapsto\widehat h_\eta\)
		varies continuously in operator norm from \(\mathcal X_i\)
		to \(H^1(D_0)\).
		
		\medskip
		\noindent\textbf{Step 5. Continuity of the exterior lifting \(v_i\).}
		The orthogonal complement in \eqref{eq:restricted-lift} depends
		on \(\eta\). To work on the fixed space \(H_0^1(D_0)\), define
		\(\widetilde S_\eta:H_0^1(D_0)\to H^{-1}(D_0)\) by
		\begin{align}\label{eq:sec5-041}
			\langle\widetilde S_\eta u,z\rangle
			&=a_\eta(u,z)-\mu_\eta m_\eta(u,z)\nonumber\\
			&\quad +(1-y_i(\eta))
			m_\eta(u,\Psi_\eta)m_\eta(z,\Psi_\eta).
		\end{align}
		The last term vanishes on the \(m_\eta\)-orthogonal complement
		of \(\Psi_\eta\) and replaces the eigenvalue \(y_i(\eta)\) by \(1\).
		Indeed,
		by Step~4 and \eqref{eq:chambers},
		\[
		\langle\widetilde S_\eta\Psi_\eta,z\rangle
		=\bigl(y_i(\eta)+1-y_i(\eta)\bigr)m_\eta(\Psi_\eta,z)
		=m_\eta(\Psi_\eta,z).
		\]
		To prove uniform coercivity, let \(u\in H_0^1(D_0)\) and write
		\[
		u=b\Psi_\eta+w,\qquad b=m_\eta(u,\Psi_\eta),\qquad
		m_\eta(w,\Psi_\eta)=0.
		\]
		By the eigenfunction equation in Step~4,
		\[
		a_\eta(\Psi_\eta,w)
		=\lambda_1(D_\eta)m_\eta(\Psi_\eta,w)=0.
		\]
		Since \(m_\eta(\Psi_\eta,\Psi_\eta)=1\), we obtain
		\[
		a_\eta(u,u)=\lambda_1(D_\eta)b^2+a_\eta(w,w),
		\qquad
		m_\eta(u,u)=b^2+m_\eta(w,w).
		\]
		Thus, using \(\lambda_1(D_\eta)=\mu_\eta+y_i(\eta)\), we have
		\[
		\langle\widetilde S_\eta u,u\rangle
		=b^2+a_\eta(w,w)-\mu_\eta m_\eta(w,w).
		\]
		
		Since \(w\) is \(m_\eta\)-orthogonal to \(\Psi_\eta\), the
		variational characterization of \(\lambda_2(D_\eta)\) gives
		\[
		a_\eta(w,w)\geq\lambda_2(D_\eta)m_\eta(w,w).
		\]
		By \eqref{eq:chambers} and Lemma~\ref{lem:degree},
		\(\lambda_2(D_\eta)\geq\mu_\eta+c_0\) and \(0<\mu_\eta\leq\beta\).
		Hence
		\[
		\begin{aligned}
			\langle\widetilde S_\eta u,u\rangle
			\geq b^2+\left(1-\frac{\mu_\eta}{\lambda_2(D_\eta)}\right)
			a_\eta(w,w)
			\geq b^2+\frac{c_0}{\beta+c_0}\,a_\eta(w,w).
		\end{aligned}
		\]
		
		To control the energy of the first component, note that
		\(\lambda_1(D_\eta)=\mu_\eta+y_i(\eta)\leq\beta+\tau\).
		Thus \(b^2\geq(\beta+\tau)^{-1}\lambda_1(D_\eta)b^2\).
		Setting
		\[
		c_*=\min\left\{\frac{1}{\beta+\tau},
		\frac{c_0}{\beta+c_0}\right\}>0,
		\]
		we conclude that
		\[
		\begin{aligned}
			\langle\widetilde S_\eta u,u\rangle
			\geq c_*\bigl(\lambda_1(D_\eta)b^2+a_\eta(w,w)\bigr)
			=c_*a_\eta(u,u)
			\geq c\|u\|_{H^1(D_0)}^2,
		\end{aligned}
		\]
		where the last inequality follows from the uniform coercivity
		of \(a_\eta\) established in Step~2. The constant \(c>0\) is
		independent of \(\eta\) near \(\eta_0\), and the estimate holds
		even when \(y_i(\eta)=0\). By Steps~2 and~4,
		\(\widetilde S_\eta\to\widetilde S_0\) in operator norm, so
		\[
		\|\widetilde S_\eta^{-1}-\widetilde S_0^{-1}\|
		\le C\|\widetilde S_\eta-\widetilde S_0\|\longrightarrow0.
		\]
		
		Set
		\[
		r_\eta=\widetilde S_\eta^{-1}
		\bigl(m_\eta(\widehat h_\eta,\cdot)\bigr).
		\]
		Testing with \(\Psi_\eta\) and using symmetry gives
		\[
		m_\eta(r_\eta,\Psi_\eta)
		=\langle\widetilde S_\eta r_\eta,\Psi_\eta\rangle
		=m_\eta(\widehat h_\eta,\Psi_\eta)=0.
		\]
		Thus, for every \(z\in H_0^1(D_0)\), the correction term in \eqref{eq:sec5-041} satisfies
		\[
		(1-y_i(\eta))m_\eta(r_\eta,\Psi_\eta)m_\eta(z,\Psi_\eta)=0.
		\]
		It follows from the definition of \(r_\eta\) that
		\[
		a_\eta(r_\eta,z)-\mu_\eta m_\eta(r_\eta,z)
		=\langle\widetilde S_\eta r_\eta,z\rangle
		=m_\eta(\widehat h_\eta,z).
		\]
		Since \(\Psi_\eta=\psi_i\circ F_\eta\), we have
		\[
		\langle r_\eta\circ F_\eta^{-1},\psi_i\rangle_{L^2(V_i)}
		=m_\eta(r_\eta,\Psi_\eta)=0.
		\]
		Thus \(r_\eta\circ F_\eta^{-1}\in Y_i\).
		Taking \(z=w\circ F_\eta\) with \(w\in Y_i\) and using
		\(\widehat h_\eta=h\circ F_\eta\), we obtain by a change of variables
		\[
		\mathcal Q_{V_i,\mu_\eta}(r_\eta\circ F_\eta^{-1},w)
		=\langle h,w\rangle_{L^2(V_i)},
		\qquad w\in Y_i.
		\]
		By the spectral gap \(\lambda_2(V_i)-\mu_\eta\geq c_0\)
		in \eqref{eq:chambers}, this equation has a unique solution
		in \(Y_i\). Hence
		\[
		r_\eta\circ F_\eta^{-1}
		=\bigl(H_{V_i}|_{\psi_i^\perp}-\mu_\eta\bigr)^{-1}h.
		\]
		Pulling back \eqref{eq:restricted-lift} by \(F_\eta\), we obtain
		\[
		v_i(g_i)\circ F_\eta=\widehat h_\eta+\mu_\eta r_\eta.
		\]
		By Steps 2, 4 and the above arguments, both terms on the right depend continuously on \(\eta\) in operator norm
		from \(\mathcal X_i\) to \(H^1(D_0)\),
		which proves the operator-norm continuity of
		\(g_i\mapsto v_i(g_i)\circ F_\eta\) with respect to $\eta$ from \(\mathcal X_i\)
		to \(H^1(D_0)\).
		
		\medskip
		\noindent\textbf{Step 6. Continuity of \(\Phi_\varepsilon\).}
		The identity for \(\mathcal L_i\) in the proof of
		Lemma~\ref{lemm5-8} gives
		\[
		\begin{aligned}
			\mathcal L_i(g_i)
			=\mathcal Q_{V_i,\mu}\bigl(\psi_i,v_i(g_i)\bigr)
			=(a_\eta-\mu_\eta m_\eta)
			\bigl(\Psi_\eta,v_i(g_i)\circ F_\eta\bigr).
		\end{aligned}
		\]
		Together with \eqref{eq:sec5-009} and Steps~2--5, this proves
		operator-norm continuity of \(\mathcal L\) and \(\mathcal B\).
		Lemma~\ref{lem:B} and continuity of inversion give the same
		conclusion for \(\mathcal B^{-1}\) and \(\mathcal B_{ii}^{-1}\).
		It follows from \eqref{eq:M} and \eqref{eq:sec5-31} that
		\[
		\mathcal M=\operatorname{diag}(y_1,y_2,y_3)
		-\mathcal L\mathcal B^{-1}\mathcal L^*,
		\qquad
		s_i=\ell_i(\mathcal B_{ii}^{-1}\mathcal L_i)
		\]
		depend continuously on \(\eta\). 
		Hence \(\Phi_\varepsilon(\eta)\to\Phi_\varepsilon(\eta_0)\). This completes the proof.
	\end{proof}
	
	\begin{proof}[\bf Proof of Proposition~\ref{prop:three-point}]
		Assume by contradiction that Proposition~\ref{prop:three-point} does not hold for some $x_1\in\partial V$. Then  \eqref{eq:positive} holds for this $x_1$. Consequently, Proposition~\ref{prop:triple} gives
		$m_2(\Om_\varepsilon)=3>2$, a contradiction to Theorem~\ref{thm:multiplicity}.
	\end{proof}

	\section{Boundary Green estimates under conformal exhaustion}
	\label{sec:exhaustion}

	With $F,\rho,\lambda$ and $E$ as in Section~\ref{sec:interior}, set
	\[
	\Om_r=F(r\Disk),\qquad
	A_r=\Om_r\setminus\overline{\Om_d},\qquad \Gamma=\partial\Om_d,\qquad 0<d<r<1.
	\]
	Each $\Om_r$ is an analytic Jordan domain. On its boundary we use
	$\gamma_r(\theta)=F(re^{\mathbf{i}\theta})$ and the angular kernel
	$\widetilde K_{\Om_r,\mu}$ of \eqref{Sec 5 f-3}, with
	$|\gamma_r'(\theta)|=r|F'(re^{\mathbf{i}\theta})|$,
	\[
	\widetilde{K}_{\Om_r,\mu}(\theta,\theta')
	=r^2|F'(re^{\mathbf{i}\theta})|\,|F'(re^{\mathbf{i}\theta'})|
	\mathcal K_{\Om_r,\mu}
	\bigl(F(re^{\mathbf{i}\theta}),F(re^{\mathbf{i}\theta'})\bigr).
	\]
	Let $m=\dim E$.  By Theorem~\ref{thm:multiplicity},
	we have $m\in\{1,2\}$. For a real $L^2(\Om)$-orthonormal basis
	$u_1,\ldots,u_m$ of $E$, set
	\[
	\mathbf a(\theta)=\bigl(L_1(e^{\mathbf{i}\theta})u_j\bigr)_{j=1}^m.
	\]
	By \eqref{eq:first-coefficient-limit}, $\mathbf a$ is continuous.
	The product $\mathbf a(\theta)\cdot\mathbf a(\theta')$ is independent
	of the basis. 
	
	The purpose of this section is to prove the following Proposition~\ref{prop:lower-pole}, which
	gives a uniform lower bound for the boundary Green kernel  $\widetilde K_{\Om_r,\mu}$ along
	a conformal exhaustion of $\Om$ as $\mu$ approaches $\lambda_2(\Om)$
	from below. In Section~\ref{sec:nodal-proof}, we combine this bound with the
	three-point inequality in Proposition~\ref{prop:three-point}
	to rule out nodal lines with fewer than two distinct boundary
	contacts in the conformal disk.
	
	\begin{proposition}\label{prop:lower-pole}
		There exist $C_0<\infty$ and $\eta_0>0$ such that, for every
		$0<\eta<\eta_0$, there is $r_\eta<1$ such that, whenever $r_\eta<r<1$, we have
		\[
		\lambda_1(\Om_r)<\lambda-\eta<\lambda_2(\Om_r)
		\]
		and, for all $\theta\ne\theta'$,
		\begin{equation}\label{eq:lower-pole}
			\widetilde K_{\Om_r,\lambda-\eta}(\theta,\theta')
			\geq \mathcal H(\theta-\theta')
			+\frac{\mathbf a(\theta)\cdot\mathbf a(\theta')}{\eta}-C_0 .
		\end{equation}
	\end{proposition}
	
	The rest of this section is devoted to the proof of this proposition, which is also quite long. We first isolate the diagonal singularity by comparison
	with an annulus. Annular flux estimates allow us to
	recover the first-order boundary coefficients from
	Section~\ref{sec:boundary}. We then use convergence of the spectral
	projection onto the second eigenvalue cluster to express the pole
	term in \eqref{eq:lower-pole} through these coefficients.
	
	\subsection{Annular comparison and flux estimates}
	
	Let $h_r$ be the unique solution of 
	\begin{align}\label{Sec 6 equ-0c}
		-\Delta h_r=0\quad\text{in }A_r,\qquad
		h_r|_\Gamma=1,\qquad h_r|_{\partial\Om_r}=0.
	\end{align}
	Then $h_r$ pulls back by
	\eqref{eq:rm-laplacian} to a harmonic function on $d<|z|<r$ with
	values $1$ on $|z|=d$ and $0$ on $|z|=r$. Since $\frac{\log(r/|z|)}{\log(r/d)}$ is harmonic and has these values, the maximum principle gives
	\begin{equation}\label{eq:sec6-002}
		h_r(F(z))=\frac{\log(r/|z|)}{\log(r/d)},\qquad d<|z|<r.
	\end{equation}
	For convenience, we recall the definition of $M$ from \eqref{eq:collar-mass}:
	\begin{align}\label{Sec 6 formula M}
		M(\delta):=\lambda\int_{\{z\in\Disk:1-|z|<\delta\}}\rho\,dA\rightarrow0,\qquad
		\delta\downarrow0.
	\end{align}
	Let $H_{A_r}$ denote the Dirichlet Laplacian on $A_r$.
	Thus, for $f\in L^2(A_r)$, $H_{A_r}^{-1}f$ is the unique weak
	solution of $-\Delta w=f$ in $A_r$ with $w=0$ on $\partial A_r=\Gamma\cup\partial\Om_r$.

	\begin{lemma}\label{lem:annular-comparison}
		For $d$ sufficiently close to $1$ and all $d<r<1$,
		\begin{equation}\label{eq:annular-smallness}
			\lambda H_{A_r}^{-1}h_r\leq C M(4(1-d))h_r,\quad
			\lambda\|H_{A_r}^{-1}\mathbf{1}\|_\infty
			\leq C_B\sqrt{\lambda M(1-d)},
		\end{equation}
		where $M$ is defined in \eqref{Sec 6 formula M} and the constants
		are independent of $d$ and $r$.
	\end{lemma}
	
	\begin{proof}
		For $d/r<|z|,|w|<1$ and $d>3/4$,
		\begin{align}\label{Sec 6 Lem 1 f-1}
			\frac{h_r(F(rw))}{h_r(F(rz))}
			=\frac{-\log|w|}{-\log|z|}
			\leq C\frac{1-|w|}{1-|z|}.
		\end{align}
		Since $A_r\subset\Om_r$ and $w\mapsto F(rw)$ maps $\Disk$
		conformally onto $\Om_r$, domain monotonicity and \eqref{eq:rm-green} give
		\[
		G_{A_r}(F(rz),F(rw))
		\leq G_{\Om_r}(F(rz),F(rw))
		=G_\Disk(z,w).
		\]
		Changing variables $y=F(rw)$ in Green's representation and using
		\eqref{Sec 6 Lem 1 f-1}, we obtain
		\[
		\lambda\frac{(H_{A_r}^{-1}h_r)(F(rz))}{h_r(F(rz))}
		\leq \frac{C\lambda}{1-|z|}
		\int_{d/r<|w|<1}
		G_\Disk(z,w)(1-|w|)\,r^2\rho(rw)\,dA.
		\]
		To estimate the right-hand side, we repeat the same proof as the second estimate in \eqref{eq:two-norms}, taking $\delta=1-d/r$ and replacing $(F(\cdot), \rho(\cdot))$ by
		$(F(r\,\cdot),r^2\rho(r\,\cdot))$. Its constant is uniform in $r$,
		since the proof uses only the disk Green kernel and the
		subharmonicity of $r^2\rho(r\,\cdot)$. Then we get
		\begin{align}\label{eq:sec6-012}
			\lambda\frac{(H_{A_r}^{-1}h_r)(F(rz))}{h_r(F(rz))}
			&\leq C\lambda
			\int_{1-4\delta<|w|<1}r^2\rho(rw)\,dA\\
			&=C\lambda\int_{4d-3r<|w|<r}\rho(w)\,dA
			\leq C M(4(1-d)),\nonumber
		\end{align}
		where the equality follows by rescaling, and the last inequality
		uses $r(1-4\delta)=4d-3r>1-4(1-d)$ and $r<1$.
		
		For the second estimate, let $B$ be the fixed disk containing
		$\Om$. By domain monotonicity, the Cauchy--Schwarz inequality,
		and \eqref{Sec 3 Lem 1 f-1}, for every $x\in A_r$,
		\[
		(H_{A_r}^{-1}\mathbf{1})(x)
		\leq \int_{A_r}G_B(x,y)\,dA
		\leq \|G_B(x,\cdot)\|_{L^2(B)}\,|A_r|^{1/2}
		\leq C_B|A_r|^{1/2}.
		\]
		Since
		\[
		|A_r|=\int_{d<|w|<r}\rho(w)\,dA
		\leq\int_{d<|w|<1}\rho(w)\,dA
		=\frac{M(1-d)}{\lambda},
		\]
		we conclude that
		\[
		\lambda\|H_{A_r}^{-1}\mathbf{1}\|_\infty
		\leq C_B\sqrt{\lambda M(1-d)}.
		\]
		Both bounds tend to zero as $d\uparrow1$, uniformly for $d<r<1$.
	\end{proof}
	
	By Lemma~\ref{lem:annular-comparison}, fix $d$ sufficiently close
	to $1$ that, for all $d<r<1$,
	\begin{align}\label{Sec 6 equ-a}
		\lambda H_{A_r}^{-1}h_r\leq\tfrac12 h_r,\qquad
		\lambda\|H_{A_r}^{-1}\mathbf{1}\|_\infty<\tfrac12.
	\end{align}
	For each $d<r<1$, let $\phi$ be a positive first eigenfunction
	of $A_r$ normalized by $\|\phi\|_\infty=1$. Then
	\begin{align}\label{eq:annular-first-eigenfunction}
		\phi=\lambda_1(A_r)H_{A_r}^{-1}\phi
		\leq\lambda_1(A_r)H_{A_r}^{-1}\mathbf{1}.
	\end{align}
	Taking the supremum on both sides of
	\eqref{eq:annular-first-eigenfunction}
	and using the second inequality in \eqref{Sec 6 equ-a}, we obtain
	\[
	\lambda_1(A_r)>2\lambda,\qquad d<r<1.
	\]
	
	Fix $r_0\in(d,1)$. In what follows, we restrict ourselves to
	$r_0\leq r<1$ in order to obtain estimates uniform in $r$.
	For such fixed $r$, $0\leq\mu\leq\lambda<\frac12\lambda_1(A_r)$ and $f\in C(\Gamma)$,
	let $v_\mu^f$ be the unique solution of
	\begin{align}\label{Sec 6 equ-c}
		(-\Delta-\mu)v_\mu^f=0\quad\text{in }A_r,\qquad
		v_\mu^f|_\Gamma=f,\qquad v_\mu^f|_{\partial\Om_r}=0.
	\end{align}
	Observe that
	\[
	\left.\partial_s\gamma_s(\theta)\right|_{s=r}
	=e^{\mathbf{i}\theta}F'(re^{\mathbf{i}\theta}),
	\qquad
	\gamma_r'(\theta)
	=\mathbf{i}\,r e^{\mathbf{i}\theta}F'(re^{\mathbf{i}\theta}).
	\]
	Thus $\partial_s\gamma_s(\theta)|_{s=r}$ points in the outward
	normal direction and has length $|\gamma_r'(\theta)|/r$. Writing
	$\nu$ for the outward unit normal on $\partial\Om_r$, we obtain
	\begin{align}\label{Sec 6 equ-b}
		r\left.\partial_s\gamma_s(\theta)\right|_{s=r}
		=|\gamma_r'(\theta)|\,\nu(\gamma_r(\theta)).
	\end{align}
	For distinct $x,y\in\partial A_r$, we denote the boundary Green kernel
	by $\mathcal K^{\mathrm{m}}_{A_r,\mu}(x,y)$ if  $x\in\Gamma, y\in \partial\Om_r$ or $y\in\Gamma, x\in \partial\Om_r$, and by
	$\mathcal K^{\mathrm{o}}_{A_r,\mu}(x,y)$ if  $x,y\in\partial\Om_r$.
	Using \eqref{Sec 5 f-2} and \eqref{Sec 6 equ-b}, we introduce the linear functional
	\begin{equation}\label{eq:flux}
		\mathcal T_{\theta,r,\mu}(f)
		:=-r\left.\partial_s
		\bigl[v_\mu^f(\gamma_s(\theta))\bigr]\right|_{s=r}
		=|\gamma_r'(\theta)|\int_\Gamma
		\mathcal K^{\mathrm{m}}_{A_r,\mu}(\gamma_r(\theta),y)
		f(y)\,d\sigma(y).
	\end{equation}
	Since $\mu<\frac12\lambda_1(A_r)$, $-\Delta-\mu$ satisfies the maximum principle.
	Thus the Dirichlet Green function $G_{A_r,\mu}$ is positive in $A_r$
	away from the diagonal.
	Fix $y\in\Gamma$. For each $x\in A_r$, Hopf's boundary point
	lemma applied to $G_{A_r,\mu}(x,\cdot)$ at $y$ gives
	\[
	P(x,y):=-\partial_{\nu_y}G_{A_r,\mu}(x,y)>0,\quad x\in A_r,\; y\in \Gamma,
	\]
	where $\nu$ denotes the outward unit normal to $A_r$.
	As a function of $x$, $P(\cdot,y)$ solves
	$(-\Delta-\mu)P(\cdot,y)=0$ in $A_r$ and vanishes on
	$\partial\Om_r$. Indeed, for $x\in\partial\Om_r$,
	$G_{A_r,\mu}(x,\cdot)$ vanishes identically, and the two boundary
	components are disjoint, so we may differentiate at $y$. 
	Applying Hopf's lemma at $x$ gives
	\[
	\mathcal K^{\mathrm{m}}_{A_r,\mu}(x,y)
	=\partial_{\nu_x}\partial_{\nu_y}G_{A_r,\mu}(x,y)
	=-\partial_{\nu_x}P(x,y)>0,\quad x\in\partial\Om_r, y\in\Gamma.
	\]
	Thus, by \eqref{eq:flux}, $\mathcal T_{\theta,r,\mu}(f)>0$
	for every $\theta$ whenever $f\in C(\Gamma)$ is nonnegative
	and not identically zero. In particular,
	$\mathcal T_{\theta,r,\mu}(\mathbf{1})>0$.

	For $\theta\ne\theta'$, define the angular kernel on the outer
	boundary by
	\[
	\widetilde K^{\mathrm{o}}_{A_r,\mu}(\theta,\theta')
	:=|\gamma_r'(\theta)|\,|\gamma_r'(\theta')|\,
	\mathcal K^{\mathrm{o}}_{A_r,\mu}\bigl(\gamma_r(\theta),
	\gamma_r(\theta')\bigr),
	\]
	where $\mathcal K^{\mathrm{o}}_{A_r,\mu}(x,y)
	=\partial_{\nu_x}\partial_{\nu_y}G_{A_r,\mu}(x,y)$ and both
	normal derivatives are taken with respect to the outward normal
	of $A_r$. More explicitly, given $g\in C(\T)$,
	let $u_\mu=u_{\mu,g}$ solve
	\begin{equation}\label{eq:sec6-001}
		(-\Delta-\mu)u_\mu=0 \quad\text{in }A_r,\qquad
		u_\mu|_\Gamma=0,\qquad
		u_\mu(\gamma_r(\theta))=g(\theta).
	\end{equation}
	For $\theta\notin\operatorname{supp}g$, Green's representation
	formula, as in \eqref{Sec 5 f-2}, gives
	\[
	-\partial_\nu u_\mu(\gamma_r(\theta))
	=\int_0^{2\pi}
	\mathcal K^{\mathrm{o}}_{A_r,\mu}
	\bigl(\gamma_r(\theta),\gamma_r(\theta')\bigr)
	g(\theta')|\gamma_r'(\theta')|\,d\theta'.
	\]
	Applying \eqref{Sec 6 equ-b}, we obtain
	\begin{align}\label{Sec 6 equ-d}
		-r\left.\partial_s
		\bigl[u_\mu(\gamma_s(\theta))\bigr]\right|_{s=r}
		&=
		|\gamma_r'(\theta)|\int_0^{2\pi}
		\mathcal K^{\mathrm{o}}_{A_r,\mu}
		\bigl(\gamma_r(\theta),\gamma_r(\theta')\bigr)
		g(\theta')|\gamma_r'(\theta')|\,d\theta'
		\nonumber\\
		&=
		\int_0^{2\pi}
		\widetilde K^{\mathrm{o}}_{A_r,\mu}(\theta,\theta')
		g(\theta')\,d\theta',
		\qquad \theta\notin\operatorname{supp}g.
	\end{align}
	\begin{lemma}\label{lem:annular-flux}
		For $r_0\leq r<1$ and $0\leq\mu,\mu'\leq\lambda$, we have
		\begin{align}
			0<\mathcal T_{\theta,r,\mu}(\mathbf 1)
			&\leq C, \label{eq:flux-mass}\\
			|\mathcal T_{\theta,r,\mu}(f)
			-\mathcal T_{\theta,r,\mu'}(f)|
			&\leq C|\mu-\mu'|\|f\|_\infty, \label{eq:flux-lipschitz}\\
			\widetilde K^{\mathrm{o}}_{A_r,\mu}(\theta,\theta')
			&\geq\mathcal H(\theta-\theta')-C,
			\qquad \theta\ne\theta', \label{eq:annulus-kernel}
		\end{align}
		where the constant $C$ is uniform in $r,\mu,\mu',\theta,\theta'$.
	\end{lemma}
	
	\begin{proof} Recalling \eqref{Sec 6 equ-0c} and \eqref{Sec 6 equ-c},
		the maximum principle gives $|v_0^f|\leq\|f\|_\infty h_r$.
		Since $v_\mu^f-v_0^f=\mu H_{A_r}^{-1}v_\mu^f$ and
		$\mu\|H_{A_r}^{-1}\mathbf{1}\|_\infty<1/2$, the series representation gives
		\[
		v_\mu^f=\sum_{j=0}^\infty\mu^j H_{A_r}^{-j}v_0^f .
		\]
		By positivity of $H_{A_r}^{-1}$ and
		$\lambda H_{A_r}^{-1}h_r\leq h_r/2$,
		\[
		|H_{A_r}^{-j}v_0^f|
		\leq (2\lambda)^{-j}\|f\|_\infty h_r,\qquad j\geq0.
		\]
		Summing the series and using
		$|\mu^j-(\mu')^j|\leq j\lambda^{j-1}|\mu-\mu'|$ for $j\geq1$,
		we obtain
		\begin{equation}\label{eq:annulus-majorants}
			|v_\mu^f|\leq2\|f\|_\infty h_r,\qquad
			|v_\mu^f-v_{\mu'}^f|
			\leq C|\mu-\mu'|\|f\|_\infty h_r .
		\end{equation}
		Since $v_\mu^f(\gamma_r(\theta))=0$, the definition of $ \mathcal T_{\theta,r,\mu}(f) $ in \eqref{eq:flux} gives
		\[
		\mathcal T_{\theta,r,\mu}(f)
		=-r\lim_{s\uparrow r}
		\frac{v_\mu^f(\gamma_s(\theta))-v_\mu^f(\gamma_r(\theta))}{s-r}
		=\lim_{s\uparrow r}\frac{r\,v_\mu^f(\gamma_s(\theta))}{r-s}.
		\]
		The explicit formula \eqref{eq:sec6-002} for $h_r$ gives, for $ r_0\leq r<1 $,
		\[
		\lim_{s\uparrow r}\frac{r\,h_r(\gamma_s(\theta))}{r-s}
		=\frac{1}{\log(r/d)}
		\lim_{s\uparrow r}\frac{r\log(r/s)}{r-s}
		=\frac{1}{\log(r/d)}
		\leq\frac{1}{\log(r_0/d)}
		.
		\]
		Evaluate both estimates in \eqref{eq:annulus-majorants} at
		$\gamma_s(\theta)$, multiply by $r/(r-s)$, and let $s\uparrow r$.
		Taking $f\equiv1$ in the first estimate and general $f$ in the
		second, we obtain
		\[
		|\mathcal T_{\theta,r,\mu}(\mathbf 1)|
		\leq \frac{2}{\log(r_0/d)},\quad
		|\mathcal T_{\theta,r,\mu}(f)-\mathcal T_{\theta,r,\mu'}(f)|
		\leq \frac{C}{\log(r_0/d)}\,|\mu-\mu'|\,\|f\|_\infty .
		\]
		This proves
		\eqref{eq:flux-mass} and \eqref{eq:flux-lipschitz}.
		
		For $g\in C(\T)$, let $u_\mu=u_{\mu,g}$ solve the equation \eqref{eq:sec6-001}.
		By the maximum principle, $\|u_0\|_\infty\leq\|g\|_\infty$.
		Since $u_\mu-u_0$ vanishes on $\partial A_r$ and
		$-\Delta(u_\mu-u_0)=\mu u_\mu$, we have
		\[
		u_\mu=u_0+\mu H_{A_r}^{-1}u_\mu .
		\]
		Positivity of $H_{A_r}^{-1}$ gives
		$|H_{A_r}^{-1}v|\leq\|v\|_\infty H_{A_r}^{-1}\mathbf{1}$.
		Thus $\mu\|H_{A_r}^{-1}\mathbf{1}\|_\infty<1/2$ yields
		\begin{equation}\label{eq:sec6-011}
			u_\mu=\sum_{j=0}^\infty\mu^j(H_{A_r}^{-1})^j u_0,
			\qquad
			\|u_\mu\|_\infty
			\leq\sum_{j=0}^\infty 2^{-j}\|g\|_\infty
			=2\|g\|_\infty .
		\end{equation}
		
		Suppose now that $g\geq0$. Then $u_0\geq0$ by the maximum
		principle, so every term in the series is nonnegative and
		$u_\mu\geq u_0$ in $A_r$. Fix
		$\theta\notin\operatorname{supp}g$.  Then by $u_\mu\circ\gamma_r=u_0\circ\gamma_r=g$, both $u_{\mu}$ and $u_0$ vanish near
		$\gamma_r(\theta)$ on the outer boundary and are smooth up to
		that boundary arc. Hence
		\[
		-r\left.\partial_s
		\big[(u_\mu-u_0)(\gamma_s(\theta))\big]\right|_{s=r}
		=\lim_{s\uparrow r}
		\frac{(u_\mu-u_0)(\gamma_s(\theta))}{(r-s)/r}
		\geq0 .
		\]
		By \eqref{Sec 6 equ-d}, we have
		\[
		\int_{0}^{2\pi}
		\bigl(\widetilde K^{\mathrm{o}}_{A_r,\mu}(\theta,\theta')
		-\widetilde K^{\mathrm{o}}_{A_r,0}(\theta,\theta')\bigr)
		g(\theta')\,d\theta'\geq0,\quad \theta\notin \operatorname{supp} g.
		\]
		For each fixed $\theta$, this inequality holds for every
		nonnegative smooth $g$ supported away from $\theta$, hence
		\begin{align}\label{Sec 6 Lem 2 f-1}
			\widetilde K^{\mathrm{o}}_{A_r,\mu}(\theta,\theta')
			\geq \widetilde K^{\mathrm{o}}_{A_r,0}(\theta,\theta'),
			\qquad \theta\ne\theta'.
		\end{align}
		
		It remains to compare $\widetilde K^{\mathrm{o}}_{A_r,0}$ with
		$\mathcal H$. For $g\in C^\infty(\T)$, let $u_0$ be the
		harmonic function on $A_r$ defined above, and let $v$ be harmonic
		on $|z|<r$ with $v(re^{\mathbf{i}\theta})=g(\theta)$. We first
		estimate the difference of their radial derivatives for the same
		boundary value $g$.
		
		Take $g(\theta)=e^{\mathbf{i}n\theta}$. Since $u_0\circ F$ is
		harmonic on $d<|z|<r$ and vanishes on $|z|=d$, separation of
		variables gives
		\[
		u_0(\gamma_s(\theta))
		=
		\begin{cases}
			\displaystyle\frac{\log(s/d)}{\log(r/d)}, & n=0,\\[8pt]
			\displaystyle
			\frac{\sinh\!\bigl(|n|\log(s/d)\bigr)}
			{\sinh\!\bigl(|n|\log(r/d)\bigr)}
			e^{\mathbf{i}n\theta}, & n\ne0.
		\end{cases}
		\]
		On the disk,
		\[
		v(se^{\mathbf{i}\theta})
		=(s/r)^{|n|}e^{\mathbf{i}n\theta}.
		\]
		Differentiating at $s=r$ and subtracting, we obtain
		\[
		r\left.\partial_s
		\bigl[u_0(\gamma_s(\theta))-v(se^{\mathbf{i}\theta})\bigr]
		\right|_{s=r}
		=
		\begin{cases}
			\displaystyle\frac{1}{\log(r/d)}, & n=0,\\[8pt]
			\displaystyle
			\frac{2|n|}{(r/d)^{2|n|}-1}\,e^{\mathbf{i}n\theta},
			& n\ne0,
		\end{cases}
		\]
		where we have used $\coth t-1=2/(e^{2t}-1)$.
		
		Then
		for general $g\in C^\infty(\T)$, its Fourier expansion $g(\theta)=\sum_{n\in\mathbb Z}\widehat g(n)e^{\mathbf{i}n\theta}$ gives
		\[
		r\left.\partial_s
		\bigl[u_0(\gamma_s(\theta))-v(se^{\mathbf{i}\theta})\bigr]
		\right|_{s=r}
		=
		\frac{\widehat g(0)}{\log(r/d)}
		+\sum_{n\ne0}
		\frac{2|n|\,\widehat g(n)e^{\mathbf{i}n\theta}}
		{(r/d)^{2|n|}-1}.
		\]
		Since $r\geq r_0>d$, we have
		\[
		\frac{1}{\log(r/d)}
		+\sum_{n\ne0}
		\frac{2|n|}
		{(r/d)^{2|n|}-1}\leq \frac{1}{\log(r_0/d)}
		+\sum_{n\ne0}\frac{2|n|}{(r_0/d)^{2|n|}-1}<\infty.
		\]
		Using
		\(
		|\widehat g(n)|
		\leq (2\pi)^{-1}\int_0^{2\pi}|g(\theta')|\,d\theta'
		\),
		we conclude that
		\begin{equation}\label{eq:sec6-005}
			\left|
			r\left.\partial_s
			\bigl[u_0(\gamma_s(\theta))-v(se^{\mathbf{i}\theta})\bigr]
			\right|_{s=r}
			\right|
			\leq C\int_0^{2\pi}|g(\theta')|\,d\theta',
		\end{equation}
		uniformly in $r$ and $\theta$.

		Now fix $\theta\in\T$ and take
		$g\in C^\infty(\T)$ with
		$\theta\notin\operatorname{supp}g$.
		For the disk, set $w(z)=v(rz)$ for $z\in\Disk$. Then
		$\Delta w(z)=0$,
		$w(e^{\mathbf{i}\theta})=v(re^{\mathbf{i}\theta})=g(\theta)$,
		and
		$\partial_\nu w(e^{\mathbf{i}\theta})
		=r\partial_s v(se^{\mathbf{i}\theta})|_{s=r}.
		$
		Taking $f=\mathrm{id}$ in \eqref{Sec 5 f-3} and in the
		calculation following \eqref{Sec 5 f-6}, we obtain, for
		$\theta\ne\theta'$,
		\[
		\mathcal K_{\Disk,0}
		(e^{\mathbf{i}\theta},e^{\mathbf{i}\theta'})
		=\frac{1}{\pi|e^{\mathbf{i}\theta}-e^{\mathbf{i}\theta'}|^2}
		=\mathcal H(\theta-\theta').
		\]
		Since $\theta\notin\operatorname{supp}g$ and arclength on
		$\partial\Disk$ is given by $d\sigma=d\theta'$, applying
		\eqref{Sec 5 f-2} with $V=\Disk$ and $\mu=0$ yields
		\[
		r\left.\partial_s v(se^{\mathbf{i}\theta})\right|_{s=r}
		=\partial_\nu w(e^{\mathbf{i}\theta})
		=-\int_0^{2\pi}
		\mathcal H(\theta-\theta')g(\theta')\,d\theta'.
		\]
		Combining this with \eqref{Sec 6 equ-d}, we obtain
		\[
		r\left.\partial_s
		\bigl[u_0(\gamma_s(\theta))
		-v(se^{\mathbf{i}\theta})\bigr]\right|_{s=r}
		=
		\int_0^{2\pi}
		\bigl(\mathcal H(\theta-\theta')
		-\widetilde K^{\mathrm{o}}_{A_r,0}
		(\theta,\theta')\bigr)
		g(\theta')\,d\theta'.
		\]
		Then \eqref{eq:sec6-005} gives
		\[
		\left|
		\int_0^{2\pi}
		\bigl(\mathcal H(\theta-\theta')
		-\widetilde K^{\mathrm{o}}_{A_r,0}
		(\theta,\theta')\bigr)
		g(\theta')\,d\theta'
		\right|
		\leq C\int_0^{2\pi}|g(\theta')|\,d\theta'.
		\]
		Since this holds for every smooth $g$ supported away from
		$\theta$, and both kernels are continuous off the diagonal,
		we obtain
		\[
		\bigl|\mathcal H(\theta-\theta')
		-\widetilde K^{\mathrm{o}}_{A_r,0}
		(\theta,\theta')\bigr|
		\leq C,\qquad \theta\ne\theta'.
		\]
		Using \eqref{Sec 6 Lem 2 f-1}, we complete the proof of
		\eqref{eq:annulus-kernel}.
	\end{proof}
	
	The next lemma is a boundary version of the Green function
	gluing formula in Mnev and Wernli~\cite[Remark~4.3, (16)]{MW25}.

	\begin{lemma}\label{lem:interface}
		For $0\leq\mu\leq\lambda$ outside $\operatorname{spec}(H_{\Om_r})$
		and $\theta\ne\theta'$,
		\begin{equation}\label{eq:interface}
			\widetilde K_{\Om_r,\mu}(\theta,\theta')
			=\widetilde K^{\mathrm{o}}_{A_r,\mu}(\theta,\theta')
			+\bigl\langle\mathcal T_{\theta,r,\mu},
			(H_{\Om_r}-\mu)^{-1}\mathcal T_{\theta',r,\mu}\bigr\rangle .
		\end{equation}
	\end{lemma}
	
	Recalling \eqref{eq:flux}, 
	here we regard $\mathcal T_{\theta,r,\mu}$ in \eqref{eq:interface} as a functional on
	$H_0^1(\Om_r)$ by setting
	\begin{equation}\label{eq:sec6-008}
		\langle\mathcal T_{\theta,r,\mu},w\rangle=\mathcal T_{\theta,r,\mu}(w|_{\Gamma})
		:=\int_\Gamma k_\theta(y)
		w|_{\Gamma}(y)\,d\sigma(y),
	\end{equation}
	where $k_\theta:=|\gamma_r'(\theta)|
	\mathcal K^{\mathrm m}_{A_r,\mu}
	(\gamma_r(\theta),\cdot)\in C^\infty(\Gamma)$
	and $w|_{\Gamma}:=\operatorname{Tr}_{\Gamma}w$ is the trace
	of $w|_{\Om_d}$ on $\Gamma=\partial\Om_d$.
	By the Cauchy--Schwarz inequality and the trace theorem on $\Om_d$,
	\[
	|\langle\mathcal T_{\theta,r,\mu},w\rangle|
	\leq \|k_\theta\|_{L^2(\Gamma)}
	\|w|_{\Gamma}\|_{L^2(\Gamma)}
	\leq C\|k_\theta\|_{L^2(\Gamma)}\|w\|_{H^1(\Om_r)}.
	\]
	Hence $\mathcal T_{\theta,r,\mu}\in H^{-1}(\Om_r)$.
	Since $\mu\notin\operatorname{spec}(H_{\Om_r})$, the Fredholm alternative gives a bounded extension
	\[
	(H_{\Om_r}-\mu)^{-1}:H^{-1}(\Om_r)\longrightarrow H_0^1(\Om_r).
	\]
	Thus $(H_{\Om_r}-\mu)^{-1}\mathcal T_{\theta',r,\mu}\in H_0^1(\Om_r)$,
	and the pairing in \eqref{eq:interface} is well defined by duality
	between $H^{-1}(\Om_r)$ and $H_0^1(\Om_r)$.

	\begin{proof}
		For $g\in C^\infty(\T)$, let $u_\mu$ and $u$ be the unique
		solutions of
		\[
		\begin{cases}
			(-\Delta-\mu)u_\mu=0 & \text{in } A_r,\\
			u_\mu=0 & \text{on } \Gamma,\\
			u_\mu(\gamma_r(\theta))=g(\theta) & \theta\in\T,
		\end{cases}
		\qquad
		\begin{cases}
			(-\Delta-\mu)u=0 & \text{in } \Om_r,\\
			u(\gamma_r(\theta))=g(\theta) & \theta\in\T.
		\end{cases}
		\]
		On $A_r$, the difference $u-u_\mu$ has inner data $u|_\Gamma$
		and zero outer data. Hence, by uniqueness in \eqref{Sec 6 equ-c},
		\[
		u-u_\mu=v_\mu^{\,u|_\Gamma}\quad\text{in }A_r .
		\]
		Taking the outer flux and using \eqref{Sec 5 f-2}-\eqref{Sec 5 f-3},
		\eqref{Sec 6 equ-d} and \eqref{eq:flux}, we obtain, for
		$\theta\notin\operatorname{supp}g$,
		\begin{align}\label{Sec 6 Lem 5 f-4}
			&\int_0^{2\pi}
			\bigl(\widetilde K_{\Om_r,\mu}(\theta,\theta')
			-\widetilde K^{\mathrm{o}}_{A_r,\mu}(\theta,\theta')\bigr)
			g(\theta')\,d\theta'\nonumber\\
			&\qquad=-r\left.\partial_s
			\bigl[(u-u_\mu)(\gamma_s(\theta))\bigr]\right|_{s=r}
			=\mathcal T_{\theta,r,\mu}(u|_\Gamma).
		\end{align}
		
		To evaluate the last term $\mathcal T_{\theta,r,\mu}(u|_\Gamma)$, we extend $u_\mu$ by zero to $\Om_d$.
		Then $u-u_\mu\in H^1_0(\Om_r)$. With $\nu$ the outward unit normal
		of $A_r$ on $\Gamma$, Green's formula, \eqref{Sec 5 Def Q}, and the weak equation for $u$
		give, for $h\in H^1_0(\Om_r)$,
		\begin{align}\label{Sec 6 Lem 5 f-0}
			\mathcal Q_{\Om_r,\mu}(u-u_\mu,h)
			=-\int_\Gamma (\partial_\nu u_\mu)h\,d\sigma .
		\end{align}
		For $y\in\Gamma$, the mixed kernel formula is
		\begin{align}\label{Sec 6 Lem 5 f-1}
			-\partial_\nu u_\mu(y)
			=\int_0^{2\pi}
			\mathcal K^{\mathrm{m}}_{A_r,\mu}(\gamma_r(\theta'),y)
			|\gamma_r'(\theta')|g(\theta')\,d\theta' .
		\end{align}
		Substituting \eqref{Sec 6 Lem 5 f-1} into \eqref{Sec 6 Lem 5 f-0}
		and using \eqref{eq:flux} gives
		\begin{equation}\label{eq:sec6-010}
			\mathcal Q_{\Om_r,\mu}(u-u_\mu,h)
			=\int_0^{2\pi}g(\theta')\,
			\mathcal T_{\theta',r,\mu}(h|_\Gamma)\,d\theta' .
		\end{equation}
		Recall from \eqref{eq:sec6-008} that
		$\mathcal T_{\theta,r,\mu}$ defines an
		element of $H^{-1}(\Om_r)$ and $(H_{\Om_r}-\mu)^{-1}\mathcal T_{\theta,r,\mu}\in H_0^1(\Om_r)$, namely for every $h\in H_0^1(\Om_r)$,
		\begin{equation}\label{eq:sec6-009}
			\mathcal T_{\theta,r,\mu}(h|_\Gamma)
			=    \langle\mathcal T_{\theta,r,\mu},h\rangle=\mathcal Q_{\Om_r,\mu}
			\bigl(h,(H_{\Om_r}-\mu)^{-1}\mathcal T_{\theta,r,\mu}\bigr).
		\end{equation}
		Take $h=u-u_\mu$ in \eqref{eq:sec6-009} and take $h=(H_{\Om_r}-\mu)^{-1}\mathcal T_{\theta,r,\mu}$ in \eqref{eq:sec6-010}.
		Since $(u-u_{\mu})|_{\Gamma}=u|_{\Gamma}$ and the weak resolvent $(H_{\Om_r}-\mu)^{-1}$ is symmetric, we obtain
		\begin{align}\label{Sec 6 Lem 5 f-3}
			\mathcal T_{\theta,r,\mu}(u|_\Gamma)
			&=\mathcal Q_{\Om_r,\mu}
			\bigl(u-u_\mu,(H_{\Om_r}-\mu)^{-1}\mathcal T_{\theta,r,\mu}\bigr)\nonumber\\
			&=\int_0^{2\pi}g(\theta')\,
			\bigl\langle\mathcal T_{\theta,r,\mu},
			(H_{\Om_r}-\mu)^{-1}\mathcal T_{\theta',r,\mu}\bigr\rangle
			\,d\theta' .
		\end{align}
		Comparing the two expressions \eqref{Sec 6 Lem 5 f-4} and \eqref{Sec 6 Lem 5 f-3} for $\mathcal T_{\theta,r,\mu}(u|_\Gamma)$
		gives \eqref{eq:interface}. 
	\end{proof}

	\begin{lemma}\label{lem:recover}
		For every $u\in E$,
		\begin{equation}\label{eq:flux-limit}
			\mathcal T_{\theta,r,\lambda}(u|_\Gamma)
			\longrightarrow L_1(e^{\mathbf{i}\theta})u
			\qquad\text{uniformly in }\theta\text{ as }r\uparrow1 .
		\end{equation}
	\end{lemma}
	
	\begin{proof}
		By the definition \eqref{Sec 6 equ-c} of $v_\lambda^{\,u|_\Gamma}$,
		\[
		\begin{cases}
			(-\Delta-\lambda)(u-v_\lambda^{\,u|_\Gamma})=0
			& \text{in } A_r,\\
			u-v_\lambda^{\,u|_\Gamma}=0
			& \text{on } \Gamma,\\
			(u-v_\lambda^{\,u|_\Gamma})\circ\gamma_r
			=u\circ\gamma_r
			& \text{on } \T.
		\end{cases}
		\]
		The $L^\infty$ estimate \eqref{eq:sec6-011},
		together with Lemma~\ref{lem:first-bound}, gives
		\begin{equation}\label{eq:annulus-match}
			\|u-v_\lambda^{\,u|_\Gamma}\|_{L^\infty(A_r)}
			\leq 2\|u\circ\gamma_r\|_\infty
			\leq C_u(1-r).
		\end{equation}
		
		Fix $s<1$ sufficiently close to $1$. For $r\geq r_0$ with $rs>d$,
		set
		\begin{equation}\label{eq:sec6-15}
			D_r(z)=v_\lambda^{\,u|_\Gamma}(F(rz))-u(F(z)),
			\qquad s\leq |z|<1.
		\end{equation}
		For fixed $s<1$ and $r$ sufficiently close to $1$, we have
		$d<rs<r$, so $\gamma_{rs}(\theta)\in A_r$. By the definition of $D_r$,
		\begin{align*}
			D_r(se^{\mathbf{i}\theta})
			=(v_\lambda^{\,u|_\Gamma}-u)(\gamma_{rs}(\theta))+u(\gamma_{rs}(\theta))-u(\gamma_s(\theta)).
		\end{align*}
		Hence \eqref{eq:annulus-match} gives
		\begin{align}\label{Sec 6 Lem 6 f-4}
			\sup_{\theta\in\T}|D_r(se^{\mathbf{i}\theta})|
			\leq C_u(1-r)
			+\|u\circ\gamma_{rs}-u\circ\gamma_s\|_\infty \rightarrow0,
			\qquad  r\uparrow1  .
		\end{align}
		
		Since $r\geq r_0>d$ and $|z|>s>1/2$, we have
		$-\log|z|\leq (1-|z|)/|z|\leq 2(1-|z|)$. By \eqref{eq:annulus-majorants},
		\[
		|v_\lambda^{\,u|_\Gamma}(F(rz))|
		\leq 2\|u\|_{L^\infty(\Gamma)}h_r(F(rz))
		=2\|u\|_{L^\infty(\Gamma)}\frac{-\log|z|}{\log(r/d)}
		\leq C_u(1-|z|).
		\]
		Together with Lemma~\ref{lem:first-bound}, this gives
		\begin{align}\label{Sec 6 Lem 6 f-1}
			|D_r(z)|\leq     |v_\lambda^{\,u|_\Gamma}(F(rz))|+|u(F(z))|
			\leq C_u(1-|z|).
		\end{align}
		
		The equations for $v_\lambda^{\,u|_\Gamma}$ and $u$, together with
		$\Delta(u\circ F)=\rho(\Delta u)\circ F$, yield
		\begin{align*}
			-\Delta D_r(z)
			&=\lambda r^2\rho(rz)v_\lambda^{\,u|_\Gamma}(F(rz))
			-\lambda\rho(z)u(F(z)),
		\end{align*}
		and hence, by \eqref{Sec 6 Lem 6 f-1},
		\begin{align*}
			|\Delta D_r(z)|
			\leq C_u\lambda(1-|z|)
			\bigl(r^2\rho(rz)+\rho(z)\bigr).
		\end{align*}
		For $s<t<1$, let $\mathcal A_{s,t}=\{z\in\Disk:s<|z|<t\}$ and let $H$ be
		the harmonic function in $\mathcal A_{s,t}$ with boundary
		values $D_r$ on both circles. By \eqref{Sec 6 Lem 6 f-1}, we set
		\[
		M_\sigma=\sup_{\theta\in\T}
		|D_r(\sigma e^{\mathbf{i}\theta})|\leq C_u(1-\sigma),\qquad \sigma\in\{s,t\}.
		\]
		To estimate $H$, consider the harmonic function
		$
		h(z)=\frac{\log(t/|z|)}{\log(t/s)}.
		$
		Since $h=1$ on $|z|=s$ and $h=0$ on $|z|=t$, 
		\[
		|H|=|D_r|\leq M_s h+M_t,\quad\text{on }|z|=s,t.
		\]
		Applying the maximum principle, we obtain
		\[
		|H(z)|\leq M_s\frac{\log(t/|z|)}{\log(t/s)}+C_u(1-t).
		\]
		Since $D_r-H$ vanishes on $\partial\mathcal A_{s,t}$ and
		$\Delta(D_r-H)=\Delta D_r$, Green's representation formula gives
		\[
		D_r(z)=H(z)-\int_{\mathcal A_{s,t}}
		G_{\mathcal A_{s,t},0}(z,w)\Delta D_r(w)\,dA(w).
		\]
		By domain monotonicity,
		$0\leq G_{\mathcal A_{s,t},0}(z,w)\leq G_\Disk(z,w)$.
		Combining this with the estimate for $H$, we conclude that
		\[
		\begin{aligned}
			|D_r(z)|
			&\leq \frac{\log(t/|z|)}{\log(t/s)}
			\sup_{\theta\in\T}|D_r(se^{\mathbf{i}\theta})|\\
			&\quad+C_u(1-t)
			+\int_{s<|w|<t}G_\Disk(z,w)|\Delta D_r(w)|\,dA(w).
		\end{aligned}
		\]
		Letting $t\uparrow1$ and using the bound for $|\Delta D_r|$, we obtain
		\begin{align*}
			|D_r(z)|
			&\leq \frac{-\log|z|}{-\log s}
			\sup_{\theta\in\T}|D_r(se^{\mathbf{i}\theta})| \\
			&\quad + C_u\lambda\int_{s<|w|<1}
			G_{\Disk}(z,w)(1-|w|)
			\bigl(r^2\rho(rw)+\rho(w)\bigr)\,dA.
		\end{align*}
		Applying \eqref{eq:two-norms} to $\rho(w)$ and \eqref{eq:sec6-012} to $r^2\rho(rw)$ with
		$\delta=1-s$, and using $1-|z|\leq-\log|z|$, we obtain
		\begin{equation}\label{eq:poisson-flux}
			\begin{aligned}
				\sup_{s<|z|<1}\frac{|D_r(z)|}{-\log|z|}
				&\leq
				\frac{\sup_{\theta\in\T}
					|D_r(se^{\mathbf{i}\theta})|}{-\log s}\\
				&\quad+C_u\lambda\int_{4s-3<|w|<1}
				\bigl(r^2\rho(rw)+\rho(w)\bigr)\,dA.
			\end{aligned}
		\end{equation}
		For fixed $r$ and $\theta$, we have
		$v_\lambda^{\,u|_\Gamma}(\gamma_r(\theta))=0$ and
		$(rt-r)/(-\log t)\to-r$ as $t\uparrow1$. Hence, by \eqref{eq:flux},
		\begin{align}\label{Sec 6 Lem 6 f-2}
			\lim_{t\uparrow1}
			\frac{v_\lambda^{\,u|_\Gamma}(\gamma_{rt}(\theta))}{-\log t}
			&=\lim_{t\uparrow1}
			\frac{v_\lambda^{\,u|_\Gamma}(\gamma_{rt}(\theta))
				-v_\lambda^{\,u|_\Gamma}(\gamma_r(\theta))}{rt-r}
			\frac{rt-r}{-\log t}\nonumber\\
			&=-r\left.\partial_s
			\bigl[v_\lambda^{\,u|_\Gamma}(\gamma_s(\theta))\bigr]\right|_{s=r}
			=\mathcal T_{\theta,r,\lambda}(u|_\Gamma).
		\end{align}
		For each $\theta\in\T$, \eqref{eq:sec6-15},  \eqref{eq:first-coefficient-limit} and \eqref{Sec 6 Lem 6 f-2} give
		\[
		\lim_{t\uparrow1}
		\frac{D_r(te^{\mathbf{i}\theta})}{-\log t}
		=\mathcal T_{\theta,r,\lambda}(u|_\Gamma)
		-L_1(e^{\mathbf{i}\theta})u.
		\]
		Thus the left-hand side of \eqref{eq:poisson-flux} bounds this
		difference in absolute value, uniformly in $\theta$.
		For fixed $s$, the first term on the right-hand side of \eqref{eq:poisson-flux} tends to zero as
		$r\uparrow1$ by \eqref{Sec 6 Lem 6 f-4}, and
		\[
		\lambda\int_{4s-3<|w|<1}r^2\rho(rw)\,dA
		=\lambda\int_{r(4s-3)<|w|<r}\rho(w)\,dA
		\rightarrow M(4(1-s)).
		\]
		Consequently,
		\[
		\limsup_{r\uparrow1}\sup_{\theta\in\T}
		\bigl|\mathcal T_{\theta,r,\lambda}(u|_\Gamma)
		-L_1(e^{\mathbf{i}\theta})u\bigr|
		\leq C_u M(4(1-s)).
		\]
		Letting $s\uparrow1$ proves \eqref{eq:flux-limit}.
	\end{proof}
	
	\subsection{The second spectral cluster}
	
	Now we are ready to prove Proposition~\ref{prop:lower-pole}.
	
	\begin{proof}[\bf Proof of Proposition~\ref{prop:lower-pole}]
		Write $\lambda_{j,r}=\lambda_j(\Om_r)$ and choose a real orthonormal
		eigenbasis $\{\phi_{j,r}\}_{j\geq1}$. By the min--max principle and exhaustion,
		\[
		\lambda_{j,r}\downarrow\lambda_j(\Om),\qquad
		\lambda_2(\Om)=\lambda_{m+1}(\Om)=\lambda
		<\lambda_{m+2}(\Om),
		\]
		where $m\in\{1,2\}$.
		For $2\leq j\leq m+1$, the zero extensions satisfy
		$\|\phi_{j,r}\|_2=1$ and $\|\nabla\phi_{j,r}\|_2^2=\lambda_{j,r}\leq C$
		for $r$ close to $1$. Given any sequence $r_\ell\uparrow1$, compactness of
		$H^1_0(\Om)\hookrightarrow L^2(\Om)$ and interior elliptic estimates
		give, after passage to a common subsequence, the existence of functions
		$\phi_j\in H^1_0(\Om)$, $2\leq j\leq m+1$, such that
		\[
		\phi_{j,r_\ell}\rightharpoonup\phi_j
		\quad\text{in }H^1_0(\Om),\qquad
		\|\phi_{j,r_\ell}-\phi_j\|_{L^2(\Om)}
		+\|\phi_{j,r_\ell}-\phi_j\|_{C(\Gamma)}\rightarrow0,
		\]
		where $\Gamma=\partial\Om_d$. For every $\psi\in C_c^\infty(\Om)$, we have
		$\operatorname{supp}\psi\subset\Om_{r_\ell}$ for all sufficiently
		large $\ell$. Since $\lambda_{j,r_\ell}\to\lambda$,
		\begin{align*}
			\int_\Om \nabla\phi_j\cdot\nabla\psi\,dA
			&=\lim_{\ell\to\infty}
			\int_{\Om_{r_\ell}}\nabla\phi_{j,r_\ell}\cdot\nabla\psi\,dA\\
			&=\lim_{\ell\to\infty}\lambda_{j,r_\ell}
			\int_{\Om_{r_\ell}}\phi_{j,r_\ell}\psi\,dA
			=\lambda\int_\Om\phi_j\psi\,dA .
		\end{align*}
		Thus $\phi_j\in E$ for $2\leq j\leq m+1$.
		They form an orthonormal basis of $E$,
		so basis independence gives the full limit
		\begin{equation}\label{eq:proj}
			\sum_{j=2}^{m+1}\phi_{j,r}(x)\phi_{j,r}(y)
			\longrightarrow\sum_{j=1}^m u_j(x)u_j(y)
			\quad\text{uniformly on }\Gamma\times\Gamma .
		\end{equation}
		
		Set $\eta_0=\min\{(\lambda-\lambda_1(\Om))/4,1/4\}>0$ and
		$\mu=\lambda-\eta$, with $0<\eta<\eta_0$. Choose $r_\eta\in(r_0,1)$
		such that, for every $r_\eta<r<1$,
		\begin{align}\label{Sec 6 Prop f-3}
			\left|\sum_{j=2}^{m+1}\phi_{j,r}(x)\phi_{j,r}(y)
			-\sum_{j=1}^m u_j(x)u_j(y)\right|\leq \eta\qquad\text{for }(x,y)\in\Gamma\times\Gamma,
		\end{align}
		and
		\[
		\mu-\lambda_{1,r}\geq\eta_0,\qquad
		0\leq\lambda_{j,r}-\lambda\leq\eta^2,
		\quad 2\leq j\leq m+1.
		\]
		In particular, $\lambda_{1,r}<\mu<\lambda_{2,r}$.
		For $2\leq j\leq m+1$,
		\begin{align*}
			\left|\frac1{\lambda_{j,r}-\mu}-\frac1\eta\right|
			=\frac{\lambda_{j,r}-\lambda}{\eta(\lambda_{j,r}-\mu)}
			\leq1,
		\end{align*}
		so
		\begin{align}\label{Sec 6 Propo f-1}
			\lambda_{j,r}^2
			\left|
			\frac1{\lambda_{j,r}-\mu}
			-\frac1{\lambda_{j,r}}-\frac1\eta
			\right|\leq\lambda_{j,r}^2+\lambda_{j,r}\leq(\lambda+\eta_0^2)^2+\lambda+\eta_0^2\leq C.
		\end{align}
		For $j=1$ or $j\geq m+2$, the spectral gaps give
		$|\lambda_{j,r}-\mu|\geq\min\{\eta_0,\lambda_{m+2}(\Om)-\lambda\}$.
		Hence
		\begin{align}\label{Sec 6 Propo f-2}
			\lambda_{j,r}^2
			\left|\frac1{\lambda_{j,r}-\mu}-\frac1{\lambda_{j,r}}\right|
			=\left|\mu+\frac{\mu^2}{\lambda_{j,r}-\mu}\right|\leq C .
		\end{align}
		Thus, \eqref{Sec 6 Propo f-1} and
		\eqref{Sec 6 Propo f-2} give
		\begin{equation}\label{eq:reso-cluster}
			\frac1{\lambda_{j,r}-\mu}-\frac1{\lambda_{j,r}}
			=
			\begin{cases}
				\eta^{-1}, & 2\leq j\leq m+1,\\
				0, & j=1\text{ or }j\geq m+2
			\end{cases}
			+O(\lambda_{j,r}^{-2}).
		\end{equation}
		
		For $x\in\Gamma=\partial\Om_d$ and $t\in\{0,\mu\}$, Green's
		representation gives, for smooth $v$ with $v|_{\partial\Om_r}=0$,
		\[
		v(x)
		=\int_{\Om_r}G_{\Om_r,t}(x,z)
		(-\Delta_z-t)v(z)\,dA.
		\]
		Taking $v=\phi_{j,r}$, we obtain
		\[
		\int_{\Om_r}G_{\Om_r,t}(x,z)\phi_{j,r}(z)\,dA
		=\frac{\phi_{j,r}(x)}{\lambda_{j,r}-t}.
		\]
		Taking $t=0$ and using Parseval's identity, we obtain
		\[
		\sum_{j\geq1}\frac{|\phi_{j,r}(x)|^2}{\lambda_{j,r}^2}
		=\int_{\Om_r}G_{\Om_r,0}(x,z)^2\,dA
		\leq\int_B G_B(x,z)^2\,dA\leq C_B^2
		\]
		by domain monotonicity and \eqref{Sec 3 Lem 1 f-1}.
		
		For fixed $y\in\Gamma$ and variable $x\in\Om_r$, we have
		\[
		\begin{cases}
			\displaystyle  -\Delta_x\bigl(G_{\Om_r,\mu}(x,y)-G_{\Om_r,0}(x,y)\bigr)
			&=\mu G_{\Om_r,\mu}(x,y)
			\qquad\text{in }\mathcal D'(\Om_r),\\
			\displaystyle   \left.\bigl(G_{\Om_r,\mu}(\cdot,y)-G_{\Om_r,0}(\cdot,y)\bigr)
			\right|_{\partial\Om_r}
			&=0 .   
		\end{cases}
		\]
		Then Green's representation and Parseval's identity give, for $x\in\Gamma\setminus\{y\}$,
		\begin{align*}
			G_{\Om_r,\mu}(x,y)-G_{\Om_r,0}(x,y)
			&=\mu\int_{\Om_r}G_{\Om_r,0}(x,z)G_{\Om_r,\mu}(y,z)\,dA(z)\\
			&=\sum_{j\geq1}
			\left(\frac1{\lambda_{j,r}-\mu}-\frac1{\lambda_{j,r}}\right)
			\phi_{j,r}(x)\phi_{j,r}(y).
		\end{align*}
		Both Green functions in the integral belong to $L^2(\Om_r)$
		because their singularities are logarithmic. Moreover,
		\[
		\sum_{j\geq1}
		\frac{|\phi_{j,r}(x)\phi_{j,r}(y)|}{\lambda_{j,r}^2}
		\leq
		\frac12\sum_{j\geq1}
		\frac{|\phi_{j,r}(x)|^2+|\phi_{j,r}(y)|^2}{\lambda_{j,r}^2}
		\leq C_B^2 .
		\]
		Thus \eqref{eq:reso-cluster} gives, uniformly for $x\ne y$ on $\Gamma$,
		\[
		G_{\Om_r,\mu}(x,y)
		=G_{\Om_r,0}(x,y)
		+\frac1\eta\sum_{j=2}^{m+1}\phi_{j,r}(x)\phi_{j,r}(y)+O(1).
		\]
		Using $G_{\Om_r,0}\geq0$ and \eqref{Sec 6 Prop f-3}, we obtain
		\begin{equation}\label{eq:cluster-lower}
			G_{\Om_r,\mu}(x,y)
			\geq\frac1\eta\sum_{j=1}^m u_j(x)u_j(y)-C,
			\qquad x,y\in\Gamma,\quad x\ne y .
		\end{equation}
		
		Write $\mathcal T_\theta=\mathcal T_{\theta,r,\mu}$ and $\mathcal T_\theta(u_j)=\mathcal T_\theta(u_j|_\Gamma)$ for brevity.
		Then \eqref{eq:flux} and \eqref{eq:sec6-008} imply $\langle\mathcal T_\theta, u_j\rangle=\mathcal T_\theta(u_j)=\int_\Gamma u_j\,d\mathcal T_\theta$, where
		\[
		d\mathcal T_\theta(x)
		=|\gamma_r'(\theta)|\,
		\mathcal K^{\mathrm m}_{A_r,\mu}\bigl(\gamma_r(\theta),x\bigr)
		\,d\sigma(x),\qquad x\in\Gamma.
		\]
		
		To evaluate the pairing in \eqref{eq:interface}, set
		\[
		w=(H_{\Om_r}-\mu)^{-1}\mathcal T_{\theta'}
		\in H_0^1(\Om_r).
		\]
		For $\varphi\in C_c^\infty(\Om_r)$, let
		$z=(H_{\Om_r}-\mu)^{-1}\varphi$.
		Using the weak equations for $w$ and $z$, the symmetry of
		$\mathcal Q_{\Om_r,\mu}$ and Green's representation for $z$,
		we obtain
		\[
		\begin{aligned}
			\int_{\Om_r}w\varphi\,dA
			&=\mathcal Q_{\Om_r,\mu}(w,z)=
			\langle\mathcal T_{\theta'}, z\rangle=\int_\Gamma z(y)\,d\mathcal T_{\theta'}(y)\\
			&=\int_\Gamma\!\int_{\Om_r}G_{\Om_r,\mu}(y,x)
			\varphi(x)\,dA(x)\,d\mathcal T_{\theta'}(y)\\
			&=\int_{\Om_r}\varphi(x)
			\left(\int_\Gamma G_{\Om_r,\mu}(x,y)\,
			d\mathcal T_{\theta'}(y)\right)dA(x).
		\end{aligned}
		\]
		The last equality follows from the symmetry of the Green function
		and Fubini's theorem, since the logarithmic singularity is locally
		integrable. Thus $w(x)=P(x):=\int_\Gamma G_{\Om_r,\mu}(x,y)\,d\mathcal T_{\theta'}(y)$ almost everywhere
		in $\Om_r$.
		Recall from \eqref{eq:flux} that
		$\mathcal T_{\theta'}$ has a smooth positive density on $\Gamma$.
		Since $\Gamma\Subset\Om_r$ is a smooth curve,
		$\sigma(\Gamma\cap B(x,\delta))\leq C\delta$ uniformly in $x$. From here, it is easy to prove that $P(x)$
		is continuous for $x\in\Omega_r$. Therefore, the trace $\operatorname{Tr}_\Gamma w=P|_{\Gamma}$.
		Pairing with $\mathcal T_\theta$ in \eqref{eq:interface} now gives
		\[
		\begin{aligned}
			\widetilde K_{\Om_r,\mu}(\theta,\theta')
			&=\widetilde K^{\mathrm{o}}_{A_r,\mu}(\theta,\theta')
			+\int_\Gamma(P|_{\Gamma})(x)\,
			d\mathcal T_\theta(x)\\
			&=\widetilde K^{\mathrm{o}}_{A_r,\mu}(\theta,\theta')+\int_\Gamma\!\int_\Gamma G_{\Om_r,\mu}(x,y)\,
			d\mathcal T_{\theta'}(y)\,d\mathcal T_\theta(x),\quad\theta\neq\theta'.
		\end{aligned}
		\]
		The two measures have smooth positive densities on $\Gamma$, so the
		logarithmic singularity is integrable. Integrating \eqref{eq:cluster-lower}
		and using \eqref{eq:flux-mass} and \eqref{eq:annulus-kernel}, we get
		\[
		\widetilde K_{\Om_r,\mu}(\theta,\theta')
		\geq\mathcal H(\theta-\theta')
		+\frac1\eta\sum_{j=1}^m
		\mathcal T_\theta(u_j)\mathcal T_{\theta'}(u_j)-C .
		\]
		
		Increase $r_\eta$ so that the error in \eqref{eq:flux-limit}
		is at most $\eta$ for each $u_j$. Together with \eqref{eq:flux-lipschitz}, this gives
		\begin{align*}
			|\mathcal T_\theta(u_j)-L_1(e^{\mathbf{i}\theta})u_j|
			&\leq |\mathcal T_{\theta,r,\mu}(u_j|_\Gamma)-\mathcal T_{\theta,r,\lambda}(u_j|_\Gamma)|
			+|\mathcal T_{\theta,r,\lambda}(u_j|_\Gamma)-L_1(e^{\mathbf{i}\theta})u_j|\\
			&\leq C|\mu-\lambda|+\eta\leq C\eta .
		\end{align*}
		Consequently,
		\[
		\sum_{j=1}^m\mathcal T_\theta(u_j)\mathcal T_{\theta'}(u_j)
		=\mathbf a(\theta)\cdot\mathbf a(\theta')+O(\eta)
		\]
		uniformly in $\theta,\theta'$ and $r_\eta<r<1$.
		Substitution in the preceding lower bound proves \eqref{eq:lower-pole}. The proof is complete.
	\end{proof}

	\section{Proof of the nodal line theorem}\label{sec:nodal-proof}
	
	In this final section, we prove Theorem~\ref{thm:nodal-line}.
	By Theorem~\ref{thm:multiplicity}, $m\leq2$.
	Proposition~\ref{prop:nodal-types} and Corollary~\ref{cor:boundary-contact}
	reduce  Theorem~\ref{thm:nodal-line} to proving
	\[
	\#\{\theta\in\T:L_1(e^{\mathbf{i}\theta})u=0\}\geq2,
	\quad\text{for }u\in E\setminus\{0\}.
	\]
	We combine Propositions~\ref{prop:three-point} and~\ref{prop:lower-pole}
	to exclude zero or one boundary contact.
	
	\begin{proof}[\bf Proof of Theorem~\ref{thm:nodal-line}]
		Fix $u\in E$ with $\|u\|_2=1$, and set
		\[
		Z=F^{-1}(Z_\Om(u)),\qquad
		a(\theta)=L_1(e^{\mathbf{i}\theta})u.
		\]
		By
		Corollary~\ref{cor:boundary-contact},
		\[
		\overline Z\cap\partial\Disk
		=\{e^{\mathbf{i}\theta}:a(\theta)=0\}.
		\]
		Choose an orthonormal basis $u_1,\ldots,u_m$ of $E$ with $u_1=u$,
		and let
		\[
		\mathbf a(\theta)=\bigl(L_1(e^{\mathbf{i}\theta})u_j\bigr)_{j=1}^m
		\]
		be the boundary coefficient vector. Whenever we replace $u$ by $-u$, we also replace $u_1$ by
		$-u_1$ in the chosen orthonormal basis, so that $u_1=u$
		is always maintained.
		
		\smallskip
		\noindent\textbf{Step 1.} We prove $\overline Z\cap\partial\Disk\ne\emptyset$.
		Suppose not. Then $a\ne0$ on $\T$; choose the sign so that $a>0$.
		For $m=2$ write $\mathbf a=(a,b)$: if $b$ changes sign, choose $\theta_1$ such that
		$b(\theta_1)=0$; otherwise $b(\theta_1)b(\theta)\geq0$ for
		every $\theta_1,\theta$. Thus, also when $m=1$, some $\theta_1$
		satisfies
		\[
		\mathbf a(\theta_1)\cdot\mathbf a(\theta)
		\geq a(\theta_1)a(\theta)
		\geq a(\theta_1)\min_{\T}a=:c>0.
		\]
		Then Proposition~\ref{prop:lower-pole} gives, for $\eta>0$ small and
		$r>r_\eta$,
		\[
		\widetilde{K}_{\Om_r,\lambda-\eta}(\theta_1,\theta)
		\geq\frac c\eta-C_0>0\qquad \theta\ne\theta_1.
		\]
		However, this contradicts
		Proposition~\ref{prop:three-point} by using \eqref{Sec 5 f-3} and $|\gamma_r'(\theta_1)||\gamma_r'(\theta)|>0$. Hence every nonzero
		element of $E$ has at least one boundary contact.
		
		Now assume by contradiction that $\#(\overline Z\cap\partial\Disk)=1$ and $\overline Z\cap\partial\Disk=\{p\}$, where
		$p=e^{\mathbf{i}\theta_0}$.
		
		\smallskip
		\noindent\textbf{Step 2.} We prove $L_1(p)|_E=0$.
		Indeed, the connectedness of
		$\T\setminus\{\theta_0\}$ allows the choice
		\[
		a(\theta)>0\quad\text{for}\; \theta\ne\theta_0,\qquad a(\theta_0)=0.
		\]
		If $L_1(p)v>0$ for some $v\in E$, continuity near $\theta_0$
		and the positive minimum of $a$ away from $\theta_0$ give
		\[
		L_1(e^{\mathbf{i}\theta})(u+\tau v)>0,
		\qquad \forall\theta\in\T,\quad0<\tau\ll1,
		\]
		contrary to Step~1. Replacing $v$ by $-v$ if necessary, we obtain
		\begin{equation}\label{eq:common-contact-zero}
			L_1(p)|_E=0,\qquad \mathbf a(\theta_0)=0.
		\end{equation}
		
		\smallskip
		\noindent\textbf{Step 3.} We prove
		$d_{\theta,\theta_0}^2\leq C_3a(\theta)$ and
		$|\mathbf a(\theta)|^2\leq C_3a(\theta)$ for some constant $C_3>0$ independent of $\theta$.
		Recall $a(\theta_0)=0$.
		We first determine the vanishing order of $a$ at $\theta_0$.
		By Lemmas~\ref{lem:boundary-terms} and \ref{lem:boundary-order},
		there are $k\in\{2,3\}$ and $c=L_k(p)u\ne0$ such that
		\[
		\frac{u(\Phi_p(z))}{t}
		=c\,\frac{\operatorname{Im}(z^k)}{t}+o(|z|^{k-1}),
		\qquad z=s+\mathbf{i}t\to0,\quad t>0.
		\]
		For fixed $s$ sufficiently close to zero,
		\eqref{eq:first-coefficient-limit} gives
		\[
		\lim_{t\downarrow0}\frac{u(\Phi_p(s+\mathbf{i}t))}{t}
		=\lim_{t\downarrow0}\frac{u(F(pe^{-t+\mathbf{i}s}))}{t}=a(\theta_0+s).
		\]
		Using
		\[
		\frac{\operatorname{Im}((s+\mathbf{i}t)^2)}{t}=2s,
		\qquad
		\frac{\operatorname{Im}((s+\mathbf{i}t)^3)}{t}=3s^2-t^2,
		\]
		we obtain
		\[
		a(\theta_0+s)=
		\begin{cases}
			2cs+o(|s|), & k=2,\\
			3cs^2+o(s^2), & k=3.
		\end{cases}
		\]
		Since $a(\theta_0+s)>0$ on both sides of $s=0$ and $c\ne0$,
		the first case is impossible. Thus $k=3$ and
		\begin{equation}\label{eq:order-two}
			a(\theta_0+s)=3cs^2+o(s^2),\qquad c>0.
		\end{equation}
		
		We next use the common vanishing in \eqref{eq:common-contact-zero}.
		For every $v\in E=\operatorname{ker} L_1(p)=E_2(p)$, the estimate \eqref{Sec 3 Lem eistimate} with $k=2$ gives
		\[
		\frac{|v(\Phi_p(s+\mathbf{i}t))|}{t}
		\leq C\|v\|_2\,|s+\mathbf{i}t|.
		\]
		Letting $t\downarrow0$ and applying this bound to the orthonormal
		basis $u_1,\ldots,u_m$ of $E$, we get
		\[
		|\mathbf a(\theta_0+s)|^2
		=\sum_{j=1}^m
		|L_1(e^{\mathbf{i}(\theta_0+s)})u_j|^2
		\leq C s^2.
		\]
		By \eqref{eq:order-two}, $a(\theta_0+s)\geq(3c/2)s^2$ for
		$|s|$ sufficiently small. Away from this neighborhood, $a$ has
		a positive minimum and $\mathbf a$ is bounded. Hence, for some
		$C_3>0$,
		\begin{equation}\label{eq:boundary-vector-control}
			d_{\theta,\theta_0}^2\leq C_3a(\theta),\qquad
			|\mathbf a(\theta)|^2\leq C_3a(\theta),
			\quad \theta\in\T.
		\end{equation}
		
		\smallskip
		\noindent\textbf{Step 4.} We complete the proof by obtaining a contradiction.
		As in Step~1, fix $\theta_1\ne\theta_0$ such that
		\begin{equation}\label{eq:anchor}
			\mathbf a(\theta_1)\cdot\mathbf a(\theta)
			\geq a(\theta_1)a(\theta),
			\qquad \theta\in\T.
		\end{equation}
		Indeed, for $m=1$ this is an equality. For $m=2$, write $\mathbf a=(a,b)$.
		If $b$ vanishes somewhere on $\T\setminus\{\theta_0\}$,
		choose such a zero as $\theta_1$. Otherwise $b$ has constant sign
		on this connected set, and any $\theta_1\ne\theta_0$ works since
		$b(\theta_0)=0$ (see \eqref{eq:common-contact-zero}). In either case,
		$a(\theta_1)>0$.
		
		Let $\theta_2,\theta_3$ be arbitrary such that the three points are
		distinct, and set
		\[
		A_*=\max\{a(\theta_2),a(\theta_3)\}.
		\]
		Since $\theta_0$ is the only zero of $a$, we have $A_*>0$.
		For the two pairs containing $\theta_1$, \eqref{eq:anchor} gives
		\[
		\max_{j=2,3}\mathbf a(\theta_1)\cdot\mathbf a(\theta_j)
		\geq a(\theta_1)A_*.
		\]
		For the remaining pair, \eqref{eq:boundary-vector-control} gives
		\[
		\mathbf a(\theta_2)\cdot\mathbf a(\theta_3)
		\geq-C_3\sqrt{a(\theta_2)a(\theta_3)}
		\geq-C_3A_*.
		\]
		The same estimate on the distances gives
		\[
		d_{\theta_2,\theta_3}
		\leq d_{\theta_2,\theta_0}+d_{\theta_3,\theta_0}
		\leq 2\sqrt{C_3A_*},
		\qquad
		\mathcal H(\theta_2-\theta_3)
		\geq\frac{1}{\pi d_{\theta_2,\theta_3}^2}
		\geq\frac{c_2}{A_*},
		\quad c_2=\frac{1}{4\pi C_3}.
		\]
		Fix $r_\eta<r<1$. For $j=2,3$, Proposition~\ref{prop:lower-pole}
		and \eqref{eq:anchor} give
		\[
		\begin{aligned}
			\widetilde K_{\Om_r,\lambda-\eta}(\theta_1,\theta_j)
			\geq \mathcal H(\theta_1-\theta_j)
			+\frac{\mathbf a(\theta_1)\cdot\mathbf a(\theta_j)}{\eta}
			-C_0
			\geq \frac{a(\theta_1)a(\theta_j)}{\eta}-C_0,
		\end{aligned}
		\]
		since $\mathcal H(\theta_1-\theta_j)>0$. 
		For the pair $(\theta_2,\theta_3)$, we use both estimates above
		to obtain
		\[
		\begin{aligned}
			\widetilde K_{\Om_r,\lambda-\eta}(\theta_2,\theta_3)
			&\geq \mathcal H(\theta_2-\theta_3)
			+\frac{\mathbf a(\theta_2)\cdot\mathbf a(\theta_3)}{\eta}
			-C_0\\
			&\geq \frac{c_2}{A_*}-\frac{C_3A_*}{\eta}-C_0.
		\end{aligned}
		\]
		Taking the larger of these two lower bounds gives
		\begin{equation}\label{eq:balance}
			\max_{i<j}\widetilde K_{\Om_r,\lambda-\eta}(\theta_i,\theta_j)
			\geq
			\max\left\{
			\frac{a(\theta_1)A_*}{\eta},
			\frac{c_2}{A_*}-\frac{C_3A_*}{\eta}
			\right\}-C_0.
		\end{equation}
		The first term in the maximum increases with $A_*$ and the second
		decreases. They agree at $A_*=\kappa\sqrt{\eta}$, where
		\[
		\kappa=\sqrt{\frac{c_2}{a(\theta_1)+C_3}}.
		\]
		Thus their maximum is at least their common value at that point.
		It follows from \eqref{eq:balance} that
		\[
		\max_{i<j}\widetilde K_{\Om_r,\lambda-\eta}(\theta_i,\theta_j)
		\geq \frac{a(\theta_1)\kappa}{\sqrt{\eta}}-C_0.
		\]
		Since $\theta_1$ was fixed before $\theta_2,\theta_3$ were chosen,
		this lower bound is positive for all sufficiently small $\eta$,
		uniformly over all such pairs $\theta_2,\theta_3$.
		This contradicts Proposition~\ref{prop:three-point} at the fixed point
		$\theta_1$.
		
		Hence $\overline Z$ has at least two boundary contacts.
		Proposition~\ref{prop:nodal-types} implies that it is a simple
		arc with distinct endpoints on $\partial\Disk$ and interior $Z$,
		giving the asserted parametrization. For a Jordan boundary,
		the extension $F:\overline\Disk\to\overline\Om$ is a
		homeomorphism, so the image arc has distinct Euclidean
		boundary endpoints. 
		
		The proof is complete.
	\end{proof}

	\subsection*{Acknowledgments}
	Z. Chen is supported by National Key R\&D Program of China
	(No. 2023YFA1010002) and NSFC (No. 12222109).
	S. Zhang is supported by the Postdoctoral Fellowship Program and
	China Postdoctoral Science Foundation under Grant Numbers
	BX20250062 and 2026M793381.
	
	\subsection*{AI use declaration}
	Inspired by our recent work \cite{CLZ1}, we proposed the ideas that: (1) use stream functions to prove the upper bound $m_2(\Omega)\leq 2$ as stated in Theorem \ref{thm:multiplicity} ; (2) use this upper bound to prove the nodal line property as stated in Theorem \ref{thm:nodal-line}. Then we used ChatGPT to explore possible
	proof strategies.  ChatGPT was also used
	to improve the language and presentation of the manuscript.
	The authors assume full responsibility for the
	mathematical validity, accuracy, and integrity of the proofs.

\end{document}